%% file: manuscript.tex
\pdfoutput=1
\documentclass[11pt,letterpaper]{amsart}
\usepackage[margin=1in]{geometry}
\usepackage{lmodern}
\usepackage{amsmath,amssymb,amsthm,graphicx,booktabs,array,enumitem,microtype,xcolor}
\usepackage[section]{placeins}
\usepackage{float}
\usepackage[authoryear,round]{natbib}
\usepackage[hidelinks,hypertexnames=false]{hyperref}
\usepackage[capitalise,noabbrev]{cleveref}
\crefname{equation}{}{}
\Crefname{equation}{}{}
\crefformat{equation}{#2(#1)#3}
\Crefformat{equation}{#2(#1)#3}
\crefname{theorem}{Theorem}{Theorems}
\Crefname{theorem}{Theorem}{Theorems}
\crefname{lemma}{Lemma}{Lemmas}
\Crefname{lemma}{Lemma}{Lemmas}
\crefname{proposition}{Proposition}{Propositions}
\Crefname{proposition}{Proposition}{Propositions}
\crefname{corollary}{Corollary}{Corollaries}
\Crefname{corollary}{Corollary}{Corollaries}
\crefname{definition}{Definition}{Definitions}
\Crefname{definition}{Definition}{Definitions}
\crefname{remark}{Remark}{Remarks}
\Crefname{remark}{Remark}{Remarks}
\crefname{conjecture}{Conjecture}{Conjectures}
\Crefname{conjecture}{Conjecture}{Conjectures}
\crefname{appendix}{Appendix}{Appendices}
\Crefname{appendix}{Appendix}{Appendices}
\pdfmapfile{}
\pdfmapfile{+cm.map}
\pdfmapfile{+lm.map}
\pdfmapfile{+cmextra.map}
\pdfmapfile{+symbols.map}
\pdfmapfile{+cyrillic.map}
\newtheorem{theorem}{Theorem}[section]
\newtheorem{lemma}[theorem]{Lemma}
\newtheorem{proposition}[theorem]{Proposition}
\newtheorem{corollary}[theorem]{Corollary}
\theoremstyle{definition}
\newtheorem{definition}[theorem]{Definition}

\setlist[itemize]{label=$\bullet$,topsep=4pt,itemsep=2pt,parsep=0pt}
\setlist[enumerate]{topsep=4pt,itemsep=2pt,parsep=0pt}
\numberwithin{equation}{section}
\title{Sharp Gaussian Approximation on the Line}
\author{David Darrow}
\date{\today}
\newcommand{\RR}{\mathbb R}
\newcommand{\CC}{\mathbb C}
\newcommand{\cA}{\mathcal{A}}

\newcommand{\cC}{\mathcal{C}}
\newcommand{\cD}{\mathcal{D}}

\newcommand{\cK}{\mathcal{K}}
\newcommand{\cL}{\mathcal{L}}

\newcommand{\cP}{\mathcal{P}}

\newcommand{\cR}{\mathcal{R}}

\newcommand{\cT}{\mathcal{T}}

\newcommand{\cW}{\mathcal{W}}

\NewCommandCopy\gaussianTextAA\AA
\DeclareRobustCommand{\AA}{\ifmmode\mathbb{A}\else\gaussianTextAA\fi}

\newcommand{\EE}{\mathbb{E}}

\newcommand{\HH}{\mathbb{H}}

\NewCommandCopy\gaussianTextSS\SS
\DeclareRobustCommand{\SS}{\ifmmode\mathbb{S}\else\gaussianTextSS\fi}

\newcommand{\ZZ}{\mathbb{Z}}

\newcommand{\eps}{\varepsilon}
\newcommand{\op}{\operatorname}
\newcommand{\supp}{\operatorname{supp}}
\newcommand{\twopanelgraphic}[3]{%
  \begin{minipage}{#1}
    \centering
    \makebox[\linewidth]{%
      \makebox[.5\linewidth]{(a)}%
      \makebox[.5\linewidth]{(b)}}%
    \par\smallskip
    \includegraphics[width=\linewidth,trim=0 0 0 #2,clip]{#3}%
  \end{minipage}}

\makeatletter
\newcommand{\sectionwithouttoc}[1]{%
  \let\savedaddcontentsline\addcontentsline
  \let\addcontentsline\@gobblethree
  \section*{#1}%
  \let\addcontentsline\savedaddcontentsline
}
\makeatother

\begin{document}
\begin{abstract}
We consider the problem of uniform approximation by sums of Gaussians with free widths, centers, and (signed) amplitudes. For piecewise analytic functions on a bounded interval, we determine the optimal approximation rate attainable with a sum of $N$ Gaussians: if the first unmatched derivative at join $i$ has order $m_i$, then the optimal error satisfies $-\log E_N = \kappa\sqrt{N} + o(\sqrt{N})$, where $\kappa = \pi/(\sum m_i^{-1})^{1/2}$. For the upper bound, we construct quadrature rules in which the Gaussian centers move with their widths, so one sum can resolve both sides of an asymmetric join. For the lower bound, we use centers and widths to assign each Gaussian to at most one join and one range of scales, and then bound the number of terms needed in each group. The same argument extends to fractional-power and logarithmic singularities, with the orders of leading singular terms in place of $m_i$. Next, we show that every sequence attaining the optimal approximation rate has a prescribed distribution of centers and widths near each join or singularity. After deleting a vanishing fraction of terms and rescaling hyperbolic distances by $N^{-1/2}$, we show that the parameter distribution of such a sequence converges to a prescribed measured star in the hyperbolic plane, with one arm per singularity. Finally, we apply the same strategy to rational approximation, recovering the sharp rate for approximation of arbitrary piecewise analytic targets and determining the limiting radial distribution of poles for every sequence attaining it. Along the way, we prove the sharp leading exponent $\pi\sqrt{2\beta n}$ conjectured by Braess and Hackbusch for the uniform approximation of $t^{-\beta}$ on $[1,\infty)$ by $n$ exponentials.
\end{abstract}
\maketitle
\setcounter{tocdepth}{1}
\vspace{-\baselineskip}
{\small\tableofcontents}
\vspace{-\medskipamount}
\clearpage
\input{sections/01_introduction.tex}
\input{sections/02_scalar_construction.tex}
\input{sections/03_scalar_halfline.tex}
\input{sections/03_transport.tex}
\input{sections/04_cusps.tex}
\input{sections/05_scalar_lower_carryover.tex}

\input{sections/04_local_obstruction.tex}

\input{sections/07_gaussian_recovery.tex}
\input{sections/08_fixed_census.tex}

\input{sections/09_measured_star.tex}
\input{sections/12_applications.tex}
\input{sections/13_cauchy.tex}
\input{sections/14_outlook.tex}
\input{sections/13_discussion.tex}

\sectionwithouttoc{Acknowledgements}
The author would like to thank Nick Trefethen for several helpful conversations on the behavior of minimax rational approximants,  which inspired the proof strategy pursued here. The author was supported by the Air Force Office of Scientific Research (AFoSR) through the National
Defense Scientific and Engineering Graduate (NDSEG) Fellowship Program, under award number A9550-23-F-0014.

\sectionwithouttoc{AI use disclosure}
The author conceived the project, developed each proof strategy, and carried out much of the technical work.
The author used OpenAI’s ChatGPT to assist with drafting and revising the manuscript, generating the figures, and exploring and checking mathematical arguments, including working out technical details under the author’s direction.
The author thoroughly reviewed, revised, and rewrote all AI-generated material included in the final draft, as appropriate, and takes full responsibility for the contents of the paper.

\appendix
\crefalias{section}{appendix}
\input{sections/15_upper_details.tex}
\bibliographystyle{plainnat}
\bibliography{references}
\end{document}

%% file: sections/01_introduction.tex
\section{Introduction}\label{sec:introduction}
Uniform approximation becomes particularly demanding near a non-smooth point of the target data; unlike with weaker integral norms, one cannot hide a poorly-resolved narrow region by averaging the error over the rest of the domain. Even so, it is known that certain function classes can rapidly approximate corners and cusps. Rational approximants, for instance, can achieve root-exponential convergence in both cases, with known rates and pole distributions for model targets \citep{Newman1964,Stahl1994,Stahl2003}. These results are enabled by several particularly natural features of uniform rational approximation, at least for real rational approximants of fixed degree on a compact interval. In this context, the optimal approximant is also the unique local optimum (indeed, this can fail for rational approximation in other norms \citep{Barrodale1973}), optimality can be certified via a simple alternation criterion~\citep[Chapter~24]{Trefethen2019}, and pole geometry can be accessed using tools of potential theory~\citep{Trefethen2021}. These features are specific to the rational setting, however, so comparatively little is known about uniform approximation in most other nonlinear function families.

Here, we consider uniform approximation by sums of Gaussians, with free centers, widths, and (signed) amplitudes. These kernels are familiar from radial basis approximation, nonlinear approximation, and exponential-sum computation. However, their unrestricted sharp uniform theory is far less developed than its rational counterpart---for instance, with all three parameters free, there may be several locally optimal approximants which cannot be distinguished via an alternation criterion. We make progress on the uniform approximation problem by introducing more general tools to control term cancellation and count the terms required near each singularity.

More concretely, we consider the following problem. On a compact interval $I\subset\RR$, put
\[
 E_N(f;I)=\inf_{a_j,c_j\in\RR,\ y_j>0}\left\|f-\sum_{j=1}^N a_j
 e^{-(x-c_j)^2/y_j^2}\right\|_I
\]
and $N_\eps(f;I)=\min\{n\ge0:E_n(f;I)<\eps\}$ for $\eps>0$, with
$E_0(f;I)=\|f\|_I$. Thus $E_N$ measures the best uniform error obtainable with at most $N$ Gaussians, while $N_\eps(f;I)$ measures the cost of achieving uniform error $\eps$. The infimum is critical here, since (unlike degree-$N$ rational functions) $N$-term Gaussian sums are not closed in the uniform norm.

Our first result determines the sharp rate of Gaussian approximation for piecewise analytic functions, as well as how any `near-optimal' approximant must distribute its terms among the joins:
\begin{samepage}
\begin{theorem}[Sharp approximation of piecewise analytic targets]\label{thm:piecewise-analytic-sharp-count}
Let $f$ be real and continuous on $I$, with finitely many analytic pieces, and with
each branch analytic across the endpoints of its closed piece. At every
nonanalytic interior join $b_i\in I$, let $m_i\ge1$ be the first unmatched
derivative order. Suppose there is at least one such join and set
$S=\sum_i m_i^{-1}$, $\kappa=\pi/\sqrt S$. Then
\[
 -\log E_N(f;I)=\kappa\sqrt N+o(\sqrt N).
\]
For every sequence attaining this leading rate, write $c_{j,N}$ and
$y_{j,N}$ for the centers and widths. Then for each fixed $t>0$,
\label{thm:intro-populations}
\[
 \frac1N\#\{j:(c_{j,N}-b_i)^2+y_{j,N}^2<e^{-2t\sqrt N}\}
 \longrightarrow\frac{(\kappa-m_it)_+^2}{m_i\pi^2},
\]
writing $(q)_+ = \max(q,0)$. In particular, a ball of radius $N^{-1}$ about $(b_i,0)$ contains a fraction $m_i^{-1}/S + o(1)$ of the total pairs $(c_{j,N},y_{j,N})$.
\end{theorem}
\end{samepage}

For instance, in approximating $|x|$ on $[-1,1]$, the optimal error satisfies
\[-\log E_N(|x|;[-1,1]) = \pi\sqrt{N} + o(\sqrt{N}).\]
In general, the approximation rate is determined by the optimal distribution of terms among multiple joins or singularities. For
$f(x)=|x+1|+(x)_+^2+(x-1)_+^3$ on $[-2,2]$, for instance, the three orders are
$1,2,3$, the population fractions are $6/11,3/11,2/11$, and the leading error exponent is $\pi\sqrt{6N/11}$.
\cref{thm:canonical-sharp-count} extends this result to fractional powers and canonical logarithmic terms, including asymmetric joins of each. For instance, it follows from the theorem that, for any non-integer $\alpha>0$, one has
\[-\log E_N(|x|^{2\alpha};[-1,1]) = \pi\sqrt{2\alpha N} + o(\sqrt{N}).\]

\begin{figure}
\centering\includegraphics[width=.72\textwidth]{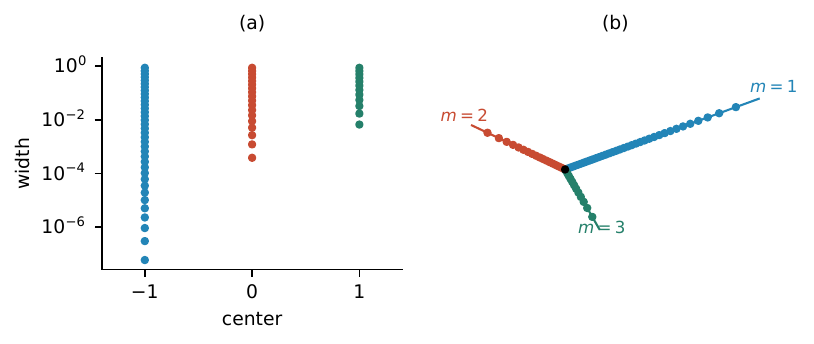}
\caption{A $66$-point quantile model for orders $1,2,3$, with populations
$36,18,12$. (a) Center--width points in the half-plane. (b) The same points on a star in the rescaled hyperbolic plane.}
\label{fig:population-overview}
\end{figure}

Our second theorem characterizes the parameter distribution of Gaussian approximants attaining the sharp rate. For this, we represent a single Gaussian $\exp(-(x-c_j)^2/y_j^2)$ by the point $z_j=c_j+iy_j$ in the
hyperbolic upper half-plane $\HH$, with metric
\[ds^2 = y^{-2}(dx^2 + dy^2),\qquad d_{\HH}(z_1,z_2) = 2\op{arsinh}\frac{|z_1-z_2|}{2\sqrt{y_1y_2}}.\]
For normalized Gaussians, this corresponds to the Fisher information metric (up to a factor of 2) between kernels. We show that any `near-optimal' sequence of Gaussian approximants, i.e., a sequence attaining the sharp rate of \cref{thm:piecewise-analytic-sharp-count}, must converge to a measured star in a rescaled hyperbolic metric:

\begin{theorem}[The limiting star]\label{thm:intro-star}
Under the hypotheses of \cref{thm:piecewise-analytic-sharp-count}, consider any sequence
attaining the sharp rate. After deleting $o(N)$ original terms, all
retained shapes lie within hyperbolic distance $O(\log N)$ of the
vertical lines through the joins. Divide hyperbolic distances by
$\sqrt N$ and give each retained term mass $1/N$. The resulting
measured spaces converge to a star with its path metric, with arm $i$ of length $\kappa/m_i$
and mass density
\[
 \frac{2(\kappa-m_i t)}{\pi^2}\,dt,
 \qquad 0\le t\le \kappa/m_i .
\]
\end{theorem}
\cref{cor:star-certificate} specifies the metric and mass convergence and extends the result to fractional and logarithmic powers. Our three-join example is illustrated in \cref{fig:population-overview}.

We note that much is already known about Gaussian approximation in
particular limits. For one, uniform approximation of
even functions by centered Gaussians is equivalent, under the change of
variable $u=x^2$, to uniform approximation by
sums of decaying exponentials. Optimal exponential approximants can be identified via an alternation criterion, much like rational approximants \citep{Rice1962}; \citet{Kammler1976} leverages this property to prove existence and positivity of the optimal approximant for completely monotone targets. \citet{Beylkin2005,Beylkin2010} develop quadrature-based constructions for exponential approximation of other target classes, an approach we leverage in our own analysis. We also note that centered Gaussian expansions have a long history in quantum chemistry
\citep{Braess1995,McKemmish2012,Bachmayr2014} and other sciences~\citep{Cappellari2002}.

Approximation by Gaussians of fixed width (and free centers) can also
be related to exponential approximation---indeed, factoring out the common
centered Gaussian turns the problem into uniform exponential
approximation under a weighted norm. \citet{Erdelyi2006,Erdelyi2009}
prove Bernstein and Remez inequalities for such fixed-width Gaussian
sums. Finally, when both centers and widths are free, \citet[Theorem~12]{Hangelbroek2010} obtain a uniform error bound of
order $N^{-s/d}$ for a Besov class of smoothness $s$ on $\RR^d$.

We make further progress in the present work, determining the sharp approximation rate for each target and showing how it constrains the placement of terms. We first study approximation by exponential sums, constructing them by positive quadrature in \cref{sec:scalar-cost} and proving a lower bound for the approximation rate in \cref{sec:scalar-halfline}. We use this lower bound to prove the sharp leading exponent $\pi\sqrt{2\beta n}$ for the uniform approximation of $t^{-\beta}$ by exponential sums, improving the upper bound of \citet[Section~4.3]{Braess2009} and resolving a conjecture of \citet{Braess2005,Braess2026}. We develop the upper bound on $E_N$ in
\crefrange{sec:transport}{sec:targets-upper}. Our construction
uses a quadrature rule whose centers move with its widths, so that a
single approximant can resolve both sides of an asymmetric join. We then turn to the lower bound in \crefrange{sec:comparison-geometry}{sec:census}, which is somewhat more involved. The lower bound uses a gap in the widths to control the broad part of a signed sum
despite cancellation. This lets us test the fit near one join and over
one range of scales at a time, and assign each resulting lower bound to
a disjoint group of original terms. At the sharp rate, these lower bounds
account for all (but a vanishing fraction) of the terms. In \cref{sec:measured-star}, we show how these counts determine the measured star.

We close with three applications. In \cref{sec:applications}, we use restrictions to lines to obtain sharp counts for multivariate Gaussian approximation of radial Mat\'ern profiles and intersecting creases. In \cref{sec:rational-census}, we apply our strategy to the rational setting, where contour integration plays the role of separating contributions at different scales. For piecewise analytic targets, we obtain the sharp leading rate and a radial pole law for every sequence attaining it. Finally, in \cref{sec:outlook}, we use the half-line law to study Gaussian approximation of algebraic tails on the line. When a function has two tails with the same analytic expansion, we show that the increasingly broad Gaussians in a near-optimal sequence of approximants give one additional arm to our measured star, directed upward.

%% file: sections/02_scalar_construction.tex
\section{Positive exponential approximation}
\label{sec:scalar-cost}

We first show how to efficiently approximate a Laplace transform by a finite exponential sum. Under the change of variable $u=x^2$, this construction will correspond to the approximation of canonical symmetric targets by a sum of centered Gaussians.

For $\beta\in\RR$ and $u>0$, define
\begin{equation}\label{eq:high-source-model}
 H_\beta(u)=\int_1^\infty e^{-s u}s^{-\beta-1}\,ds.
\end{equation}
For $\beta>0$ this extends continuously to $u=0$, with maximum value $H_\beta(0)=1/\beta$. We will use $H_\beta$ to represent a canonical cusp when constructing Gaussian approximants; for instance, when $0<\beta<1$, we have
\[H_\beta(u)-H_\beta(0)\sim\Gamma(-\beta)u^\beta,\qquad H_\beta((x-b)^2)-H_\beta(0)\sim\Gamma(-\beta)|x-b|^{2\beta}.\]
\cref{fig:model-h} shows the corner that appears for $H_{1/2}$. Our first result in this section is an efficient approximation of these targets by exponential sums with positive weights:

\begin{figure}[tp]
\centering\includegraphics[width=.88\textwidth]{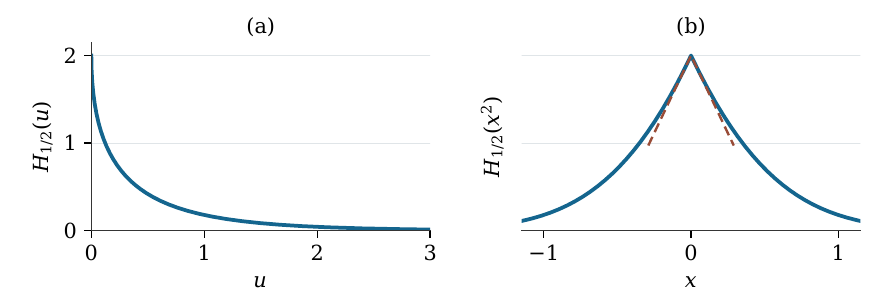}
\caption{(a) The scalar model $H_{1/2}$ starts at $H_{1/2}(0)=2$ and
falls rapidly. (b) The substitution $u=x^2$ turns the square-root term
at $u=0$ into a corner. The dashed curve shows the leading local
approximation $2-2\sqrt{\pi}\,|x|$.}
\label{fig:model-h}
\end{figure}

\begin{theorem}[Positive approximation of a power-law source]\label{thm:positive-power-law-approximation}
Fix $\beta>0$.  For $H_\beta$ as defined by \cref{eq:high-source-model}, there exists a positive exponential
approximant
\[Q(u)=\sum_{j=1}^n w_j e^{-s_j u},\qquad w_j>0,\quad s_j\geq 1,\]
with uniform error strictly below $e^{-L}$ on $u\ge0$, and term count
\begin{equation}\label{eq:high-source-count}
 n\le\frac{L^2}{2\beta\pi^2}+O(L\log(L+2)).
\end{equation}
The construction can preserve
the source mass, i.e., $\sum_j w_j=H_\beta(0)$.
The same construction also applies to any Laplace transform of the form
\[H(u)=\int_1^\infty e^{-su}f(s)\,ds,\qquad f(s)\geq 0,\quad f(s) \leq Cs^{-\beta-1},\]
with $C>0$.
\end{theorem}

For compactly supported $f(s)$, transformed
Gaussian quadrature already gives geometric convergence
\citep[Theorem~2.14]{Koyama2023}. Here, we require arbitrarily large rates $s$ in order to resolve a cusp at $u=0$, so these existing estimates do not immediately apply.

We first show how to select interpolation points, i.e., the points at which $H-Q$ vanishes. Write $s=e^v$, so the model source measure becomes $e^{-\beta v}\,dv$. A unit interval near $v$ carries mass of order $e^{-\beta v}$, suggesting a logarithmic accuracy requirement of $(L-\beta v)_+$ at this scale. The kernel $e^{-su}$ changes appreciably when $su$ is of order one, so the corresponding log time is $-\log u\simeq v$. We record the integrated logarithmic accuracy requirement up to depth $U\geq0$, with a factor of $\pi^{-2}$ that will be convenient later:
\begin{equation}\label{eq:scalar-area}
 A_\beta(L,U)=\frac1{\pi^2}\int_0^U(L-\beta v)_+\,dv
 =\frac{L^2-(L-\beta U)_+^2}{2\beta\pi^2},\qquad (q)_+=\max(q,0).
\end{equation}
Next, on the logarithmic time scale, define the kernel
\begin{equation}\label{eq:log-kernel}
 k(v)=\log\coth\frac{|v|}{2}
 =2\sum_{\substack{j\ge1\\j\text{ odd}}}\frac{e^{-j|v|}}{j},
 \qquad a_0=\int_{\RR}k(v)\,dv=\frac{\pi^2}{2}.
\end{equation}
As the proof of \cref{thm:positive-power-law-approximation} will show, an interpolation point at $v_j$ contributes a factor $\exp(-k(v-v_j))$ to the error bound. A local density $\rho$ of zeros therefore contributes roughly $-a_0\rho$ to the local logarithmic error, suggesting that the density of interpolation points should be chosen according to the logarithmic accuracy requirement $(L-\beta v)_+/a_0$. The following lemma quantifies this principle:

\begin{samepage}
\begin{lemma}\label{lem:logarithmic-interpolation-points}
Fix $\beta>0$, let $L$ be sufficiently large, and write $A=-\log(4L)$. There are distinct points $v_1<\cdots<v_m$ with
\begin{align}
 m&=\frac{L^2}{\beta\pi^2}+O_\beta(L\log(L+2)),\label{eq:quantile-count}\\
 \sum_{j=1}^m k(v-v_j)&\ge L-\beta v-C_\beta\log(L+2),
 \qquad A\le v\le L/\beta.\label{eq:quantile-cover}
\end{align}
\end{lemma}
\end{samepage}
\begin{proof}
Let $B=3\log(L+2)$, and consider the left-padded density
\[
 \rho(s)=\frac{(L-\beta s)_+}{a_0}\mathbf1_{[A-B,\,L/\beta]}(s).
\]
Let $M_0=\int\rho$ and $m=\lceil M_0\rceil$. Let $v_j$ be the midpoint quantiles of $\rho$, so that $v_j$ is the point where the cumulative mass of $\rho$
equals $(j-\tfrac12)M_0/m$. Now, the mass of $\rho$ on $[0,L/\beta]$ is $2A_\beta(L,L/\beta)=L^2/(\beta\pi^2)$, and extending to $A-B$ adds $O(\log(L+2))$ length at density $O_\beta(L)$, so we deduce \cref{eq:quantile-count}.
 \cref{fig:interpolation-influence} shows how these quantiles concentrate the interpolation points.

\begin{figure}[tp]
\centering
\twopanelgraphic{.8\textwidth}{0bp}{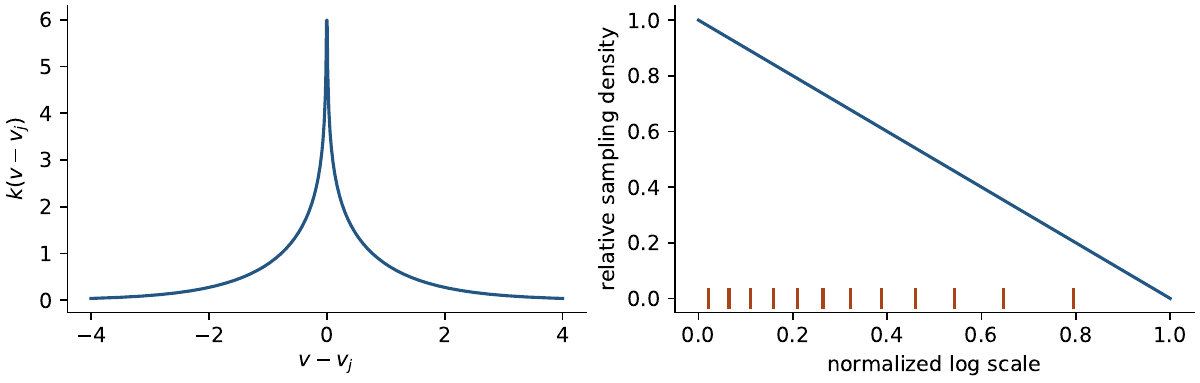}
\caption{(a) A residual zero at $v_j$ contributes the displayed kernel
$k(v-v_j)$ to the negative logarithmic error, strongest near the interpolation point $v_j$. (b) Equal increments of
cumulative mass produce closer interpolation times where the
target density is larger.}
\label{fig:interpolation-influence}
\end{figure}

Next, since the unrestricted density $\rho_\infty(s)=(L-\beta s)_+/a_0$ is convex, Jensen's inequality implies $(k*\rho_\infty)(v)\ge a_0\rho_\infty(v)$ for all $v$. For $v$ in the range of \cref{eq:quantile-cover}, any positive mass
discarded when passing from $\rho_\infty$ to $\rho$ lies at least a distance $B$
away from $v$. The exponential decay of $k$ thus bounds the discarded
convolution by $O_\beta((L+|A|+B)e^{-B})$.

At every $s$, the number of quantiles at or to the left of $s$ differs from the cumulative mass by at most $2$: rounding the total
mass costs less than one, and taking midpoints costs at most one more. Write $\xi=\sum_j\delta_{v_j}$ for their counting measure. Let $k_B=\min(k,B)$ be the logarithmic kernel capped at height $B$, and note that its total variation is $2B$. Integration by parts thus yields
\[
 \left|\int k_B(v-s)\,[d\xi(s)-\rho(s)\,ds]\right|\le 4B.
\]
The cap removes at most $O(e^{-B})$ from the integral of $k$, since
$k(v)=\log(2/|v|)+O(v^2)$ near zero. We thus find
\[\sum_j k(v-v_j) - (k*\rho)(v) \geq -4B - O(\|\rho\|_\infty e^{-B}).\]
Combining this with the preceding estimate on $k*\rho - k*\rho_\infty$ proves
\cref{eq:quantile-cover}.
\end{proof}

To obtain the additional factor $1/2$ in \cref{eq:high-source-count}, we need to fit (approximately) two interpolation conditions per exponential term. Fortunately, existing quadrature rules for extended Chebyshev systems already achieve this benchmark:

\begin{lemma}
\label{lem:half-count-quadrature}
For a finite positive measure on a compact interval, there is a positive quadrature formula
exact on $m$ distinct exponentials $e^{-t_js}$, $t_j>0$, and on
$1,s,\ldots,s^K$, with at most $\lceil(m+K+1)/2\rceil$ nodes in the interval.
Exactness on constants preserves the total mass.
\end{lemma}
\begin{proof}
For a nonzero measure on an interval of positive length, the test
functions form an extended Chebyshev system by \citet[Theorem~9]{Aldaz2009},
with exponent $0$ of multiplicity $K+1$ and simple exponents $-t_j$.
If the dimension is odd, add $s^{K+1}$. Generalized Gaussian quadrature
for the resulting $2n$ functions gives a positive rule with at most $n$
nodes \citep[Chapter~II]{Karlin1966}
\citep[Theorems~2.1 and~2.3]{Huybrechs2017}.
\end{proof}

\begin{proof}[Proof of \cref{thm:positive-power-law-approximation}]
We work with a density $f$ bounded by $Cs^{-\beta-1}$ on $[1,\infty)$, which implies the specific case of $H_\beta$. Set $\bar L=L+D\log(L+2)$ and $d=e^{-\bar L/\beta}$, with $D$ fixed later. Define the truncated measure
\[d\mu(s) = f(s)\mathbf1_{[1,\,d^{-1}]}(s)\,ds,\qquad H(u)=\int e^{-su}\,d\mu(s),\]
which discards only a mass of $O_\beta(d^\beta)$ as compared to $f$.

Now, apply \cref{lem:logarithmic-interpolation-points} with budget $\bar L$. Under the change of variable $t=e^{-v}$, the estimate \cref{eq:quantile-cover} applies over the range $t\in[d,4L]$. We write $\{t_j\}$ for the resulting interpolation
times $e^{-v_j}$ along with the auxiliary times
$\cT=\{e^{-k}:0\le k\le\lfloor\log(1/d)\rfloor,\ k\in\ZZ\}$, which will be used to bound the $\beta$-moment of the approximant's source measure. After merging duplicates, the auxiliary times add at most $O_\beta(\bar L)$ conditions. In all, there are
\[
 m=\frac{\bar L^2}{\beta\pi^2}+O_\beta(\bar L\log(\bar L+2))
  =\frac{L^2}{\beta\pi^2}+O_{\beta,D}(L\log L)
\]
total interpolation times.

Set $\ell=\lceil\beta\rceil-1$ and apply
\cref{lem:half-count-quadrature} on $[1,d^{-1}]$ to the functions
$e^{-t_js}$ and $1,s,\ldots,s^\ell$. Let $\nu=\sum_jw_j\delta_{s_j}$
be the resulting positive discrete measure, and $Q$ its Laplace transform. This
gives $Q(t_j)=H(t_j)$ and matches the ordinary moments (or equivalently, derivatives at $t=0$) through degree
$\ell$, using at most $\lceil(m+\ell+1)/2\rceil$ nodes.

We now aim to bound the residual over the open right half-plane. Because the moments through degree $\ell$ agree between $H$ and $Q$, subtracting the Taylor polynomial through degree $\ell$ from the Laplace kernel $e^{-sz}$ leaves the residual unchanged:
\begin{equation}\label{eq:laplace-taylor-residual}
    H(z)-Q(z) = \int_1^\infty e^{-sz}\,d(\mu-\nu)(s) = (-1)^{\ell+1}\int_1^\infty R_\ell(sz)\,d(\mu-\nu)(s),
\end{equation}
where we define the signed Taylor remainder, positive for real $w>0$, by
\[
 R_\ell(w)=(-1)^{\ell+1}\left(e^{-w}-\sum_{j=0}^\ell(-w)^j/j!\right)
 =\frac{w^{\ell+1}}{\ell!}
       \int_0^1(1-v)^\ell e^{-vw}\,dv.
\]
For $|z|\le1$ and $\op{Re} z\ge0$, the integral representation gives
$|R_\ell(z)|\le C_\beta |z|^{\ell+1}$. For $|z|\ge1$, $|e^{-z}|\le1$ and the polynomial in the definition give
$|R_\ell(z)|\le C_\beta|z|^\ell$. Since $\ell<\beta\le\ell+1$, these
two bounds imply $|R_\ell(z)|\le C_\beta|z|^\beta$ whenever $\op{Re} z\ge0$.

Integrating this residual bound over $s$ requires the $\beta$-moment of each measure. For $\mu$, the hypothesized density bound on $f$ gives
\[
 M_\beta=\int_1^{d^{-1}}s^\beta\,d\mu(s)
 \le C\log(1/d)=O_\beta(L).
\]
Unfortunately, the moment-matching conditions do not immediately yield the $\beta$-moment of $\nu$, since $\beta$ lies above the matched degrees. We instead bound it using finite interpolation times. For $s\in[1,d^{-1}]$, the auxiliary interpolation time
$\tau=e^{-\lfloor\log s\rfloor}\in\cT$ satisfies $1\le\tau s<e$. Since $R_\ell$ is strictly positive on the real interval $[1,e]$, there exists $c_\beta>0$ such that $\tau^{-\beta}R_\ell(\tau s)\ge c_\beta s^\beta$ on $[1,d^{-1}]$. For every other time $\tau\in\cT$, our above estimate on $R_\ell$ yields $0\le R_\ell(\tau s)\le C_\beta \tau^\beta s^\beta$. Thus
\[
 \Psi(s)=\sum_{\tau\in\cT}\tau^{-\beta}R_\ell(\tau s),
 \qquad c_\beta s^\beta\le\Psi(s)\le C_\beta|\cT|s^\beta
\]
for all $s\in[1,d^{-1}]$. Each term in $\Psi$ is a linear combination of a matched exponential and monomials up to degree $\ell$. Consequently, the two measures integrate $\Psi$ to the same value. We thus find
\[
 \int s^\beta\,d\nu(s)
 \le c_\beta^{-1}\int\Psi\,d\nu
 = c_\beta^{-1}\int\Psi\,d\mu
 \le C_\beta|\cT|M_\beta
 =O_\beta(L^2).
\]
Applying our upper bound on $R_\ell$ to \cref{eq:laplace-taylor-residual} then gives
\[
 |H(z)-Q(z)|
 \le C_\beta|z|^\beta\int s^\beta\,d(\mu+\nu)(s)
 \le C_\beta L^2|z|^\beta.
\]

The normalized residual $G(z) = (H(z)-Q(z))/z^\beta$ is bounded and holomorphic on the right half-plane using the branch of $z^\beta$ positive on the positive real axis,
with $G(t_j)=0$ at the matching times. We factor out the Blaschke product
\[G(z) = \tilde{G}(z)\prod_j\left(\frac{z-t_j}{z+t_j}\right),\]
noting that division by a finite half-plane Blaschke product does not increase the supremum norm \citep[proof of Theorem~4.3]{Braess2026}. Multiplying back by $t^\beta$ gives
\begin{equation}\label{eq:laplace-blaschke-bound}
|H(t)-Q(t)|\le C_\beta L^2t^\beta
 \prod_j\left|\frac{t-t_j}{t+t_j}\right|.
\end{equation}
As before, write $v=-\log t$, so the estimate \cref{eq:quantile-cover} holds for $t\in[d,4L]$. We find
\[
 -\log\prod_j\left|\frac{t-t_j}{t+t_j}\right|
 =\sum_j k(v+\log t_j)\ge\sum_i k(v-v_i),
\]
recalling that $v_i$ includes only the quantile times.
By \cref{eq:quantile-cover}, the contribution from the quantile times is at
least $\bar L-\beta v-C_\beta\log(\bar L+2)$. Furthermore, since $\bar L\le2L$ for large $L$, we have $C_\beta\log(\bar L + 2)\leq C_\beta'\log(L+2)$ with $C_\beta'$ independent of $D$. Inserting this back into \cref{eq:laplace-blaschke-bound}, we find
\[
 |H(t)-Q(t)|\le C_\beta L^{C_\beta'+2}e^{-\bar L},
 \qquad d\le t\le4L,
\]
and selecting $D>C_\beta'+4$ makes this error $o(e^{-L})$.

The two ends use simpler bounds. For $0<t<d$, the half-plane bound
alone gives 
\[|H(t)-Q(t)|\leq C_\beta L^2 t^\beta \leq C_\beta L^2 d^\beta = C_\beta L^2 e^{-\bar L}.\]
To bound the residual for $t>4L$, note that both $\mu$ and $\nu$ are supported on $[1,d^{-1}]$. Hence
\[
 |H(t)-Q(t)|\le2\mu([1,d^{-1}])e^{-t}=O(e^{-4L}).
\]
Finally, we can add the mass discarded in passing from $f$ to $\mu$ to any exponential term already in the sum. If necessary, use a new mode at rate one. This preserves the full mass, adds at most one term, and increases the error bound by at most twice the discarded mass, which is $O(d^\beta)=o(e^{-L})$.
\end{proof}

%% file: sections/03_scalar_halfline.tex
\section{Scalar obstructions to exponential approximation}
\label{sec:scalar-halfline}
The construction in \cref{sec:scalar-cost} gives an upper bound on the
cost of approximating a Laplace transform (of a positive density with an
algebraic tail) by a finite exponential sum. Here, we show that the
leading term count in \cref{thm:positive-power-law-approximation} is
optimal over a large class of targets, allowing mixed signs and arbitrary
cancellation. We apply this bound to obtain the sharp rate for
approximating $t^{-\beta}$ on $[1,\infty)$, settling a conjecture of \citet{Braess2026}.

Now, write the target and approximant as
\[
 H(u)=\int_0^\infty e^{-su}\,d\mu(s),\qquad
 Q(u)=\sum_{j=1}^n w_j e^{-s_j u}.
\]
The measure $\mu$ is positive and $H$ is finite for $u>0$, but now the
weights $w_j$ and rates $s_j$ of the fit may be arbitrary real numbers. We allow $0\in\supp\mu$ in order to deduce the result for $t^{-\beta}$ on the half-line; this generalization is not necessary for our primary results.

Below, we measure uniform error over a chosen range $u\in[\ell,4b]$, with $0<\ell< b$. We also consider the uniform error weighted by $u^\sigma$, where $\sigma\geq 0$. We will only need the cases $\sigma=0,1/2$ for our later analysis; these will correspond to the approximation of even and odd cusps, respectively.

\begin{theorem}\label{thm:observed-scalar-obstruction}
Suppose $d\mu(s)\ge c_*s^{r-1}\,ds$ for
$s\ge s_-$, where $c_*>0$ and $0\le s_-\le 1/(8b)$.
Fix $\sigma\ge 0$ with $r\ne\sigma$, and set $\beta=|\sigma-r|$. If $Q$
approximates $H$ on $[\ell,4b]$ with $u^\sigma$-weighted uniform error
at most $\eps>0$, then
\begin{equation}\label{eq:observed-scalar-bound}
 n\ge A_{\beta}\!\bigl(L,\log(b/\ell)\bigr)
      -O\!\bigl(L\log(L+2)\bigr),
 \qquad
 L=\log\!\left(\frac{\max_{\ell\le u\le b}u^{\sigma-r}}{\eps}\right).
\end{equation}
The bound holds uniformly in $\ell$, $b$, and $\eps$ for sufficiently
large $L$, with constants depending only on $\sigma$, $r$, and $c_*$.
\end{theorem}
\begin{proof}
Put $U=\log(b/\ell)$. At each source scale $a>0$ we construct a test whose
Laplace transform vanishes at the fitting rates and is nonnegative on the
source. Set
\[
 \delta=\frac a{n+1},\qquad c_j=|s_j|+\delta,\qquad
 h=\frac{4\log(n+2)}{\delta}.
\]
The shifts allow negative fitting rates, and the exponential cutoffs keep the test
supported on a bounded interval. Define the factors and the test transform
\begin{equation}\label{eq:compact-dual-transform}
 F_j(z)=\frac{z-s_j}{z+c_j}(1-e^{-(z+c_j)h}),\qquad
 Z_a(z)=\left(\int_{1/a}^{2/a}e^{-zu}\,du\right)\prod_{j=1}^nF_j(z)^2.
\end{equation}
The inverse Laplace transform of $F_j$ is the measure
$\delta_0-e^{-c_jh}\delta_h-(c_j+s_j)e^{-c_ju}\mathbf1_{[0,h]}(u)du$,
supported on $[0,h]$. The factor supported on $[1/a,2/a]$ and the $2n$ factors thus give
an inverse transform $\phi_a$ supported in $[1/a,T_n/a]$, where
$T_n=4+8n(n+1)\log(n+2)$. On the imaginary axis,
$|F_j(i\omega)|\le1+(n+2)^{-4}$ because $c_j\ge|s_j|$ and
$c_j h\ge4\log(n+2)$. The box has $L^2$ norm $a^{-1/2}$. Applying Plancherel to the product and
then using Cauchy--Schwarz on its support gives
\begin{equation}\label{eq:compact-dual-norm}
 \|\phi_a\|_2\le Ca^{-1/2},\qquad
 \int u^{-\sigma}|\phi_a(u)|\,du\le C\sqrt{T_n}\,a^{\sigma-1}.
\end{equation}

For $T_n/(4b)\le a\le1/\ell$, the test is supported in $[\ell,4b]$.
Its transform satisfies $Z_a(s_j)=0$ for every fitting rate and
$Z_a(s)\ge0$ for $s\ge0$. Thus
\begin{equation}\label{eq:dual-source-pairing}
 0\le\int Z_a(s)\,d\mu(s)
 =\int(H-Q)(u)\phi_a(u)\,du
 \le C\eps\sqrt{T_n}\,a^{\sigma-1}.
\end{equation}
The exchange of integrals is justified by the absolute bound
$H(1/a)\|\phi_a\|_1$.

For $a/e\le s\le ea$, the integral factor in
\cref{eq:compact-dual-transform} is at least $c/a$, and
$1-e^{-(s+c_j)h}\ge1-(n+2)^{-4}$. The remaining product satisfies
\begin{align*}
 \prod_j\left(\frac{s-s_j}{s+c_j}\right)^2
 &=\prod_{s_j>0}\left(\frac{s-s_j}{s+s_j}\right)^2
   \prod_j\left(1+\frac{\delta}{s+|s_j|}\right)^{-2}\\
 &\ge e^{-2e}\prod_{s_j>0}\left(\frac{s-s_j}{s+s_j}\right)^2.
\end{align*}
The source lower bound applies throughout this band because
$s_-\le1/(8b)<1/(eb)\le a/e$.
The density lower bound and \cref{eq:dual-source-pairing} yield
\[
 \int_{a/e}^{ea}s^{r-1}
       \prod_{s_j>0}\left(\frac{s-s_j}{s+s_j}\right)^2ds
       \le C\eps\sqrt{T_n}\,a^\sigma.
\]

With $v=\log s$, the factor $((s-s_j)/(s+s_j))^2$ for a positive rate
is $\exp[-2k(v-\log s_j)]$, with the same kernel $k$ as in
\cref{eq:log-kernel}. Thus
\[
 P(v)=2\sum_{s_j>0}k(v-\log s_j),\qquad
 \int_{\RR}P(v)\,dv=\pi^2 n_+,
\]
where $n_+$ counts the positive rates with multiplicity. Under
$s=ae^z$, the factor $e^{rz}$ on $|z|\le1$ is bounded above and below
by positive constants depending only on $r$. Applying Jensen's inequality to the nonnegative $P$ gives
\begin{equation}\label{eq:dual-jensen}
 \frac12\int_{\log a-1}^{\log a+1}P(v)\,dv
 \ge\left(\log\frac{a^{r-\sigma}}{\eps}-\frac12\log T_n-C\right)_+.
\end{equation}
Integrate \cref{eq:dual-jensen} over $T_n/(4b)\le a\le1/\ell$ in
$d\log a$. The left side is at most $\pi^2n_+$. On the full range
$1/b\le a\le1/\ell$, the height $\log(a^{r-\sigma}/\eps)$ is affine in
$\log a$ with slope $r-\sigma$. Starting at its larger endpoint, it reads
$L-\beta v$ over a log-distance $0\le v\le U$. Its positive area is
$\pi^2A_\beta(L,U)$.

The support restriction cuts off at most $\log(T_n/4)$ of this
interval, at a height at most $L$. The subtraction on the right of
\cref{eq:dual-jensen} lowers the height by $O(\log T_n)$ over a length
at most $L/\beta$. Together these losses cost $O(L\log T_n)$ in area,
even if the allowed interval is empty. Thus
$n_+\ge A_\beta(L,U)-CL\log(n+2)$.
If $n\ge A_\beta(L,U)$ we are done; otherwise
$n<A_\beta(L,U)\le L^2/(2\beta\pi^2)$, so
$\log(n+2)=O_\beta(\log(L+2))$. Now $n\ge n_+$ gives the claimed bound.
\end{proof}

Of course, this result implies the particular case $H=H_\beta$. Take $r=-\beta$, $\sigma=0$, and $s_-=1$, with $b\leq 1/8$. Then any fit with uniform error $\eps$ on $[\ell,4b]$ requires at least
$A_\beta(L,U)-O_\beta(L\log(L+2))$ terms, where $L=\log(b^\beta/\eps)$
and $U=\log(b/\ell)$. The choice of $U$ corresponds to the restricted observation interval $[\ell,4b]$. 

We can also consider fitting $H_\beta$ on $[0,T]$, $0<T\le\infty$, with desired uniform error $\eps$. For this, take
$b=\min(T,1)/8$ and $\ell=b\eps^{1/\beta}$, so that $L=-\log\eps + O_{\beta,T}(1)$ and $U=-\log(\eps)/\beta$: to leading order, this interval captures the
whole area $A_\beta$. Together with \cref{thm:positive-power-law-approximation},
this gives a sharp count of $L^2/(2\beta\pi^2)+o(L^2)$, or
equivalently a best $n$-term error of
$\exp[-\pi\sqrt{2\beta n}+o(\sqrt n)]$.

We now prove the same sharp law for $t^{-\beta}$ on $[1,\infty)$. \cref{thm:observed-scalar-obstruction} provides a lower bound, but our corresponding upper bound in the preceding section no longer applies. For $H_\beta$, the large source rates resolve the cusp at
$u=0$. For $t^{-\beta}$, rates near zero produce the algebraic tail as
$t\to\infty$, so the relevant log-rate variable is $v=-\log s$.

\begin{theorem}[Sharp half-line exponential approximation]
\label{thm:halfline-exponential}
For $\beta>0$, let $n_\beta(L)$ be the least number of exponentials with
real weights and positive rates needed to approximate $t^{-\beta}$ on
$[1,\infty)$ with uniform error strictly below $e^{-L}$. Then
\[
 n_\beta(L)=\frac{L^2}{2\beta\pi^2}+O_\beta(L\log(L+2)).
\]
Positive weights suffice for the upper bound.
\end{theorem}

Equivalently, the best $n$-term error $e_n(\beta)$ satisfies
\[
 -\log e_n(\beta)=\pi\sqrt{2\beta n}+O_\beta(\log(n+2)).
\]
The leading constant improves the upper-bound exponent $\pi\sqrt{\beta n}$
proved by \citet[Section~4.3]{Braess2009} and matches the numerical
prediction of \citet[Section~4.2.2]{Braess2026}.

For the upper bound we need a quadrature formula whose node density
decreases with $v$. The nodes are the points where a quadratic phase
takes integer values. The proof uses the classical cotangent contour
argument \citep[Section~5]{TrefethenWeideman2014}; see also
\citet[Sections~3--4]{HuybrechsTrefethen2024} on tapered spacing.

\begin{lemma}\label{lem:phase-quadrature}
Let $\gamma,d>0$, $a<B$, and $A-\gamma B\ge1+\gamma d$. Define
the quadratic phase by
\[
 \Phi(a)=\tfrac12,\qquad \Phi'(z)=\frac{A-\gamma z}{2\pi d}.
\]
If $\Phi(B)=n+\tfrac12$ for an integer $n\ge1$, let
$\Phi(v_j)=j$ for $1\le j\le n$. For $f$ holomorphic near
$[a,B]+i[-d,d]$,
\begin{equation}\label{eq:phase-quadrature}
\begin{aligned}
 \left|\int_a^B f(v)\,dv-
       \sum_{j=1}^n\frac{f(v_j)}{\Phi'(v_j)}\right|
 &\le\int_a^B\frac{|f(v+id)|+|f(v-id)|}{e^{A-\gamma v}-1}\,dv\\
 &\quad+\frac32\int_{-d}^d(|f(a+iy)|+|f(B+iy)|)\,dy.
\end{aligned}
\end{equation}
Moreover $n\le(A-\gamma a)^2/(4\pi d\gamma)$.
\end{lemma}
\begin{proof}

Integrate $f(z)\cot(\pi\Phi(z))/(2i)$ around the positively oriented
rectangle. For $z=v+iy$,
\[
 \op{Im}\Phi(v+iy)=\frac{(A-\gamma v)y}{2\pi d}.
\]
Since $A-\gamma v>0$ on the rectangle, $\Phi(z)$ can be an integer
only on the real axis. There $\Phi$ increases from $1/2$ to $n+1/2$,
so the poles lie at $v_1,\ldots,v_n$. The residue of
$\cot(\pi\Phi(z))$ at $v_j$ is $1/(\pi\Phi'(v_j))$.
The contour integral therefore equals the quadrature sum,
with positive weights since $\Phi'(v_j)>0$.

On the upper and lower edges, replace $\cot(\pi\Phi)$ by $-i$ and $i$,
respectively. The orientation then makes their contributions the
average of the two integrals of $f$ taken from left to right. The
bound
\[
 |\cot(\pi\Phi(v\pm id))\pm i|\le
 \frac{2}{e^{A-\gamma v}-1}
\]
gives the first error term in \cref{eq:phase-quadrature}, including
the factor $1/(2i)$ in the contour integral.

On a vertical edge $t=a$ or $B$, the real endpoint value $\Phi(t)$ is
half-integral. Write
\[
 \pi\Phi(t+iy)=\pi\Phi(t)+u+iw,\qquad
 u=\frac{\gamma y^2}{4d},\quad w=\frac{(A-\gamma t)y}{2d}.
\]
If $|w|\ge1$, the modulus of the cotangent is at most $\coth 1<2$.
Otherwise $|u|\le\gamma d|w|/[2(A-\gamma t)]<1/2<\pi/4$.
Because the endpoint phase is half-integral, the cotangent has
modulus $|\tan(u+iw)|$, which is at most one in that range of $u$.
Thus the vertical pieces of the contour cost at most the integral
of $|f|$ along the two vertical edges.

Cauchy's theorem on the upper and lower half rectangles shows that
replacing the horizontal average by the real integral costs at most
half that same vertical integral. Adding the two vertical costs
proves \cref{eq:phase-quadrature}.

The count is the integral of the linear density $\Phi'$ from $a$
to $B$. Extending this integral to the point where the density vanishes
gives
\[
 n=\Phi(B)-\Phi(a)\le\Phi(A/\gamma)-\Phi(a)
   =\frac{(A-\gamma a)^2}{4\pi d\gamma}.
\]
\end{proof}

\begin{proof}[Proof of \cref{thm:halfline-exponential}]
Start from the power-source representation
\[
 t^{-\beta}=\frac1{\Gamma(\beta)}
             \int_0^\infty e^{-st}s^{\beta-1}\,ds.
\]

Apply \cref{thm:observed-scalar-obstruction} with $r=\beta$, $\sigma=0$,
$s_-=0$, $\ell=1$, and $b=e^{L/\beta}$. Since $\max_{1\le u\le b}u^{-\beta}=1$,
the logarithmic error budget is $L$, and the scale span is $U=L/\beta$.
Every fit of error at most $e^{-L}$ therefore satisfies
\[
 n\ge A_\beta(L,L/\beta)-O_\beta(L\log(L+2))
   =\frac{L^2}{2\beta\pi^2}-O_\beta(L\log(L+2)).
\]

Write the same source integral in the variable $v=-\log s$:
\[
 t^{-\beta}=\frac1{\Gamma(\beta)}
 \int_{\RR}e^{-\beta v}\exp(-t e^{-v})\,dv.
\]
The kernel $K(v,t)=\exp(-t e^{-v})$ has modulus at most one on $|\op{Im}v|<\pi/2$,
uniformly for $t\ge1$.
We can therefore use \cref{lem:phase-quadrature} with
\[
 \gamma=\beta,\quad d=\pi/2-L^{-1},\quad A=L+4\log L,
 \quad a=-\log(8L^2).
\]
Set $B_*=(A-\log L)/\beta$ and choose $B\le B_*$ with
$\Phi(B)=n+1/2$, $n=\lfloor\Phi(B_*)-1/2\rfloor$.
Then $B_*-B=O_\beta(1/\log L)$ and $A-\beta B\ge\log L$,
so the lemma applies for large $L$.
For $f(v)=e^{-\beta v}K(v,t)$, the horizontal integrand in
\cref{eq:phase-quadrature} is $O(e^{-A})$, since
$e^{-\beta v}/(e^{A-\beta v}-1)=O(e^{-A})$ on $[a,B]$.
The interval has length $O_\beta(L)$, so the horizontal error is
$O_\beta(Le^{-A})$.
At the left edge, $\cos d\ge1/(2L)$ gives
$|f(a+iy)|\le(8L^2)^\beta e^{-4L}$; the omitted real tail is
$O_\beta(e^{-4L^2})$. The right vertical edge and real tail cost
$O_\beta(e^{-\beta B})=O_\beta(e^{-L}L^{-3})$.
Thus the total error is strictly below $e^{-L}$ for large $L$.
Each node gives a term $w_j e^{-s_j t}$, with
\[
 s_j=e^{-v_j},\qquad
 w_j=\frac{e^{-\beta v_j}}{\Gamma(\beta)\Phi'(v_j)}>0.
\]
The node count satisfies
\[
 n\le\frac{(A-\beta a)^2}{4\pi d\beta}
 =\frac{L^2}{2\beta\pi^2}+O_\beta(L\log L).
\]
Monotone inversion of the count bounds proves the error law; no best
approximant is needed.
\end{proof}

The lower bound also allows arbitrary real rates. In a bounded fit,
negative rates disappear after identical rates are combined; a zero-rate
constant has modulus at most the error at infinity and can be discarded
at that cost. These rate conventions therefore have the same leading law.

%% file: sections/03_transport.tex
\section{Moving-center quadrature}
\label{sec:transport}
So far, we have focused on approximation with exponential sums, or equivalently, with centered Gaussians. If a join (in a piecewise analytic function) is asymmetric, however, our preceding construction appears to prescribe a distinct approximant on each side. Here, we show that, by letting the center of each Gaussian move with its width, we can approximate such joins at the same leading cost as before.

As an example, consider the integral
\[
 J(x)=\int_1^\infty e^{-(\sqrt s x-1/\sqrt2)^2}s^{-2}\,ds
     =A(x)-\sqrt{2\pi}\,x|x|,
\]
where $A$ is entire. The coefficient identity is derived in
\cref{eq:moving-center-parity-decomposition}. A scalar node $s_j$ of weight $w_j$ contributes just
\[
 w_j e^{-s_j(x-(2s_j)^{-1/2})^2}:
 \quad\text{width }s_j^{-1/2},\qquad
 \text{center }(2s_j)^{-1/2}.
\]
Thus $x|x|$ can be approximated using one list of moving centers, together with an
analytic correction, at leading cost $L^2/(2\pi^2)$. The same example with density
$s^{-1-\alpha/2}$ and a small nonzero shift gives unequal fractional-power coefficients when
$\alpha=1/2$.

\begin{theorem}\label{thm:source-graph-discretization}
Fix $\gamma,d_1,\ldots,d_q>0$.  Let $T,k$ be holomorphic near zero in
$\CC^q$ and real on real arguments.  Put $z_j(s)=s^{-d_j/2}$ and
choose $s_0>0$ so that $z(s)$, $s\ge s_0$, stays in a closed polydisk inside their
domain. Then
\begin{equation}\label{eq:gaussian-source-graph}
 J(x)=\int_{s_0}^\infty T(z(s))e^{-(\sqrt s x-k(z(s)))^2}
                         s^{-\gamma-1}\,ds
\end{equation}
has ordinary signed Gaussian approximants on every fixed compact
interval with error strictly below $e^{-L}$ and count
\[
 N_J(L)\leq\frac{L^2}{2\gamma\pi^2}
       +O_J(L^{3/2}).
\]
\end{theorem}
The analyticity hypothesis is needed for the quadrature used here. For a centered
source with only a power upper bound, \cref{thm:positive-power-law-approximation} gives the
corresponding scalar result.

\begin{proof}[Proof of \cref{thm:source-graph-discretization}]
On the fixed integration interval $[s_0,S]$, positive Gauss quadrature for the measure
$s^{-\gamma-1}\,ds$ gives error $O_J(e^{-2L})$ with $O_J(L)$ nodes.
Indeed the remaining kernel is analytic on a fixed neighborhood of
$[s_0,S]$, so geometric polynomial approximation applies uniformly for $x$
in the given compact interval \citep[Chapter~8]{Trefethen2019}.

For the tail $s\ge S$, use the substitution
$s=S\Psi(w)$, where $\Psi(w)=1+\exp(w-e^{-w})$, a shifted form of the
double-exponential substitution of \citet[(3.8)]{TakahasiMori1974}.
On the real line it is increasing, with range $(1,\infty)$ before scaling.
For the complex estimates, use
\[
 \Psi(w)=e^w+1-\int_0^1 e^{-t e^{-w}}\,dt,\qquad
 \Psi'(w)=(1+e^w)e^{-e^{-w}}.
\]
For $w=v+iy$, $|y|\le\pi/2$, the real part of the integral is at most one,
so $\op{Re}\Psi(w)\ge e^v\cos y$. At $|y|=\pi/2$ the real part of
$\Psi(w)$ is $1-\sin(e^{-v})/e^{-v}>0$. As $v$ tends to the two ends
of the strip, $\Psi$ tends uniformly to $1$ on the left and is
$e^w+O(e^{-v})$ on the right. By compactness,
$|\Psi(w)|\asymp1+e^v$. On $v\le-1$ we also have
$\op{Re}\Psi(w)\ge1-e^v$. These bounds give
$\cos(\arg s)\gtrsim\cos d$ on $|y|\le d<\pi/2$.

Take $S$ large enough that $z_j(s)=s^{-d_j/2}$ stays in a fixed
polydisk inside the profile domain throughout the strip, using the
right-half-plane branch. The same branch is used for $\sqrt{s}$.
With $K(w,x)=T(z(s))e^{-(\sqrt{s}x-k(z(s)))^2}$, we have
\begin{equation}\label{eq:direct-log-strip}
 |K(w,x)|\le C_J e^{C_J/\cos d},\qquad
 |s^{-\gamma-1}s'(w)|\le C_J(1+e^v)^{-\gamma}
                                   e^{-e^{-v}\cos d}.
\end{equation}
For the first bound, write $u=\sqrt{|s|}x\in\RR$ and complete the
square in $-u^2\cos(\arg s)+2|k||u|+|k|^2$. The second bound
follows from the formula for $\Psi'$.

In \cref{lem:phase-quadrature} set
$d=\pi/2-L^{-1/2}$, $a=-\log(8L^{3/2})$, and $A=L+C'_J\sqrt L$.
Choose the right endpoint $B$ by rounding the phase down to a
half-integer from $(A-\sqrt L)/\gamma$, so that
$\gamma B=A-\sqrt L+O_J(L^{-1/2})$.
Apply the lemma to $K(w,x)s^{-\gamma-1}s'(w)$ on $[a,B]$.

On the horizontal edges, $e^{-A+\gamma v}$ from the phase times
$(1+e^v)^{-\gamma}$ from the source is at most $e^{-A}$. Thus those
edges cost $O_J(Le^{-A+C_J\sqrt L})$. At the left edge,
$e^{-a}\cos d\ge4L$, and at the right edge the density is
$O_J(e^{-\gamma B})$. The vertical edges therefore cost
$O_J(e^{-4L+C_J\sqrt L}+e^{-\gamma B+C_J\sqrt L})$.
The omitted real tails are bounded by
$O_J(e^{-e^{-a}}+e^{-\gamma B})$, using the real-axis bound on $K$.
For sufficiently large fixed $C'_J$ all these errors are $o(e^{-L})$.

The node bound $(A-\gamma a)^2/(4\pi d\gamma)$ and the $O_J(L)$
prefix nodes give $L^2/(2\gamma\pi^2)+O_J(L^{3/2})$ nodes in all.
Every real phase node has positive weight $s^{-\gamma-1}s'(w)/\Phi'(w)$. Applying the same quadrature to the constant kernel $1$ gives total weight $s_0^{-\gamma}/\gamma+o(e^{-L})$. We can therefore normalize the weights to preserve this mass exactly. The bounded real kernel makes this adjustment negligible at accuracy $e^{-L}$.

A weight $w$ at $s$ gives one Gaussian with coefficient $wT(z(s))$
and center $k(z(s))/\sqrt s$. Its center/width ratio tends to $k(0)$,
and its distance from the site ray tends to $\op{arsinh}|k(0)|$.
Translation to a fixed site translates all centers.
\end{proof}

%% file: sections/04_cusps.tex
\section{Approximation of asymmetric joins}\label{sec:targets-upper}

We can now discretize a moving-center source at the same leading cost as a centered one. It remains to choose the source for a given target. Near a join, its amplitude and center must be chosen together: the even and odd parts of the target generally have different coefficients. We first match these coefficients at a single join and then combine the resulting constructions. 

Below, an `analytic germ' means a function analytic on a neighborhood of the site.
For the local coordinate $s=x-b$, define
\begin{equation}\label{eq:canonical-parity-pair}
 F_\nu(s)=H_{\nu/2}(s^2),\qquad
 G_\nu(s)=2sH_{(\nu-1)/2}(s^2),\qquad \nu>0,
\end{equation}
with the continuous value $G_\nu(0)=0$.  The incomplete-gamma identity
$H_\eta(u)=u^\eta\Gamma(-\eta,u)$ gives the singular
parts of these even and odd modes \citep[\S8.7]{NIST2026}. For noninteger $\nu$ they are
$\Gamma(-\nu/2)|s|^\nu$ and
$2\Gamma((1-\nu)/2)\op{sgn}(s)|s|^\nu$, respectively.
For integer $\nu$, the two singular shapes are instead $s^m\log|s|$ and
$\op{sgn}(s)s^m$. Note that the logarithm occurs in $F_m$ for even $m$
and in $G_m$ for odd $m$. Below, we call the two coefficients of $F_\nu,G_\nu$ a `parity pair'.

Integration by parts gives
\begin{equation}\label{eq:model-transform-recurrence}
 uH_\eta(u)=e^{- u}
                  -(\eta+1)H_{\eta+1}(u).
\end{equation}
Together with $sF_\nu=G_{\nu+1}/2$, this reduces analytic prefactors,
order by order, to constant canonical pairs.

\begin{definition}[Canonical power and logarithmic expansions]\label{def:canonical-target-class}
A target $f$ is in class $(\mathrm C)$ if it is analytic away from finitely
many interior sites $b_i$, extends analytically across the endpoints of $I$,
and has the following local expansions.  Its two branches are holomorphic
in fixed sectors
\[
 \Sigma_{i,\pm}=\{0<|s|<r_i:|\arg(\pm s)|<\vartheta_i\},
 \qquad 0<\vartheta_i<\pi/4.
\]
There is a fixed set $\Lambda_i\subset(0,\infty)$, with only finitely many
orders below any fixed cutoff, and fixed real coefficients $a_{i,\nu},d_{i,\nu}$,
such that for every $M>0$ in those same sectors
\begin{align}
 f(b_i+s)&=A_{i,M}(s)+
   \sum_{\substack{\nu\in\Lambda_i\\\nu<M}}
       \bigl(a_{i,\nu}F_\nu(s)+d_{i,\nu}G_\nu(s)\bigr)+R_{i,M}(s),
       \label{eq:canonical-singular-expansion}\\
 |R_{i,M}(s)|&\leq C_{i,M}|s|^M
          (1+|\log|s||)^{q_{i,M}},\qquad q_{i,M}<\infty.
          \label{eq:canonical-expansion-remainder}
\end{align}
Here $A_{i,M}$ is holomorphic on a fixed disk and $R_{i,M}$ in the sectors;
the radii, sectors, orders, and coefficients are independent of $M$.
The least order with a nonzero pair is the active order $\alpha_i$.
An empty $\Lambda_i$ is allowed; the expansion need not converge.
The finite sums contain only the canonical logarithms, while the remainder
allows any fixed logarithmic power.
\end{definition}

Site sums run over active sites; targets, separations, and leading
coefficients are fixed before $L\to\infty$.

\begin{theorem}[Sharp count for canonical targets]\label{thm:canonical-sharp-count}
For $f\in(\mathrm C)$, put $S=\sum_i\alpha_i^{-1}$, taking $S=0$ when
there are no active sites. Put $L=\log(1/\eps)$. Then, as $\eps\to0$,
\begin{equation}\label{eq:canonical-sharp-count}
 N_\eps(f;I)=\frac{S}{\pi^2}L^2+o(L^2).
\end{equation}
For $S>0$, equivalently
$-\log E_N(f;I)=\pi\sqrt{N/S}+o(\sqrt N)$.
Every nonzero real leading parity pair is allowed.
\end{theorem}

Thus one corner costs $L^2/\pi^2$, where a mismatch in the third derivative
costs $L^2/(3\pi^2)$.
This section proves the upper bound, including the case $S=0$. The lower bound
follows from \cref{prop:original-census} in \cref{sec:census}.

\begin{proposition}\label{prop:piecewise-analytic-expansion}
A continuous function on finitely many analytic pieces, each branch
extending analytically across the ends of its closed piece, belongs to
$(\mathrm C)$.  At a genuine join its active order is the first derivative
mismatch.  Finite canonical sums with analytic amplitudes also belong to
$(\mathrm C)$.  A discontinuous jump of size $\Delta$ forces
uniform error at least $|\Delta|/2$ for continuous fits.
\end{proposition}
\begin{proof}
At a join subtract the left analytic extension.  The difference on the
right is $s^mB(s)$ with $B$ analytic, $B(0)\ne0$, and $m\geq1$ by
continuity.  Since $(s)_+^n=(s^n+\op{sgn}(s)s^n)/2$, its Taylor
series gives the singular term at each integer order, with first
nonzero order $m$.  Taylor remainders satisfy \cref{eq:canonical-expansion-remainder} in sectors
chosen once inside the branch disks.  For analytic amplitudes multiplying
canonical modes, Taylor expansion and \cref{eq:model-transform-recurrence} give the same
conclusion; at each cutoff only finitely many orders occur.  Finally, the two one-sided
limits of a continuous fit agree, so their errors cannot both be below
half a nonzero jump.
\end{proof}

We begin with a constant center-to-width ratio. Varying this ratio changes the relative sizes of the two leading coefficients, while the overall amplitude scales them together.

For $\alpha>0$, let $E_\alpha,O_\alpha$ solve
\[
 Y''+2kY'+2(\alpha+1)Y=0,\quad
 E_\alpha(0)=O_\alpha'(0)=1,\quad E_\alpha'(0)=O_\alpha(0)=0.
\]
Put $J_{\alpha,k}(x)=\int_1^\infty
 e^{-(\sqrt s x-k)^2}s^{-1-\alpha/2}\,ds$.
Applying the differential operator under the integral gives
$-4\partial_s[s^{-\alpha/2}e^{-(\sqrt s x-k)^2}]$; hence
\[
 \partial_k^2J+2k\partial_kJ+2(\alpha+1)J=4e^{-(x-k)^2},\qquad
 J_{\alpha,0}=F_\alpha,\quad \partial_kJ_{\alpha,0}=G_\alpha.
\]
The Wronskian is $E_\alpha O_\alpha'-E_\alpha'O_\alpha=e^{-k^2}$, so
variation of parameters yields
\begin{align}
 J_{\alpha,k}&=E_\alpha(k)F_\alpha+O_\alpha(k)G_\alpha+R_{\alpha,k},
       \label{eq:moving-center-parity-decomposition}\\
 R_{\alpha,k}(x)&=4\int_0^k
 [O_\alpha(k)E_\alpha(v)-E_\alpha(k)O_\alpha(v)]
                  e^{v^2}e^{-(x-v)^2}\,dv.\notag
\end{align}
The last term is entire.

To match a nonzero pair $(a,d)$, we must find a real $k_0$ at which
$(E_\alpha(k_0),O_\alpha(k_0))$ is parallel to $(a,d)$. If $dE_\alpha-aO_\alpha$ had no zero,
change sign
so that $U=e^{k^2}(dE_\alpha-aO_\alpha)>0$. The differential equation gives
\[
 (e^{-k^2}U')'=-2\alpha e^{-k^2}U<0.
\]
Thus the flux $p=e^{-k^2}U'$ is strictly decreasing. If $p(k_*)>0$,
then $U'(k)\ge p(k_*)e^{k^2}$ for $k\le k_*$; backward integration
forces $U<0$. A negative value of $p$ gives the same contradiction by
forward integration. Since $p$ cannot vanish identically, a zero exists.
There the Wronskian makes $(E_\alpha,O_\alpha)$ nonzero, proving the claim.
In particular a purely odd leading pair needs only one moving-center
curve.
By a finite singular jet we mean the list of singular terms below a fixed cutoff.
The leading pair fixes the constant parts of the profiles. The following example shows what
the next coefficients control.
For example, start with $aF_\nu$, $a\ne0$, and put $y=s^{-1/2}$.
The profiles $T(y)=a+cy$ and $k(y)=(d/a)y$ add
$cF_{\nu+1}+dG_{\nu+1}$ at the next weight, modulo an analytic germ
and higher orders: the amplitude change supplies the even coefficient,
and the center change supplies the odd coefficient. At later orders,
the same two controls also cancel terms created by earlier choices.

\begin{lemma}\label{lem:finite-singular-jet-matching}
Fix a finite canonical jet whose first singular order is $\nu>0$ and
whose leading real parity pair is nonzero.  For every cutoff $M$ there
are polynomial profiles $T,k$ in finitely many variables $s^{-d_j/2}$,
$d_j>0$, such that \cref{eq:gaussian-source-graph}, with
$\gamma=\nu/2$, matches the jet through $M$ modulo an analytic germ.
The sectorial remainder estimates hold in fixed narrower sectors
independent of $M$.  The graph is analytic at every other fixed site
and its ordinary Gaussian count is $L^2/(\nu\pi^2)+o_M(L^2)$.
\end{lemma}
For the proof, see \cref{app:upper-details}. It chooses the two profile
coefficients in increasing order and bounds the remainder in fixed sectors.

Once the jet is matched through order $M$, it remains to correct the
common background using $O(L^2/M)$ atoms, with a constant independent of $M$.
The correction uses polynomials multiplied by Gaussians. The next lemma
lets us count these in ordinary Gaussian terms.

\begin{lemma}\label{lem:polynomial-gaussian-realization}
If $P_d$ is a real polynomial of degree $d$, then $P_d(x)$ times a fixed
Gaussian is a uniform-on-$\RR$ limit of $d+1$ ordinary Gaussians.
For $P_d((x-b)^2)$ times a Gaussian centered at $b$, $d+1$ shapes with that
same center suffice.  A polynomial alone has the same count on compact
intervals.
\end{lemma}
\begin{proof}
Forward differences of orders $0,\ldots,d$ on the same $d+1$
nodes converge uniformly to the Gaussian derivatives that span the desired
polynomial factors \citep[equation~(52)]{deBoor2005}: vary the center for a
general polynomial \citep[equation~(3.6) with $K=0$]{Nielsen2026}, or the
precision for a polynomial in $(x-b)^2$; for a polynomial alone, first
let the precision tend to zero on the compact interval.
\end{proof}

With a strict error margin, finitely many uniform limits of fixed-size Gaussian
sums can be replaced by actual sums within that margin, with the term counts added.

We use windows to approximate the analytic background by a single polynomial. Set $S_p(t)=e^{-t}\sum_{k=0}^{p-1}t^k/k!$ and
$I(t)=t-1-\log t$.  The moment-generating function of a sum of $p$
unit exponentials is $(1-z)^{-p}$.  Markov's inequality optimized at
$z=1-1/t$ gives
\begin{equation}\label{eq:gamma-window}
 1-S_p(pt)\leq e^{-pI(t)}\ (0<t\leq1),\qquad
 S_p(pt)\leq e^{-pI(t)}\ (t\geq1).
\end{equation}
At a center $b$ put $\rho=|x-b|$,
$T_h=S_p(p\rho^2/h^2)$ and $W_h=T_{2h}-T_h$.
$0\le T_h\le1$; $W_h$ selects distances comparable to $h$, with
$W_h\leq e^{-pI((\rho/h)^2)}$ for $\rho/h\leq1/4$ and
$W_h\leq e^{-pI((\rho/h)^2/4)}$ for $\rho/h\geq4$.
Since $I(t)\geq t/4$ for $t\geq4$, the outer tail beats polynomial growth.

\begin{lemma}\label{lem:windows-and-high-order-remainders}
Work on a fixed compact observation interval. The first part treats one window;
the second counts the terms needed to resolve all of the remainders.
\begin{enumerate}
\item Let $F$ be fixed, real, and bounded.  Suppose its rescaled branches
in $y=(x-b)/h$ are holomorphic on fixed Bernstein ellipses about
$[-4,-1/4]$ and $[1/4,4]$, with norms $K_L$ satisfying
$(\log K_L)_+=o(L)$ uniformly over the scales used.  With
$p=\lceil AL\rceil$ and fixed sufficiently large $A$, there are real
polynomials $P_h$ of degree $BL+O((\log K_L)_++1)$ such that
$\|W_h(F-P_h((x-b)/h))\|\leq e^{-2L}$.
The windowed polynomial can be approximated to any positive error tolerance by $CL+O((\log K_L)_++1)$ Gaussians. The leading constants depend
only on the ellipses.
\item Suppose $f$ is continuous and analytic away from fixed sites,
has analytic endpoints, and at each site has an analytic germ $A_i$
with fixed-sector estimate
\[
 |f(b_i+s)-A_i(s)|\leq C_i|s|^{\gamma_i}
                       (1+|\log|s||)^{q_i},\qquad \gamma_i>0.
\]
Then Gaussian error $e^{-L}$ costs at most
$CL^2\sum_i\gamma_i^{-1}+O_{f,\gamma,q}(L)$ labels.
The leading $C$ depends only on the number of sites and their sector
openings, independently of the fixed orders and norm constants.
\end{enumerate}
\end{lemma}
The proof is in \cref{app:upper-details}. The independence of $C$ from the orders
$\gamma_i$ lets us use this estimate after matching arbitrarily many singular terms.
\begin{proof}[Upper half of \cref{thm:canonical-sharp-count}]
We first fix a cutoff $M$ above all leading orders, and keep it fixed while taking
the approximation error to zero. At every active site,
\cref{lem:finite-singular-jet-matching} matches the finite jet with one graph.  Subtract
these graphs from $f$.  They are analytic near other sites, so the
remaining target has, at every exceptional site, a common analytic
germ and a fixed-sector remainder of order $M$ with a fixed logarithmic
power.  \cref{lem:windows-and-high-order-remainders} gives count
$CL^2/M+O_{f,M}(L)$ for this remainder, with $C$ independent of $M$.
The graphs together cost $SL^2/\pi^2+o_M(L^2)$.
Allocate error among the fixed number of pieces by replacing $L$ by
$L+O_{f,M}(1)$. For each fixed $M$, let $L\to\infty$, then let
$M\to\infty$; the graph theorem already gives its count in one limit.
This proves $\limsup N_{e^{-L}}(f;I)/L^2\leq S/\pi^2$. If there are no active
sites, the same remainder argument alone gives $N_{e^{-L}}(f;I)=o(L^2)$.
\end{proof}

%% file: sections/05_scalar_lower_carryover.tex
\section{Zero counts and exponential minimax}
\label{sec:positive-tools}
In proving the lower bound, we face a substantial difficulty regarding cancellation of terms: if an arbitrary signed sum approximates the target well, its individual terms can be much larger than their sum. We begin by counting the zeros of a Laplace transform from the signs of its source. This lets us compare with a positive reference without assuming anything about the signs of the competing coefficients.

We say that a real signed source has at most $M$ sign changes if it
is the sum of $M+1$ ordered one-sign blocks, alternating after empty blocks are
removed.  For instance, subtracting $n$ positive atoms from a continuous positive source
creates at most $2n$ sign changes.

\begin{lemma}\label{lem:continuous-descartes-rule}
A nonzero bilateral Laplace transform $F(x)=\int e^{rx}\,d\nu(r)$ whose
source has at most $M$ sign changes has at most $M$ real zeros, counted with
multiplicity, in the interior of its interval of absolute convergence.
\end{lemma}
\begin{proof}
A nonzero source of one sign gives a transform of one sign. For the induction
step, choose a separator $a$ between the first two source blocks. Multiplying by $r-a$
reverses the first block, so $(r-a)d\nu$ has at most $M-1$ changes, and
$(e^{-ax}F)'=e^{-ax}\int(r-a)e^{rx}\,d\nu(r)$. Absolute convergence
on a larger interval justifies differentiation. Weighted Rolle converts
$Z$ zeros of $F$, with multiplicity on a compact interior interval,
into at least $Z-1$ zeros of this derivative, proving $Z\le M$.
If the derivative vanishes identically, $F=Ce^{ax}$ has no zeros.
\end{proof}

\begin{corollary}\label{cor:weak-alternation}
If a nonzero real analytic function has weak alternating signs at $q$ ordered
distinct points, it has at least $q-1$ zeros with multiplicity.
\end{corollary}
\begin{proof}
Two successive nonzero evaluations separated by $k$ index steps enclose $k-1$
zero evaluations; their endpoint signs force total multiplicity at least $k$.
Add initial and terminal zero evaluations.  If all evaluations vanish, there
are already $q$ distinct zeros.
\end{proof}

An `alternant' is an ordered list of points where the weighted error reaches its
norm, with alternating signs. We will use it to pass from positive minimization to optimality
among signed sums.
The next theorem is a weighted extension of Kammler's
classical minimax theorem \citep{Kammler1976}; a positive weight changes contact
heights while preserving zero comparisons. Our results will only use two choices of weight: $\omega(u)=1$ for even Gaussian fits and
$\omega(u)=\sqrt u$ for odd Gaussian fits.

\begin{theorem}[Weighted positive minimax]\label{thm:weighted-positive-minimax}
Let $H(u)=\int_a^b e^{-su}\,d\mu(s)$ have a positive source of infinite
support in $[a,b]$, where $0\le a<b\le\infty$, and be finite and continuous
on $[h,T]$, $0\le h<T<\infty$.  For every continuous strictly positive weight
$\omega$ on $[h,T]$, the best approximation to $H$ in
$\|\omega(H-Q)\|_{[h,T]}$ by at most $n\ge1$ real exponentials exists and
is unique.  It has exactly $n$ positive coefficients, distinct rates in
$(a,b)$, and a weighted alternant of $2n+1$ points.
\end{theorem}
\begin{proof}
Write $\|f\|_\omega=\|\omega f\|_{[h,T]}$ and first minimize over positive
lists. Since $\min\omega>0$, bounded errors bound each positive term at
both endpoints. Normalize at an interior point and take convergent
subsequences of masses and rates in $[-\infty,\infty]$; escaping rates
vanish locally in $(h,T)$. Merge the finite limiting rates and discard
zero masses. The remaining finite sum is continuous, so its interior
error bound extends to the endpoints even when escaping terms had
nonzero endpoint limits. This gives a positive minimizer
$q=\sum_{j=1}^k w_je^{-s_ju}$ with distinct
rates. A small positive constant improves zero, so $k\ge1$.

Put $R=H-q$ and
$V=\op{span}\{e^{-s_ju},ue^{-s_ju}:j\le k\}$.
The exponential-polynomial zero count \citep[Theorem~9]{Aldaz2009} makes $V$ a
$2k$-dimensional Haar space: every nonzero element has at most $2k-1$ distinct zeros.
Multiplication
by $\omega>0$ preserves its zeros and signs, so $\omega V$ is Haar too.
Zero must be a best linear approximant to $\omega R$ from $\omega V$:
a strict linear improvement in direction $\omega v$ gives a gain of
order $\epsilon$, whereas a coefficient/rate perturbation realizes
$q+\epsilon v+O(\epsilon^2)$ while preserving positivity.
The linear alternation theorem \citep[Theorem~B, p.~91]{Rice1960}
therefore gives $2k+1$ alternating contacts of the weighted error. Descartes gives exactly $2k$
simple interior zeros of $R$ and forces $s_j\in(a,b)$: an exterior rate
would leave at most $2k-1$ source sign changes.

If $k<n$, we will improve the fit by adding a positive term at a new rate. Choose
$s_*\in(a,b)$ different from the existing rates. In the Haar space
$V+\RR e^{-s_*u}$ choose $v=v_0+Ae^{-s_*u}$ vanishing at those
$2k$ zeros and agreeing in sign with $R$. At one additional point
choose $t>0$ with $R=tv$. To determine the new coefficient's sign, put
$\cL=\prod_{j\le k}(D+s_j)^2$, where $D=d/du$. Positivity gives
\begin{equation}\label{eq:positive-rolle-operator}
 \cL{}R(u)=\int_a^b\prod_{j\le k}(s_j-s)^2e^{-su}\,d\mu(s)>0.
\end{equation}
Weighted Rolle applied to the $2k+1$ zeros
of $R-tv$ gives
$0<\cL{}R(u_*)=tA\prod_j(s_j-s_*)^2e^{-s_*u_*}$, hence $A>0$.
Thus the new positive atom and tangent perturbation reduce the absolute weighted error at every contact, a contradiction. Consequently $k=n$.

Finally, compare with any signed competitor of no larger error. At the $2n+1$
contacts its difference from $q$ has weak alternating signs. Their nonzero difference would
have at least $2n$ zeros by \cref{cor:weak-alternation}, but at most $2n-1$
by Descartes. This proves signed optimality and uniqueness.
\end{proof}

To compare centered fits with competitors whose centers can move, we
need a zero count for Gaussian sums. Write
\[
 G_a(t)=(4\pi a)^{-1/2}e^{-t^2/(4a)}\quad(a>0),\qquad G_0=\delta_0.
\]
An opposite-sign atom inserted inside a source block can add two changes.

We use Schoenberg's Gaussian variation-diminishing theorem \citep{Schoenberg1948}.
\begin{lemma}\label{lem:gaussian-variation-diminution}
If a nonzero real signed measure $\nu$ has at most $s$ ordered sign changes,
then $G_a*\nu$, $a>0$, has at most $s$ zeros, counted with multiplicity,
on any open interval where the convolution converges absolutely.
In particular, Gaussian convolution cannot increase ordered sign variation.
\end{lemma}
\begin{proof}
After division by the positive factor $e^{-x^2/(4a)}/\sqrt{4\pi a}$,
$G_a*\nu$ is the bilateral Laplace transform at $x/(2a)$ of the source
$e^{-t^2/(4a)}d\nu(t)$, which has the same sign changes; apply
\cref{lem:continuous-descartes-rule}. This also applies to exponentially growing densities.
\end{proof}

Write $V(f)$ for ordered sign changes and $Z(f)$ for real zeros counted
with multiplicity, whenever these numbers are finite. For the nonzero
analytic fields below, Gaussian convolution gives
\begin{equation}\label{eq:gaussian-sign-ledger}
 Z(G_a*f)\le V(f)\le Z(f).
\end{equation}
Each multiple zero contributes at least two to $Z(f)-V(f)$: an even
multiplicity $m$ contributes $m$, and an odd multiplicity $m\ge3$
contributes $m-1$. This difference accounts for both backward multiple
zeros and forward flux reversals.

\begin{lemma}\label{lem:gaussian-mixture-sign-changes}
A nonzero real $p$-entry mixture $\sum_{j=1}^p a_jG_{v_j}(\cdot-b_j)$, $v_j\ge0$, has at most $2p-2$ ordered sign changes.
\end{lemma}
\begin{proof}
For positive variances, including ties, this is
\citet[Lemma~B.7]{ZhangZhang2026}; see also \citet[Proposition~1]{Kalai2010}
and \citet[Lemma~7.5.4]{Moitra2018}. To allow atoms, smooth the mixture
by a Gaussian of variance tending to zero. Any strict alternating
sign witness, expressed by integrals against nonnegative continuous
test functions with disjoint ordered supports, persists under weak
convergence. Thus the same bound holds in the limit.
\end{proof}

The weighted minimax theorem also gives an exact comparison for
free-center Gaussian fits. Let $R>0$, $n\ge1$, and suppose $H$ satisfies \cref{thm:weighted-positive-minimax}
on $[0,R^2]$ with $\omega=1$. For any fixed center $c$, the change of
variable $u=(x-c)^2$ gives
\[
 \Bigl\|H((x-c)^2)-\sum\nolimits_jw_je^{-s_j(x-c)^2}\Bigr\|_{[c-R,c+R]}
 =\Bigl\|H(u)-\sum\nolimits_jw_je^{-s_ju}\Bigr\|_{[0,R^2]}.
\]
The scalar minimizer therefore gives an $n$-Gaussian sum $q$ centered
at $c$, with positive coefficients and distinct interior precisions.
It is the unique free-center minimizer on $[c-R,c+R]$.

\begin{proof}[Proof of free-center optimality]
Reflecting the $2n+1$ scalar contacts gives $4n+1$ alternating
spatial contacts: if the innermost scalar contact $u_0$ is strictly positive, omit one of
the two consecutive equal-sign contacts. A free-center sum $g$ of at
most $n$ Gaussians with no larger error makes $q-g$ have at least
$4n$ zeros with multiplicity, by \cref{cor:weak-alternation}.
But a nonzero $p$-Gaussian sum has at most $2p-2$ such zeros:
factor out a common positive Gaussian convolution time smaller than
every term's variance parameter, and apply \cref{lem:gaussian-mixture-sign-changes,lem:gaussian-variation-diminution}. Here $p\le2n$, so $q=g$.
Distinct Gaussian atoms are linearly independent: order their quadratic
exponents by smallest precision, then largest linear coefficient, and
let $x\to+\infty$. Hence the at-most-$n$ list is unique up to permutation.
\end{proof}

For example, positive subordination \citep[Theorem~1.1, (1.9)]{Stinga2010a},
\begin{equation}\label{eq:positive-subordination}
 e^{-a\sqrt z}=\int_0^\infty e^{-zt}
 \frac{a}{2\sqrt\pi}t^{-3/2}e^{-a^2/(4t)}\,dt
 \qquad(a>0,\ z\ge0),
\end{equation}
gives this conclusion for $f(x)=e^{-\kappa|x-c|}$, $\kappa>0$.

The same source sign count also controls derivatives. The bound below
depends only on the number of source sign changes, even for a
nondiscrete source.

\begin{lemma}\label{lem:source-sign-bernstein}
If $h>0$, $F(x)=\int e^{rx}\,d\nu(r)$ converges absolutely on a neighborhood
of $[-h,h]$, and its source has at most $M$ sign changes, then
\begin{equation}\label{eq:source-sign-bernstein}
 |F'(0)|\le\frac{4M+9}{h}\|F\|_{[-h,h]}.
\end{equation}
\end{lemma}
\begin{proof}
First take a finite atomic source, combine equal rates, and fix its coefficient
sign orthant. Independence makes its uniform unit ball on $[-h,h]$
compact; maximize either sign of the derivative at an extreme point $Q$.
A constant maximizer has zero derivative. Otherwise, if $z$ counts the
total contact multiplicities $Q=\pm1$, Descartes gives $z\le2M+4$:
inserting a constant adds at most two source changes for each equation.
More than $z$ active coefficients would allow a nonzero perturbation $V$
vanishing to all contact orders. Near each contact the matching orders
give $|V|\le C(1-|Q|)$; compactness gives the same bound elsewhere.
Thus $Q\pm\epsilon V$ stay in the orthant unit ball for small
$\epsilon>0$, contradicting extremality. The maximizer therefore has at most
$2M+4$ terms. For a real exponential sum with $n$ terms, the rate-independent Bernstein
inequality \citep[Theorem~3.2]{Borwein1996} bounds the derivative at an interior point by
$(2n-1)$ times the interval norm divided by its distance to the nearer endpoint. At zero this
gives $(4M+7)/h\le(4M+9)/h$.

For an integral source, truncate its ordered one-sign blocks and
approximate each compact block by positive atoms, preserving their order.
Absolute exponential moments on a larger interval control the truncation
tails uniformly on $[-h,h]$ and for the derivative at zero. Atomization
therefore gives uniform convergence of the transforms and convergence of
their derivatives at zero. Passing to the limit proves the estimate.
\end{proof}

The same derivative bound also prevents a signed Gaussian source from placing
its mass on an arbitrarily short interval. This is the norming input for
precision-gap recovery.
\begin{lemma}\label{lem:gaussian-source-norming}
If $h=\sum_{j=1}^p a_jG_{v_j}(\cdot-b_j)$ is real and
$v_j\ge\Delta>0$, then
\[
 \|h\|_\infty\le \frac{Cp}{\sqrt\Delta}\|h\|_1.
\]
The same constant works for every real tilt $e^{wt}h(t)$.
\end{lemma}
\begin{proof}
Set $a=\Delta/2$ and factor $h=G_a*\nu$. By \cref{lem:gaussian-mixture-sign-changes},
$\nu$ has at most $2p-2$ source sign changes. At a point $x_*$ where
$|h|$ attains $M=\|h\|_\infty>0$, put $r=\sqrt a$ and
$F(u)=e^{u^2/(4a)}h(x_*+u)$. Removing the Gaussian factor expresses
$F$ as a bilateral Laplace transform with the same source sign bound.
On $|u|\le r$, $|F(u)|\le e^{1/4}M$. \cref{lem:source-sign-bernstein}, applied
on radius-$r/2$ intervals, gives
$|h'(x_*+u)|\le CpM/r$ for $|u|\le r/2$.
Hence $|h|\ge M/2$ on an interval of length $cr/p$, proving the norm bound.
Real tilts preserve variances and term count by completing the square.
The zero function is immediate.
\end{proof}

%% file: sections/04_local_obstruction.tex
\section{Local obstructions at a join}
\label{sec:comparison-geometry}

The scalar lower bound counts how many exponential terms are needed on a prescribed range of scales. To use the same count for Gaussians, we must allow the competing terms to have arbitrary centers. Here, we use radial heat flow to compare their even and odd parts with centered positive references. 

For a real function $W$,
write its even and odd parts as
\[
 W^e(x)=\tfrac12\{W(x)+W(-x)\},\qquad
 W^o(x)=\tfrac12\{W(x)-W(-x)\}.
\]
After translating the join to the origin, we compare the two parts on
$x>0$. If $P$ is a centered Gaussian reference, we compare $W^e(x)$
with $P(x)$ and $W^o(x)$ with $xP(x)$. The factor $x$ accounts for the
automatic zero of the odd part at the join. Dividing $xP(x)-W^o(x)$
by $x$ preserves its sign for $x>0$. This normalization lets us use
radial heat kernels in dimensions one and three for the even and odd
comparisons, respectively.

\begin{proposition}\label{prop:gaussian-comparisons}
Let $P$ be a finite positive centered Gaussian sum and let $W$ be a real
signed list of $m$ ordinary Gaussians. For each of $P-W^e$ and $xP-W^o$,
one can select at most $m$ negative samples on $x>0$ if a positive sample
must separate consecutive negative samples. Repeated and zero-coefficient
entries may be counted in $m$.
\end{proposition}
\begin{proof}
For a Gaussian $e^{-\lambda(x-c)^2}$, the even and odd parts have the common
factor $e^{-\lambda(x^2+c^2)}$ multiplied by $\cosh(2\lambda cx)$ and $\sinh(2\lambda cx)$,
respectively. After division by the radius in the odd case, these are proportional to radial
heat kernels in dimensions one and three. With radial volumes $2\,dr$ and $4\pi r^2dr$, the
kernels are
\begin{equation}\label{eq:radial-heat-kernel}
 K_d(t;r,a)=(4\pi t)^{-d/2}e^{-(r^2+a^2)/(4t)}\Phi_d(ra/(2t)),
 \qquad \Phi_1(z)=\cosh z,\quad \Phi_3(z)=\frac{\sinh z}{z}.
\end{equation}
Here $\Phi_3(0)=1$. These spherical averages of the ordinary heat kernel
are positive semigroups. Their sign bounds follow by reflection from
Gaussian variation diminution, \cref{lem:gaussian-variation-diminution}.
For a compact radius source $\nu$ supported away from zero, with $s$ sign
changes, its even reflected lift puts $d\nu(a)/2$ at each of $a,-a$.
This lift has $2s$ changes and its convolution gives the integral with kernel $K_1$, since
\[
 K_1(t;r,a)=\tfrac12\{G_t(r-a)+G_t(r+a)\}.
\]
The odd lift puts $d\nu(a)/(4\pi a)$ at $a$ and its negative at $-a$.
It has $2s+1$ changes, and its convolution gives $r$ times the integral with kernel $K_3$:
\[
 4\pi raK_3(t;r,a)=G_t(r-a)-G_t(r+a).
\]
Positive zeros occur in reflected pairs, and the odd field also has its
origin zero. Gaussian Descartes therefore leaves at most $s$ positive
zeros in either case, counting multiplicity. In particular, both radial
semigroups cannot increase source sign variation.

For a compact source away from zero, its last sign block determines the field's sign
at large radius. If $S$ counts changes and $\epsilon_0,\epsilon_\infty$
indicate negative end signs, the number of negative runs is
$(S+\epsilon_0+\epsilon_\infty)/2$. The last sign is preserved;
if the first sign changes, the parity of $S$ changes, forcing at
least one sign change to be lost. Its possible extra negative first
sign is therefore offset by that loss.
Thus negative runs cannot increase either. Truncate a general finite
source and push $a<\epsilon$ to $\epsilon$. These operations do not
increase negative runs, and their fields converge at each positive
radius. Any violation can be detected at finitely many radii with strict signs, so the same
bound holds for general sources, including an atom at zero. No zero
multiplicity is passed through this limit.

A signed point injection adds at most one negative run, while a positive
injection at radius zero adds none. Starting from zero, arbitrary positive
origin injections and $m$ signed injections therefore give at most $m$
negative runs. To apply this, give each Gaussian age $t=(4\lambda)^{-1}$
and radius $|c|$. Its even part is a scalar multiple of $K_1$; its odd
part divided by $r$ is a scalar multiple of $K_3$, with the center sign
absorbed in that coefficient. A centered odd term vanishes. Positive
centered references are positive origin injections in both dimensions.
Thus $P-W^e$ and $(rP-W^o)/r$ obey the same bound of at most $m$ negative runs. Since
$r>0$, the latter has the signs of $rP-W^o$.
\end{proof}

To apply this sign count, we start with a reference fit on each annulus.
We enlarge its alternating points to intervals so that we can avoid
small neighborhoods of Gaussian centers without losing the sign of the
reference error.
The change $u=|x-b|^2$ takes a scalar interval of length comparable to $u/N$ to a spatial
interval of length comparable to $|x-b|/N$. For a corner the positive source has density
proportional to $\lambda^{-3/2}$; the weighted statement also covers the odd part.

Write $\cC_\alpha(\theta;t,s)$ for the annular demand:
\[
 \cC_\alpha(\theta;t,s)=
 \frac{(\theta-\alpha t)_+^2-(\theta-\alpha s)_+^2}{\alpha\pi^2},
 \qquad (\theta-\alpha\infty)_+=0.
\]

\begin{lemma}\label{lem:physical-reference}
Fix $\alpha>0$, $\sigma\in\{0,\tfrac12\}$, $0<t<s$, and $\vartheta>\alpha t$.
Suppose $H(u)=\int_{\Lambda_0}^{\infty}e^{-\lambda u}\,d\mu(\lambda)$ has
fixed positive source
$c_-\lambda^{\sigma-\alpha/2-1}d\lambda\le d\mu(\lambda)
\le c_+\lambda^{\sigma-\alpha/2-1}d\lambda$, where $\Lambda_0,c_-,c_+>0$.
On $[a,b]=[e^{-2s\sqrt N+O(1)},e^{-2t\sqrt N+O(1)}]$, choose
$0<\rho<\cC_\alpha(\vartheta;t,s)$.
The $m=\lfloor\rho N\rfloor$-term minimizer $Q$ of
$\|u^\sigma(H-Q)\|_{[a,b]}$ has positive coefficients and distinct rates in
$(\Lambda_0,\infty)$. Its error $E>e^{-\vartheta\sqrt N}$ eventually. All but
$O(\sqrt N)$ contacts of a selected $(2m+1)$-point alternant have
sign-preserving intervals in $[a,b/4]$, possibly one-sided at cutoffs, of
length $cu/N$ and height $|u^\sigma(H-Q)|\ge E/2$.
\end{lemma}
\begin{proof}
We first bound the error of the reference away from the target tolerance. Put
$\beta=\alpha/2$, $Z=(\vartheta-\alpha t)\sqrt N$, and $V=2(s-t)\sqrt N$.
\cref{thm:weighted-positive-minimax} supplies the full-order positive
minimizer and $2m+1$ contacts. If $E\le e^{-\vartheta\sqrt N}$, apply
\cref{thm:observed-scalar-obstruction} with $\ell=a$, $b_*=b/8$, source exponent $r=\sigma-\beta$, and lower cutoff $s_-=\Lambda_0$.
The screen $\Lambda_0b/8\le1/8$ holds eventually; the amplitude $(b/8)^\beta$
has logarithm $-2\beta t\sqrt N+O(1)$, and the window depth is $V+O(1)$.
Its scalar obstruction is
$m\ge A_\beta(Z,V)-O(\sqrt N\log N)$, contradicting the strict
choice of $\rho$.

The power bounds and the preceding lower bound for $E$ give
\[
 \frac{a^\sigma H(a/2)+b^\sigma H(b/16)}E\le e^{C\sqrt N}.
\]
To bound the number of contacts near the endpoints, approximate $H$ there by
polynomials.
On $I_-=[a,3a]$ and $I_+=[b/4,b]$, take Bernstein ellipses obtained by scaling fixed ellipses by $a$ and $b$, respectively. Both lie in $\op{Re} u>0$, and the norms of $H$ on them are bounded by $H(a/2)$ and $H(b/16)$, respectively. Polynomial approximation
\citep[Theorem~8.2]{Trefethen2019} gives a polynomial $P$ of degree
$d=O(\sqrt N)$ on each interval, with weighted error at most $E/4$.
At the selected contacts, $P-Q$ therefore has the same strict alternating
signs as $H-Q$. Its $(d+1)$st derivative is $-Q^{(d+1)}$, which never
vanishes because $Q$ has positive coefficients and rates. By Rolle's
theorem, $P-Q$ has at most $d+1$ zeros, hence at most $d+2$ alternating
contacts in each end interval. Discard these two blocks.

For the retained contacts, control the slope of the error. Put $F=H-Q$
and $R=u^\sigma F$. The source of $F$ has at most $2m$
changes. For $2a\le u\le b/2$, apply \cref{lem:source-sign-bernstein} on
$[u/2,3u/2]$, where $\|F\|\le2^\sigma Eu^{-\sigma}$, then differentiate
$R$. This gives
\begin{equation}\label{eq:physical-reference-derivative}
 |R'(u)|\le CEN/u\qquad(2a\le u\le b/2).
\end{equation}
Every retained contact lies in $[3a,b/4]$. Intersect a radius-$\delta u/N$
neighborhood of it with $[a,b/4]$. For fixed small $\delta>0$, the
intersection has length at least $\delta u/N$, stays where the derivative
bound applies, and keeps the sign of the error and its magnitude at least $E/2$.
Choose a subinterval of that length containing the contact. Consecutive
contacts have opposite signs, so these intervals are disjoint and ordered.
\end{proof}

\begin{theorem}\label{thm:annular-charge}
Suppose $f$ has at $b$ the local canonical expansions and fixed-sector
remainders of \cref{def:canonical-target-class}, with active order $\alpha>0$
and a nonzero real leading even--odd pair.
If a $k_N$-entry ordinary list fits both sides of
$e^{-s\sqrt N}\le|x-b|\le e^{-t\sqrt N}$, $0<t<s\le\infty$, with error
$e^{-\theta\sqrt N+o(\sqrt N)}$, then
$\liminf k_N/N\ge\cC_\alpha(\theta;t,s)$.
The same conclusion holds with sampled control. For each fixed reserve and
reference in the proof, it is enough to have one radius $r$ in all but $o(N)$ of its sign
intervals, with the stated error at both $b-r$ and $b+r$, uniformly over the chosen pairs. In
particular, one may omit neighborhoods of centers if those pairs can still be chosen outside
them.
At distance $d$ from the site each interval has physical length at least
$cd/N$, with $d\ge ce^{-b_0\sqrt N}$ for one fixed $b_0$ on bounded test
depths, including $s=\infty$.
\end{theorem}
\begin{proof}
There is nothing to prove when the annular demand is zero, so suppose
$\theta>\alpha t$. We first reduce the target on the annulus to a positive source in one
parity channel.
For a fixed upper bound $T$ on
$t$, choose $T_*>\max\{T,\theta/\alpha\}$. Replacing $s$ by $\min\{s,T_*\}$ leaves
the demand unchanged and keeps the test at a finite depth.
Translate $b$ to zero. Choose the even channel if its leading coefficient is
nonzero, otherwise the odd, reverse the common sign if necessary, and set
$\beta=\alpha/2$, $\sigma=0$ or $1/2$, $u=x^2$, and $W=1$ or $x$.
Choose a fixed jet order $M$ with $Mt>\theta+1$. The selected full jet has
the form $A+WH$, up to a smaller error, with $A$ analytic and
\[
 H(u)=\int_{\Lambda_0}^{\infty}e^{-\lambda u}
 \lambda^{\sigma-\beta-1}
 \left(c_0+\sum_{\eta>0}c_\eta\lambda^{-\eta}\right)d\lambda,
 \qquad c_0>0.
\]
There are finitely many positive increments $\eta$; choose fixed $\Lambda_0$
so the bracket lies between $c_0/2$ and $3c_0/2$. This prepares the whole jet,
including resonance logarithms, in one positive source. The compact prefix
and analytic germ are included in $A$. Taylor truncate $A$ in fixed degree
$K$ with $(K+1)t>\theta+1$ and realize it with a fixed number of ordinary
Gaussian terms by \cref{lem:polynomial-gaussian-realization}, with error strictly below the required tolerance.

We now choose a positive reference with error slightly larger than the fitting error.
Fix a small $\xi>0$ and set $\vartheta=\theta-\xi>\alpha t$. Choose
$0<\rho<\cC_\alpha(\vartheta;t,s)$. On the actual scalar window
$[a,b]=[e^{-2s\sqrt N+O(1)},e^{-2t\sqrt N+O(1)}]$,
\cref{lem:physical-reference} gives a positive centered
$m=\lfloor\rho N\rfloor$-node reference $Q$, error $E>e^{-\vartheta\sqrt N}$,
and $2m-O(\sqrt N)$ alternating intervals of scalar length $cu/N$ and
weighted height $E/2$. Pullback by $u=x^2$ gives physical length $cd/N$.
Subtract the counted analytic correction, obtaining $\widetilde G$.
Paired fitting points control the chosen even or odd part with the same
error. The candidate and jet errors are $o(E)$ by the fixed reserve $\xi$,
so $Q-\widetilde G^e$ or $xQ-\widetilde G^o$ has the opposite sign to the
reference error at each surviving sample. The comparison therefore has
$m-o(N)$ negative runs separated by positive values; discarding $o(N)$
plateaus loses only $o(N)$ runs. \cref{prop:gaussian-comparisons}
gives $k_N+O(1)\ge m-o(N)$. The finite cutoff is at least
$ce^{-T_*\sqrt N}$. Let $\rho$ approach $\cC_\alpha(\vartheta;t,s)$ from below,
then let $\xi\to0$.
\end{proof}

%% file: sections/07_gaussian_recovery.tex
\section{Controlling cancellations}\label{sec:gaussian-recovery}

To apply the comparison near a join, we must first decide which terms in the original fit contribute there. This is not immediate: terms of different widths can cancel, so neither part of a signed fit need be bounded by the norm of the full fit. We show first that a gap in precision makes it possible to recover the broad part. For narrow Gaussians we use a different estimate, which controls their contribution away from the centers.

\begin{theorem}\label{thm:gaussian-microgap}
Let $g=B+H$ be a sum of at most $N$ Gaussians on a compact interval $I$.
Assume a gap in precision: the terms in $B$ have precision at most $A$,
while those in $H$ have precision strictly greater than $\Gamma$, where
$0<A<\Gamma$.
For $x_0\in I$ with $\op{dist}(x_0,\partial I)\ge\Gamma^{-1/2}$
and every real $v$,
\begin{equation}\label{eq:gaussian-microgap}
 |B(x_0+iv)|\le
 \exp\!\left\{C(N+1)\log\!\left(\frac{C(N+2)\Gamma}{\Gamma-A}\right)
                  +\Gamma v^2\right\}\|g\|_I.
\end{equation}
The constant $C$ is absolute and the coefficients may be real or complex. No
separation of the centers is assumed.
\end{theorem}
When $\Gamma/(\Gamma-A)$ is bounded by a fixed power of $N+1$, the loss apart from
$e^{\Gamma v^2}$ is $\exp(O(N\log(N+2)))$. Unlike the common-width estimates
\citep{Erdelyi2009}, this controls one component of a mixed-width sum. We first prove two
facts about the samples used to obtain the bound.

To see why a precision gap is useful, write each term as a heat evolution. The identity we need is
$e^{a x^2+bx}=\int e^{xt}G_a(t-b)\,dt$ for $a>0$.
Here $t$ is an auxiliary integration variable.
After Gaussian normalization, broad atoms have this real-source form;
narrow atoms instead have a negative quadratic exponent. We cancel the
latter by a polynomial in the sampling shift.

For one narrow atom whose samples at $0,\tau,2\tau$ are
$1,\alpha,\alpha^2\zeta$, where $\alpha>0$ and $0<\zeta<1$, the filter
\[
 R(z)=z^2-2\alpha\zeta z+\alpha^2\zeta
     =(z-\alpha\zeta)^2+\alpha^2\zeta(1-\zeta)>0
\]
annihilates both the samples and their index-weighted samples.
The general construction below uses the same double-zero condition:
it cancels the narrow atoms and forces positivity on the real source.

Let $P(z)=\sum_{k=0}^d p_kz^k$ be a nonzero real polynomial of degree $d$,
and let $r_+(P)$ count its positive roots with multiplicity. Fix $\tau>0$
and set
\[
 W(x,t)=\sum_{k=0}^d p_k e^{k\tau x-(k\tau)^2t}.
\]
Thus $W_t=-W_{xx}$.

\begin{lemma}\label{lem:heat-multiple-zero-budget}
There are at most $(d-r_+(P))/2$ distinct points
$(x,t)\in\RR\times(0,\infty)$ with $W=W_x=0$.
\end{lemma}
\begin{proof}
This is a count of the zeros lost under forward heat flow
\citep{Angenent1991}. Write $Z(t)$ for the number of zeros counted with
multiplicity and $V(t)$ for sign changes. Each slice is a polynomial of
degree $d$ in $e^{\tau x}$, so $Z(t)\le d$ and $Z(0)=r_+(P)$.
For $t_1<t_2$, termwise integration gives
$W(\cdot,t_1)=G_{t_2-t_1}*W(\cdot,t_2)$, hence $Z(t_1)\le V(t_2)$
by \cref{lem:gaussian-variation-diminution}. If $q_i$ multiple zeros
occur at each of finitely many times $0<t_1<\cdots<t_m$, then
$2q_i\le Z(t_i)-V(t_i)\le Z(t_i)-Z(t_{i-1})$, where $t_0=0$.
Summing gives $2\sum_i q_i\le d-r_+(P)$.
\end{proof}

\begin{lemma}\label{lem:positive-annihilator}
Let $Q$ be monic of degree $s$ with all roots positive, counted with multiplicity. Given $q$ distinct pairs $(\beta_j,\nu_j)$ with $\nu_j>0$, and any $\tau>0$, there is a unique monic real polynomial $R$ of degree $2q$ such that, writing $P=QR=\sum p_kz^k$,
\[
 \sum_kp_ke^{\beta_jk\tau-\nu_j(k\tau)^2}=0,
 \qquad
 \sum_k k\tau p_ke^{\beta_jk\tau-\nu_j(k\tau)^2}=0
 \quad(1\le j\le q).
\]
Moreover $R(z)>0$ for $z>0$ and $R(0)\ge0$.
\end{lemma}
\begin{proof}
There are $2q$ homogeneous real equations for the $2q+1$ coefficients
of a polynomial $R$ of degree at most $2q$, so a nonzero solution exists.
Every such solution makes $QR$ have the $q$ distinct multiple-zero
points $(\beta_j,\nu_j)$. \cref{lem:heat-multiple-zero-budget} and
$r_+(QR)=s+r_+(R)$ give
\[
 2q\le\deg(QR)-r_+(QR)=\deg R-r_+(R)\le2q.
\]
Thus every nonzero solution has degree $2q$ and no positive roots.
Normalize it monic. Two monic solutions would have a nonzero difference
of smaller degree, which is impossible by the same bound. Monicity and
absence of positive roots give $R(z)>0$ for $z>0$; continuity gives
$R(0)\ge0$. For $q=0$ take $R=1$.
\end{proof}

The polynomial cancels the narrow terms. To recover the broad source from the
remaining integral, we must also show that its mass cannot all lie close to zeros of the
polynomial.

\begin{lemma}\label{lem:finite-grid-mass-recovery}
Let $h\ne0$ be real and integrable with $\|h\|_\infty\le K\|h\|_1$.
At all grid points $u=\pm k\tau$, $0\le k\le D$, suppose
$F(u)=\int e^{ut}h(t)\,dt+E(u)$ with absolute convergence, where
$\tau>0$ and $D\ge1$ is an integer. For each $\sigma=\pm1$, assume
there is a nonzero real polynomial $P_\sigma$ of degree at most $D$ such that
\[
 P_\sigma(e^{\sigma\tau t})h(t)\ge0,\qquad
 \sum_k[z^k]P_\sigma\,E(\sigma k\tau)=0.
\]
Then, for an absolute constant $C$,
\[
 \|h\|_1\le2\{C(1+K/\tau)\}^{D}
       \max_{\sigma=\pm1,\,0\le k\le D}|F(\sigma k\tau)|.
\]
\end{lemma}
\begin{proof}
Choose $\sigma$ so that
$m=\int_{\sigma t\ge0}|h(t)|\,dt\ge\|h\|_1/2$. The conditional probability
\[
 d\mu(t)=m^{-1}\mathbf1_{\{\sigma t\ge0\}}|h(t)|\,dt
\]
has density at most $2K$.
Write $P_\sigma=c\prod_{j=1}^d(z-a_j)$, $d\le D$, and divide
by $|c|\prod_j(1+|a_j|)$ to obtain a real polynomial $U$. Its coefficient
$\ell^1$ norm is at most one and $U(e^{\sigma\tau t})h(t)\ge0$.
On the chosen half-line $z=e^{\sigma\tau t}\ge1$, so
\[
 |U(z)|=\prod_j\frac{|z-a_j|}{1+|a_j|}
       \ge\prod_j\frac{|z-a_j|}{z+|a_j|}.
\]
For a nonzero root $a$, put $b_a=\sigma\tau^{-1}\log|a|$. Its ratio satisfies
\[
 f_a(t):=\frac{|e^{\sigma\tau t}-a|}{e^{\sigma\tau t}+|a|}
 \ge\left|\tanh\frac{\tau(t-b_a)}2\right|
 \ge c\min\{\tau|t-b_a|,1\}.
\]
A zero root contributes one. The density bound gives
\[
 \EE_\mu\left(\log\frac1{\tau|t-b|}\right)_+
 =\int_0^\infty\mu\{|t-b|<e^{-u}/\tau\}\,du
 \le1+\bigl(\log(4K/\tau)\bigr)_+.
\]
Jensen therefore bounds the expected product of the root ratios below by
$\{C(1+K/\tau)\}^{-d}$. With the coefficients of $U$ as sample weights,
positivity and exact exterior cancellation give
\[
 \max_{0\le k\le D}|F(\sigma k\tau)|
 \ge\left|\sum_k[z^k]U F(\sigma k\tau)\right|
 =\int |U(e^{\sigma\tau t})h(t)|\,dt
 \ge\frac{m}{\{C(1+K/\tau)\}^D}.
\]
Since $m\ge\|h\|_1/2$, this proves the claim.
\end{proof}

\begin{proof}[Proof of \cref{thm:gaussian-microgap}]
First take real coefficients and translate $x_0$ to zero. Write $p$ and $q$ for
the numbers of terms in $B$ and $H$, and put $\Delta=\Gamma-A$. If $B=0$ there is nothing to
prove. To bound $B$, we write $e^{\Gamma x^2}B(x)$ as a Laplace transform:
\[
 e^{\Gamma x^2}B(x)=\int e^{xt}h(t)\,dt,\qquad
 h(t)=\sum_{j=1}^p a_je^{-\lambda_jb_j^2}
 G_{\Gamma-\lambda_j}(t-2\lambda_jb_j).
\]
This identity also holds for complex $x$. By
\cref{lem:gaussian-mixture-sign-changes,lem:gaussian-source-norming},
$h$ has at most $2p-2$ sign changes and satisfies
$\|h\|_\infty\le K\|h\|_1$, where $K=Cp/\sqrt\Delta$.
Write $s$ for its number of sign changes.
Choose the grid before using the sign-change locations. Set
\[
 D=2N+1\ge\max(1,s+2q),\qquad
 \tau=\frac{1}{(D+1)\sqrt\Gamma}.
\]
Let $r_1,\dots,r_s$ be its sign-change locations. For each grid sign, take
$Q_\sigma(z)=\pm\prod_{i=1}^s(z-e^{\sigma\tau r_i})$, with sign chosen so that
$Q_\sigma(e^{\sigma\tau t})h(t)\ge0$.
The narrow group instead has normalization
\[
 E(x)=e^{\Gamma x^2}H(x)=\sum_{j=1}^q
 d_je^{-\mu_jc_j^2}e^{\beta_jx-\nu_jx^2},
 \quad\beta_j=2\mu_jc_j,\quad\nu_j=\mu_j-\Gamma>0.
\]
Combine repeated pairs. For each grid sign, apply \cref{lem:positive-annihilator}
to the monic version of $Q_\sigma$ and the pairs $(\sigma\beta_j,\nu_j)$. The polynomial
$P_\sigma=Q_\sigma R_\sigma$ then has the sign of $Q_\sigma$ on the positive axis, and its
coefficients cancel the samples of $E$. The degree is at most $s+2q$.

Write $E_{\rm grid}=\max_{|k|\le D}|g(k\tau)|$ in the translated
coordinates. For $F(x)=e^{\Gamma x^2}g(x)$ the sampled maximum is at most
$eE_{\rm grid}$, since $\Gamma(D\tau)^2<1$.
The annihilators depend on the field, but their coefficients act on
these same prescribed samples; neither their roots nor $v$ changes the grid.
\cref{lem:finite-grid-mass-recovery} gives
$\|h\|_1\le2e\{C(1+K/\tau)\}^D E_{\rm grid}$, and
\[
 \log\!\left[2e\{C(1+K/\tau)\}^D\right]
 \le C+D\log\!\left[C+CK(D+1)\sqrt\Gamma\right]
 \le C(N+1)\log\!\frac{C(N+2)\Gamma}{\Delta}.
\]
Here $D\le2N+1$, $p\le N$, and $\Gamma/\Delta>1$.
The Laplace representation also bounds $B$ at $iv$:
\[
 B(iv)=e^{\Gamma v^2}\int e^{ivt}h(t)\,dt.
\]
Taking the absolute value gives the stated bound in terms of the grid maximum.
For complex coefficients apply the real
result separately to the lists of real and imaginary coefficients, using
the same fixed grid. Each sampled maximum is at most $E_{\rm grid}$, so
adding the bounds changes only the absolute constant. The stated distance condition on $x_0$ puts all grid points in $I$, giving
$E_{\rm grid}\le\|g\|_I$ and the interval-norm version.
\end{proof}

The recovery estimate controls a broad component on the observation
interval. We now ask how small a narrow field is far from its centers. For a one-sided list with precisions at least $M$, translate and
reflect so that the centers are nonpositive and the tested $x>0$.
With $z=x^2$, removing the common factor $e^{-Mz}$ leaves terms
$e^{-\delta z-a\sqrt z}$, $\delta,a\ge0$.
Its real Laplace source is a shifted first-passage measure. Bounding the
sign changes of this source will control the whole field, even when its
individual coefficients are large.

The required positive density is explicit:
\[
 q_a(t)=\frac{a}{2\sqrt\pi}t^{-3/2}e^{-a^2/(4t)}
       =4\pi aK_3(t;0,a),\qquad a,t>0,
\]
with $K_3$ from \cref{eq:radial-heat-kernel}.

Let $q_a$ be the probability measure with this density for $a>0$, and
$q_0=\delta_0$. By \cref{eq:positive-subordination},
$\int e^{-zs}\,dq_a(s)=e^{-a\sqrt z}$. For a signed measure, the number
of ordered sign changes can equivalently be tested by nonnegative continuous
functions with successive disjoint ordered supports: $K+2$ such functions
with nonzero alternating integrals witness more than $K$ changes. This
formulation includes atoms and is closed under weak convergence with
uniformly bounded total variations.

\begin{lemma}\label{lem:flux-signs}
For $p\ge1$, real $d_j$, $\tau_j\ge0$, and $a_j\ge0$, the signed measure
\[
 \nu=\sum_{j=1}^p d_jq_{a_j}(\,\cdot-\tau_j)
\]
is zero or has at most $2p-2$ ordered sign changes. Repeated times and
locations, collisions, and zero coefficients are allowed.
\end{lemma}
\begin{proof}
The measure $q_{a_j}(\,\cdot-\tau_j)$ is the law of $\tau_j+a_j^2X$ for $X$
with law $q_1$, also when $a_j=0$. Thus perturbing the locations, birth times,
and coefficients gives weak convergence with bounded total variation. By the
sign-witness criterion, it suffices to take $a_j>0$ and
$\tau_1<\cdots<\tau_p$, with $d_1\ne0$ and with the flux from earlier births
nonzero at every later birth:
\[
 \sum_{i<j}d_i q_{a_i}(\tau_j-\tau_i)\ne0\qquad (2\le j\le p).
\]
For fixed positive locations and distinct times these conditions exclude
only finitely many proper hyperplanes in the coefficients.

Put
\[
 U(x,t)=\sum_{\tau_j<t}d_j\{G_{t-\tau_j}(x-a_j)-G_{t-\tau_j}(x+a_j)\}.
\]
The field is odd, and $U_x(0,t)$ is the density of $\nu$. The contribution
of a new birth to the flux tends to zero there, so the flux does not change
sign at a birth. Between births it is analytic and is not identically zero:
it is nonzero just after the first birth, and at every later birth by
construction. On each time slice after the first birth, $U$ is nonzero
because the earliest pair has the largest variance and dominates as
$x\to+\infty$. Its spatial zero count is finite by
\cref{lem:gaussian-mixture-sign-changes,lem:gaussian-variation-diminution},
factoring out a positive common convolution time.

Let $V_+(U)$ count spatial sign changes on $x>0$. Odd reflection gives
$V(U)=2V_+(U)+1$. Between births, heat evolution cannot increase $V_+(U)$.
At a flux reversal the zero at the origin has multiplicity at least three,
so the spatial zero count there is at least $2V_+(U)+3$. By
\cref{eq:gaussian-sign-ledger}, reaching that slice from any earlier slice
since the last birth therefore decreases $V_+(U)$ by at least one.
The first pair starts with no sign changes on $x>0$. Each subsequent birth
inserts one atom on that half-line, adding at most two changes to the source;
convolution cannot add any more. Chaining these inequalities through any
finite selection of flux reversals gives at most $2p-2$ in total.
\end{proof}

The sign count now gives control of the transform at a later time from its values
on an earlier interval.

\begin{lemma}\label{lem:finite-sign-laplace}
Let $\nu$ be a finite real signed measure on $[0,\infty)$ with at most $s$
ordered sign changes, where $s\ge0$ is an integer, and put
$H(t)=\int e^{-\lambda t}\,d\nu(\lambda)$. For $S\ge r>0$ and $s\ge1$,
\begin{align}
 |H(S)|&\le2(2eS/r)^s
       \max_{0\le j\le s}|H(jr/s)|,
       \label{eq:finite-sign-endpoint}\\
 \|H\|_{[0,S]}&\le2(2eS/r)^s\|H\|_{[0,r]}.
       \label{eq:finite-sign-interval}
\end{align}
For $s=0$, monotonicity for a measure of one sign gives constant one in the interval estimate and $|H(S)|\le|H(0)|$.
\end{lemma}
\begin{proof}
The zero source and one-sign case follow from monotonicity. For $s\ge1$, we choose
the variable so that the observed grid values become polynomial moments. Put
$\delta=r/s$ and push $\nu$ forward by $x=e^{-\delta\lambda}$ to a
finite signed measure $\mu$ on $[0,1]$. Choose its actual $q\le s$
separator nodes $\xi_i$, repeated if necessary, so that
$\epsilon Q\,d\mu\ge0$ for one $\epsilon\in\{1,-1\}$, where
$Q(x)=\prod_{i=1}^q(x-\xi_i)$. If $q=0$, monotonicity already gives
\cref{eq:finite-sign-endpoint} with constant one; suppose $q\ge1$.

Set $M=sS/r\ge s$ and $f(x)=x^M$. Hermite-interpolate $f$ at these
$q$ nodes by a polynomial $P$ of degree at most $q-1$. Even when $M$
is not an integer, $f\in C^q[0,1]$ and its interpolation remainder is
\[
 f-P=Qg,\qquad 0\le g\le\binom Mq.
\]
Consequently $\int f\,d\mu$ lies between the integrals of $P$ and
$P+\binom Mq Q$. Reversing $\epsilon$ reverses these endpoints and
leaves the same absolute bound. In Newton form the order-$j$
coefficient lies in $[0,\binom Mj]$, while a product of $j$ factors
$x-\xi_i$ has coefficient $\ell^1$ norm at most $2^j$. Both bounding
polynomials therefore have coefficient norm at most
\[
 \sum_{j=0}^q2^j\binom Mj
 \le\sum_{j=0}^s\frac{(2M)^j}{j!}
 \le\frac{2(2M)^s}{s!}\le2(2eS/r)^s.
\]
Their moments are $\int x^j\,d\mu=H(jr/s)$, proving
\cref{eq:finite-sign-endpoint}. Repeated nodes and atoms at them cause
no difficulty because the remainder vanishes there. A source atom at
$\lambda=0$ maps to $x=1$.

Apply the endpoint estimate to every tested $t\in[r,S]$, and use the
observed interval norm on $[0,r]$, to obtain
\cref{eq:finite-sign-interval}. No exponential moment left of zero is
needed.
\end{proof}

The endpoint grid does not control the entire inner interval. For example,
$H(t)=e^{-at}-e^{-2at}$ has one source sign change, $H(0)=0$ and
$H(r)\to0$ as $a\to\infty$, but its interior peak is $1/4$.
The power $s$ in \cref{eq:finite-sign-interval} is necessary: the
source of $(1-e^{-\epsilon t})^s$ has $s$ changes, and its interval-norm
ratio tends to $(S/r)^s$ as $\epsilon\to0$.

We can now use the finite-sign estimate to control narrow Gaussian sums
away from their centers. The bounds use the observed field norm, not
the sum of the coefficient magnitudes, and every split preserves the
original indices.


\begin{lemma}\label{lem:gaussian-concentration}
Let $F(x)=\sum_{j=1}^nw_je^{-\lambda_j(x-c_j)^2}$ with $\lambda_j\ge M>0$.
For $J=[a,b]$, $a<x<b$, set
$d_J(x)=\min\{x-a,b-x,\min_j|x-c_j|\}$.
There are absolute $C,c>0$ such that
\begin{equation}\label{eq:gaussian-concentration}
 |F(x)|\le Ce^{Cn-cMd_J(x)^2}\|F\|_J.
\end{equation}
On the whole line omit the endpoint distances. No coefficient, center, or
separation bound is required.
\end{lemma}
\begin{proof}
The zero field is immediate. First consider a real field whose centers are all on
one side of the test interval; after translation and reflection take $c_j\le0$. Set
$a_j=-2\lambda_jc_j\ge0$ and
$d_j=w_je^{-\lambda_jc_j^2}$. Subordination gives
\[
 H(z):=e^{Mz}F(\sqrt z)
 =\sum_jd_je^{-(\lambda_j-M)z-a_j\sqrt z}
 =\int e^{-sz}\,d\nu(s),\qquad
 \nu=\sum_jd_jq_{a_j}(\,\cdot-(\lambda_j-M)).
\]
This is a finite signed measure on $[0,\infty)$, including when a center
is zero. \cref{lem:flux-signs} bounds its sign changes by $2n-2$.
Apply \cref{lem:finite-sign-laplace} with $S=t^2$, $r=t^2/4$.
Its factor is at most $2(8e)^{2n-2}\le e^{16n}$ (and is one when
$n=1$). For every $t>0$ we obtain
\begin{equation}\label{eq:gaussian-one-sided}
 |F(t)|\le e^{16n-3Mt^2/4}\|F\|_{[0,t/2]}.
\end{equation}
Indeed $|F(t)|=e^{-Mt^2}|H(t^2)|$ and
$\|H\|_{[0,t^2/4]}\le e^{Mt^2/4}\|F\|_{[0,t/2]}$.
Translation and reflection give both one-sided versions. For complex
coefficients rotate the tested value to the positive real axis and apply
the real estimate to the real part of the rotated list; its observed norm
is no larger than that of the original list.

For general centers, we use the one-sided estimate on two sublists, without
estimating their coefficients. Fix $d=d_J(x)>0$ and split the original indices into
left and right fields $F_-,F_+$ on $[x-d,x+d]\subset J$. Write their norms
there as $X,Y$, and the total norm as $G$. Outside the left endpoint strip
of width $d/2$, \cref{eq:gaussian-one-sided} bounds $F_-$ by
$e^{16n-3Md^2/16}X$; the reflected bound holds for $F_+$ outside its right
strip. If $Md^2\ge C_0n$, choose the absolute $C_0$ so these factors are at
most $1/4$. Each nonzero field then attains its norm in its own strip,
where the other is at most one quarter of its norm.
At a maximum of the larger field, the other contributes at most a quarter of its norm, so $G\ge(3/4)\max(X,Y)$.
Apply the one-sided estimates at $x$. If $Md^2<C_0n$, or $d=0$, the ordinary
norm bound suffices after increasing $C$. Increasing $J$ to the whole line
gives the endpoint-free assertion. Every split uses exact original indices.
\end{proof}

To isolate the terms used in a local test, we need decay on each atom's own width scale,
even when the list spans a large precision range.
For a list $F$ of at most $N$ entries with $\lambda_j\ge M>0$, put $n=N+1$.
For $x\in\op{int}I$,
\begin{equation}\label{eq:intrinsic-concentration}
 |F(x)|\le C e^{Cn\log n-cQ_I(x)}\|F\|_I,\qquad
 Q_I(x)=\min\left\{M\op{dist}(x,\partial I)^2,
                       \min_j\lambda_j|x-c_j|^2\right\}.
\end{equation}
On $\RR$ omit the endpoint term. The empty list is trivial.
Indeed, write $d=\op{dist}(x,\partial I)$; the norm bound suffices
if $Md^2<16$. Starting with the smallest remaining precision $m$, take all
remaining terms as the last block if their precisions are at most $2m$.
Otherwise choose an empty gap in $[2m,5m/2]$ of length at least $m/(2n)$,
and end the block at its midpoint $\Gamma$. This gives at most $N$ nonempty
blocks, each of precision ratio at most $5/2$. The left endpoint $A$ of
each gap satisfies $\Gamma/(\Gamma-A)\le 10n$. Recover the proper prefixes
directly from $F$ on $[x-d/2,x+d/2]$ by \cref{thm:gaussian-microgap}; the
last prefix is $F$ itself. Subtracting consecutive prefixes bounds each
block's norm there by $e^{Cn\log n}\|F\|_I$.
For a block of minimum precision $A$, its concentration distance satisfies
$A d_{[x-d/2,x+d/2]}(x)^2\ge cQ_I(x)$.
Sum \cref{lem:gaussian-concentration} over these blocks.
On $\RR$, apply recovery on arbitrarily large finite intervals and then use global concentration.

%% file: sections/08_fixed_census.tex
\section{Combining local lower bounds}\label{sec:census}

A lower bound near each join is not yet a lower bound for the whole fit. Indeed, if we let the local comparisons choose their own terms, they may count the same Gaussian more than once. We instead divide the original terms by center and width, and then choose comparison points where the terms in the appropriate group suffice.

Recall that a Gaussian shape can be identified with the center--width point $z=c+iy$ in the upper half-plane
$\HH$, with $y>0$ and precision $\lambda=y^{-2}$.
The hyperbolic distance and the perpendicular projection to the vertical
site line through $b$ are
\begin{equation}\label{eq:gaussian-distance}
 \cosh d_{\HH}(c+iy,c'+iy')
 =\frac{(c-c')^2+y^2+(y')^2}{2yy'},
\end{equation}
\begin{equation}\label{eq:gaussian-projection}
 r_b(z)=\sqrt{(c-b)^2+y^2},\qquad p_b(z)=-\log r_b(z),\qquad
 D_b(z)=\op{arsinh}\frac{|c-b|}{y}.
\end{equation}
The foot is $b+ir_b(z)$, and $-\log y-p_b=\log\cosh D_b$.
Thus projection depth alone does not control width without a transverse bound.

\begin{figure}[!t]
\centering\twopanelgraphic{\textwidth}{16bp}{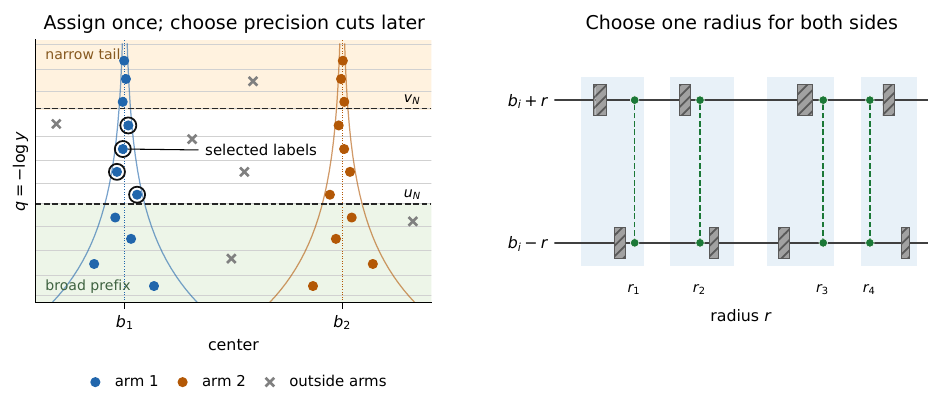}
\caption{(a) After removing a vanishing fraction of terms, we assign each Gaussian in our near-optimal approximant to a particular join and range of scales. These bins remain fixed across tests. (b) Each range of scales determines a range of distances from the join at which we test the approximant. We build a reference fit on a slightly smaller range, and mark intervals (blue) where its error does not change sign. In each interval, we choose one radius (green) at which to sample, avoiding radii too close to the centers of narrow Gaussians omitted from the local test (grey).}
\label{fig:fixed-assignment}
\end{figure}

Let $G$ be a signed list of $n_N\le N$ original Gaussians.
Fix a compact interval $I_1$ contained in the interior of $I_0$,
distinct sites $b_i$ in the interior of $I_1$, and a depth cap $T>0$.
Put $n=N+1$. The projection height of an original shape
$c_j+i\lambda_j^{-1/2}$ at site $b_i$ is
$\rho_i(j)=\sqrt{(c_j-b_i)^2+\lambda_j^{-1}}$.
Assign retained labels to sites using only their centers and widths:
\begin{equation}\label{eq:canonical-site-tubes}
 \cK_{i,N}=\left\{j:
 n^{12}\le\lambda_j\le e^{2(T+4)\sqrt N},\quad
 |c_j-b_i|\sqrt{\lambda_j}\le8n^4\right\},
 \qquad
 D_N=\{1,\ldots,n_N\}\setminus\bigcup_i\cK_{i,N}.
\end{equation}
For large $N$ these sets are disjoint: their centers lie within $8n^{-2}$
of distinct sites. For every retained label $j$, write $i(j)$ for its unique assigned site.
For $j\in\cK_{i,N}$ write
$d_{j,N}=-\frac{\log\rho_i(j)}{\sqrt N}$. Its foot depth is positive eventually,
and its transverse distance to the downward site ray satisfies
\[
 \op{arsinh}(|c_j-b_i|\sqrt{\lambda_j})
 \le5\log N+O(1).
\]
Let $C_{i,N}(a,b)$ count the retained labels on site $i$ with $a<d_{j,N}\le b$.
These bins, including the endpoint choices $a=0$ or $b=\infty$, depend only on the original
list. \cref{fig:fixed-assignment} shows how the fixed bins are used to select paired test points.

A test uses a smaller annulus than the range of depths assigned to it. The gaps
between their endpoints allow precision-gap recovery
(\cref{thm:gaussian-microgap}) and individual-width concentration
\cref{eq:intrinsic-concentration} to isolate the original terms used in the test.

\begin{proposition}
\label{prop:canonical-localization}
Fix a test annulus strictly inside the range of depths assigned to it:
$0<a<a'<b'<b<T$. For any $K>0$ there is a sublist $W_{i,N}$ of the original
terms in bin $(a,b]$ at site $i$, and an auxiliary Gaussian sum $P_i$ with
$O_{a'-a,b-b',K}(\sqrt N\log(N+1))$ terms. For each fixed $c>0$ and all
sufficiently large $N$, consider any interval
$J\subset [e^{-b'\sqrt N},e^{-a'\sqrt N}]$ lying in $[r_J/2,2r_J]$ for some $r_J>0$,
with length at least $cr_J/N$. Then $J$ contains a radius $r'$ such that
\begin{equation}\label{eq:arm-buffered-replacement}
 |G-W_{i,N}-P_i|(b_i\pm r')
       \le e^{-K\sqrt N}\|G\|_{I_0}
\end{equation}
for both signs. The sublist and auxiliary sum work for all such intervals; neither
is chosen using $J$.
\end{proposition}

We first use the proposition to count terms and then prove it below.

The single corner $|x|$ shows how to use a fixed depth bin. Suppose $G_N$ attains the sharp coefficient $\pi$ for $|x|$, choose
$T>\pi+2$, and normalize depth by writing $s=d/\pi$.
The local demand beyond $s$ is
$p(s)=(1-s)_+^2$. Consider the fixed bin $1/4<s\le3/4$.
Test the smaller annulus with depth endpoints $1/4+\varepsilon$ and
$3/4-\varepsilon$, where $0<\varepsilon<1/4$.
\cref{prop:canonical-localization} and annular charge
(\cref{thm:annular-charge}) force its witness to use at least
\[
 \bigl[p(1/4+\varepsilon)-p(3/4-\varepsilon)\bigr]N-o(N)
 =(1/2-2\varepsilon)N-o(N)
\]
original labels. This gives a lower bound of $1/2$
as $\varepsilon\to0$. Applying the same argument to the complementary
shallow and deep bins, with endpoint limits, forces fractions $7/16$ and
$1/16$. Their sum leaves at most $1/2$ for the middle bin, so its population
tends to $1/2$. The selected terms may differ between tests; the counted bins stay fixed.

Since the bin assignments are fixed, the same counting argument gives
simultaneous bounds at all joins and depths. For an achieved rate
$\theta$, write $p_i(t)=(\theta-\alpha_i
t)_+^2/(\alpha_i\pi^2)$ and $p_i(\infty)=0$. This is the fraction demanded beyond depth $t$ at
site $i$; its drop across a bin gives the lower bound for that bin.
\begin{proposition}
\label{prop:original-census}
Let $f$ belong to the full interval class of \cref{def:canonical-target-class},
with at least one active site and active orders $\alpha_i$.
Suppose original signed Gaussian lists $G_N$, with $n_N\le N$ entries,
satisfy $\|f-G_N\|_{I_0}\le e^{-\theta\sqrt N+o(\sqrt N)}$, $\theta>0$.
Put $S=\sum_i\alpha_i^{-1}$ and $\kappa=\pi/\sqrt S$. For any sufficiently large
fixed cap $T$, the assignment in \cref{eq:canonical-site-tubes} gives $\theta\le\kappa$ and,
for each fixed bin $0\le a<b\le\infty$,
\begin{equation}\label{eq:original-bin-demand}
 \liminf_{N\to\infty}\frac{C_{i,N}(a,b)}N\ge p_i(a)-p_i(b).
\end{equation}
If $\theta=\kappa$, then $|D_N|=o(N)$ and $C_{i,N}(a,b)/N\to p_i(a)-p_i(b)$. In
the original list, the fraction within Euclidean distance $e^{-t\sqrt N}$ of $(b_i,0)$ tends
to $p_i(t)$ for fixed $t>0$; the fraction within $N^{-1}$ tends to $p_i(0)$. Retained labels
lie within hyperbolic distance $5\log N+O(1)$ of their assigned downward rays and have
precisions at most $e^{C\sqrt N}$. All counts are of original entries, including repetitions
and zero coefficients.
\end{proposition}
\begin{proof}
We first prove the lower bound for a bin with positive endpoints inside the depth cap.
Fix $T=T_*>2+\max_i\theta/\alpha_i$ once, and use the canonical sets
in \cref{eq:canonical-site-tubes}. They fix $D_N$ and $i(j)$ before
any tests. For fixed $0<a<a'<b'<b<T_*$, apply
\cref{prop:canonical-localization} with $K>\theta$.
The norms $\|G_N\|_{I_0}$ are bounded. The physical references of
\cref{lem:physical-reference} provide radius intervals with the
relative widths required there. The resulting list uses
$\#\op{indices}(W_{i,N})+o(N)$ entries and fits $f$ at the paired samples
with error $e^{-\theta\sqrt N+o(\sqrt N)}$. The sample-based lower bound in
\cref{thm:annular-charge} gives
\[
 \liminf_N\frac{C_{i,N}(a,b)}N
 \ge\liminf_N\frac{\#\op{indices}(W_{i,N})}N
 \ge p_i(a')-p_i(b').
\]
Let $a'\to a$ and $b'\uparrow b$. Positive finite subintervals
inside $(a,b]\cap(0,T_*)$ and endpoint limits give
\cref{eq:original-bin-demand}, including endpoints zero and infinity,
since $p_i(T_*)=0$. 

We now sum the lower bounds over sites. At the sharp rate they use the whole
budget, which also supplies upper bounds.
Disjoint full-arm demands imply
\[
 \liminf_N\frac{n_N-|D_N|}N\ge\sum_i p_i(0)
 =\frac{\theta^2S}{\pi^2}.
\]
Since $n_N\le N$, this gives $\theta\le\kappa$.
When $\theta=\kappa$, the right side is one, so $|D_N|=o(N)$.
The complement of any fixed bin is a finite disjoint union of bins.
Its lower demand is one minus the demand of the chosen bin,
so the total budget gives the matching upper count.

For a fixed depth $t>0$, the original shapes within distance
$e^{-t\sqrt N}$ of $(b_i,0)$ that were not deleted belong to arm $i$
and have $d_{j,N}>t$. Their count differs from the raw count by at
most $|D_N|$. The retained shapes of arm $i$ are at Euclidean distance
$O(N^{-2})$ from $(b_i,0)$ by \cref{eq:canonical-site-tubes},
while the other arms are at positive distance. This also gives the
population in the ball of radius $N^{-1}$.
\end{proof}

\begin{proof}[Proof of \cref{prop:canonical-localization}]
Fix compact intervals $I_2$ and $I_3$ around $b_i$, with $I_2$
contained in the interior of $I_0$ and $I_3$ in the interior of $I_2$.
We first separate the widths well above and below the test annulus. On the annulus we approximate the broad terms by an auxiliary Gaussian sum.
In fixed-factor neighborhoods of the precision scales $e^{(a+a')\sqrt N}$ and $e^{(b+b')\sqrt N}$, choose gaps containing no fitted precision, with thresholds $\Gamma_0=e^{2u}$, $\Gamma_1=e^{2v}$,
where $u=(a+a')\sqrt N/2+O(1)$, $v=(b+b')\sqrt N/2+O(1)$.
Thus broad widths exceed the largest test radius, and deep widths are
smaller than the smallest test radius, each by an exponential buffer.
Write
\[
 B=G_{\lambda\le\Gamma_0},\qquad
 F=G_{\Gamma_0<\lambda\le\Gamma_1},\qquad H=G_{\lambda>\Gamma_1}.
\]
Apply the recovery estimate to $B$ and $B+F$. Taking differences with each other and with $G$ bounds $B$, $F$, and $H$ by $e^{Cn\log n}\|G\|_{I_0}$ on $I_2$.
Complex recovery gives the same bound for $B$ on $|z-b_i|\le R=ce^{-u}$.
On $|x-b_i|\le h=e^{-a'\sqrt N}$, $\log(R/h)\ge(a'-a)\sqrt N/2-O(1)$.
Taylor approximation to the required tolerance therefore needs degree
\begin{equation}\label{eq:local-carrier-degree}
 d=O_{a'-a}(\sqrt N\log n+K+1)=o(N).
\end{equation}
If the polynomial is zero, take $P_i=0$; otherwise \cref{lem:polynomial-gaussian-realization}
approximates it by $d+1$ Gaussian terms within the remaining error tolerance.
The resulting Gaussian sum $P_i$ has error $e^{-(K+1)\sqrt N}\|G\|_{I_0}$.

We now choose which terms to keep from the intermediate widths. A gap in
normalized center distance separates the nearby terms from the ones farther away.
The normalized center distances $|c_j-b_i|\sqrt{\lambda_j}$ of the terms in $F$ leave a gap of length at least $n^3$ in $[n^4,2n^4]$, including boundary gaps.
Take its middle half $[t_-,t_+]$, put $g=t_+-t_-\ge n^3/2$, and let $C$ contain
the labels below it. Write $D=F-C$ for the discarded sum.
Here $\Gamma_0\ge n^{12}$ eventually.

Partition $F$ into consecutive blocks of comparable precision, using the
prefix-recovery argument of \cref{eq:intrinsic-concentration}. This time, at the
first remaining precision $A$, choose an empty gap in
$[(1+1/(100n))A,(1+1/(50n))A]$ and cut at its midpoint.
Use the remaining terms as the last block if their precisions are at most
$(1+1/(50n))A$. The gap can be chosen with length at least $A/(100n^2)$,
so every proper prefix is recovered on $I_3$ with loss $e^{O(n\log n)}$.
Subtract consecutive prefixes to obtain
$\|F_j\|_{I_3}\le e^{Cn\log n}\|F\|_{I_2}$ for each block $F_j$.

Write $F_j=C_j+D_j$ using the selected and discarded labels of that
block, and let $A_j,B_j$ be its smallest and largest precisions.
The selected centers lie within $t_-/\sqrt{A_j}$ of $b_i$; the discarded
centers lie at distance at least $t_+/\sqrt{B_j}$. Since
$B_j/A_j\le 1+1/(50n)$, $t_+\le 2n^4$, and $g\ge n^3/2$, the two
radii differ by at least $g/(2\sqrt{A_j})$ for all large $n$.
If $X_j=\|C_j\|_{\RR}>0$, take a maximum point $x_j$.
By \cref{lem:gaussian-concentration} on the whole line, $x_j$ is within
$C\sqrt{n/A_j}$ of some selected center. In particular, $x_j\to b_i$
uniformly in the blocks, and its distance to each discarded center is at least
$g/(3\sqrt{A_j})$ for large $n$.

Apply \cref{lem:gaussian-concentration} to $D_j$ on $I_3$ at $x_j$.
The endpoints of $I_3$ are farther than the scale $g/\sqrt{A_j}$ since
$A_j\ge\Gamma_0$. Thus, with $\delta_n=e^{Cn-cg^2}=o(1)$ (increasing $C$
if necessary),
\[
 X_j\le \|F_j\|_{I_3}+\delta_n\|D_j\|_{I_3}
 \le (1+\delta_n)\|F_j\|_{I_3}+\delta_n X_j.
\]
The inequality also holds for empty selected or discarded sublists.
Absorb the last term and sum over the at most $N$ blocks to obtain
$\|C\|_{\RR}\le e^{Cn\log n}\|F\|_{I_2}$. No block changes the original labels or
the fixed geometric bins.

Set $W_{i,N}=C$.
Selected labels satisfy $|c_j-b_i|\sqrt{\lambda_j}\le2n^4<8n^4$ and
$u-C\log n\le-\log\rho_i(j)\le v$.
The gaps between the test depths and the bin endpoints give the required bin and upper precision bound.
We select these terms before choosing any sampling intervals. The discarded terms form
$U=G-B-C=D+H$, with $\|U\|_{I_2}\le e^{Cn\log n}\|G\|_{I_0}$.

For each term in $U$, exclude an interval of radius $n/\sqrt{\lambda_j}$ about its center.
Outside these intervals, \cref{eq:intrinsic-concentration} bounds $U$ on $I_3$ by
$e^{Cn\log n-cn^2}\|G\|_{I_0}$: all its precisions exceed $\Gamma_0$, and
the positive distance from $I_3$ to the endpoints of $I_2$ controls
the endpoint term. There are at most $N$ excluded intervals.
For a sampling interval $J\subset[r/2,2r]$, every excluded interval meeting $b_i\pm J$ has radius
at most $\eta_Nr$, where
\[
 \eta_N=C\{n^{-3}+ne^{-(b-b')\sqrt N/2}\},\qquad N^2\eta_N\to0.
\]
Indeed, an interval from $H$ has radius at most $ne^{-v}$. An interval from $D$ has
radius at most $n^{-3}|c_j-b_i|$, so one meeting $b_i\pm J$ has
$|c_j-b_i|\le3r$.
Each interval excludes at most $4\eta_Nr$ of the radii when both signs are
tested. Together they exclude at most $4N\eta_Nr=o(r/N)$, less
than the length of each sampling interval, so each contains a radius that is not excluded.
At this radius, the bound on $U$ and the approximation error of $P_i$ give
\cref{eq:arm-buffered-replacement}, uniformly over all families.
\end{proof}

\begin{proof}[Proof of \cref{thm:canonical-sharp-count}]
Here $L=\log(1/\eps)$ is the logarithmic error tolerance.
\cref{sec:targets-upper} proves the upper bound
$\limsup_{L\to\infty}N_{e^{-L}}(f;I)/L^2\le S/\pi^2$, including $S=0$.
If $S>0$, \cref{prop:original-census}
imposes $\theta^2S\le\pi^2$ on every achieved root-exponential
coefficient, including every better subsequence. Equivalently, a
subsequence of counts below $(S/\pi^2-\eta)L^2$ for a fixed
$\eta>0$ would produce a forbidden coefficient (enlarge its budget to
$N=\lceil\beta L^2\rceil$ with $\beta<S/\pi^2$ if necessary). This proves the matching count lower bound.
For $S=0$, nonnegativity and the upper bound suffice. Monotonicity
of the minimal count and finite strict fits give the equivalent error
law when $S>0$.
\end{proof}

%% file: sections/09_measured_star.tex
\section{Geometry of near-optimal approximants}\label{sec:measured-star}
Now that we have the sharp approximation rate for Gaussian approximation of targets with joins and cusps, we consider what the geometry of rate-attaining sequences of approximants must look like. We see here that such `near-optimal' sequences converge to a measured star in the hyperbolic plane, with a foot at each join or cusp.

\begin{corollary}
\label{cor:star-certificate}
Suppose the fits in \cref{prop:original-census} attain
$\theta=\kappa$. Put $\ell_i=\kappa/\alpha_i$, and join the zeros
of the intervals $[0,\ell_i]$ to form a star $T$, with
\[
 d_T((i,s),(k,t))=
 \begin{cases}|s-t|,&i=k,\\s+t,&i\ne k.\end{cases}
\]
Any prescribed $o(N)$ set of original indices can be included in an
$o(N)$ deletion after which there are assignments
$z_{j,N}=(i(j),t_{j,N})\in T$ satisfying
\begin{equation}\label{eq:star-distortion-coverage}
 \max_{j,k}\left|\frac{d_{\HH}(\mathrm{shape}_j,\mathrm{shape}_k)}{\sqrt N}
              -d_T(z_{j,N},z_{k,N})\right|\longrightarrow0,
 \qquad
 \sup_{z\in T}\min_j d_T(z,z_{j,N})\longrightarrow0.
\end{equation}
For every continuous $\varphi$ on $T$,
\begin{equation}\label{eq:star-measure}
 \frac1N\sum_{j\text{ retained}}\varphi(z_{j,N})
 \longrightarrow
 \sum_i\int_0^{\ell_i}\varphi(i,t)
                    \frac{2(\kappa-\alpha_i t)}{\pi^2}\,dt.
\end{equation}
Thus the retained shapes, with distances scaled by $N^{-1/2}$ and mass $1/N$ per
label, converge to the measured star in the Gromov--Hausdorff--Prokhorov sense. Every
retained shape lies within
$5\log N+O(1)$ of its assigned downward ray, and its arm's maximal
projected depth divided by $\sqrt N$ tends to $\ell_i$.
All conclusions, including coverage, survive any further $o(N)$
deletion. The geometric trim need not preserve the approximation.
\end{corollary}
\begin{proof}
The arm measure comes directly from the tail counts.
Let $p_j=-\log\rho_{i(j)}(j)\ge0$ be the exact foot depths.
At the sharp rate, \cref{prop:original-census} deletes $o(N)$
labels and gives the assigned depth distribution with tail
$Q_i(t)=(\kappa-\alpha_i t)_+^2/(\alpha_i\pi^2)$.
Its arm masses sum to one, with no atom at the root; differentiation
gives density $-Q_i'(t)=2(\kappa-\alpha_i t)/\pi^2$ on $[0,\ell_i]$.

To compare distances, first project each shape to its assigned ray.
Projection changes each pairwise distance by at most the sum of its
two transverse distances, hence by $O(\log N)$ uniformly. Feet on one
ray have distance $|p-q|$. On different rays the exact formula is
\[
 \cosh d_{\HH}(b_i+ie^{-p},b_k+ie^{-q})
 =\cosh(p-q)+\tfrac12(b_i-b_k)^2e^{p+q}.
\]
Since the finitely many site separations are positive, this implies
$d_{\HH}=p+q+O(1)$ uniformly for $p,q\ge0$.

We next restrict the assigned depths to the limiting arms.
For every arm the bin $(\ell_i,\infty]$ has zero limiting mass by
\cref{prop:original-census}. These bins and $D_N$ contain
$o(N)$ labels in total. Delete these labels and the prescribed $o(N)$ set.
Each remaining exact depth $t_{j,N}=p_j/\sqrt N$ lies in its limiting
arm. The distance calculation and the bound on distances to the rays give a distortion of
$O(\log N/\sqrt N)$. The arm-bin mass limits survive this additional
deletion. Approximating continuous functions by constants on finite arm
meshes gives \cref{eq:star-measure}.

Coverage follows from a finite cover of $T$ by positive-mass
neighborhoods: by \cref{eq:star-measure}, each contains a positive
fraction of the labels for all large $N$, even after a further $o(N)$
deletion. Taking such covers with arbitrarily small diameters also
gives convergence of the maximal depths to the tips.
Such deletions change bounded test averages by $o(1)$. Matching masses within corresponding mesh intervals
leaves unmatched mass tending to zero; refining the mesh gives measured
convergence together with distortion and coverage.
Coincident shapes carry their summed label masses.
\end{proof}


For $\eta=1/2$, define
\begin{equation}\label{eq:fan-target}
f_\star(x)=2\int_0^\eta\left\{
 e^{-x^2/u^2}+e^{-(x-\sqrt{1-u^2})^2/u^2}
 +e^{-(x+\sqrt{1-u^2})^2/u^2}\right\}\,du.
\end{equation}
The shapes $z_0(u)=iu$, $z_\pm(u)=\pm\sqrt{1-u^2}+iu$ lie on
three rays from $i$ to $0,1,-1$. The same width $u$ parametrizes all three rays;
it is not their arclength.
For the illustration, replace the integral by a positive quadrature formula with shared
widths $0<u_j\le1/2$ and weights $w_j>0$, $\sum_jw_j=1$.
Each node contributes three ordinary Gaussians, with centers
$0,\pm\sqrt{1-u_j^2}$, common width $u_j$, and common coefficient $w_j$.

\begin{figure}[tbp]
\centering\twopanelgraphic{\textwidth}{0bp}{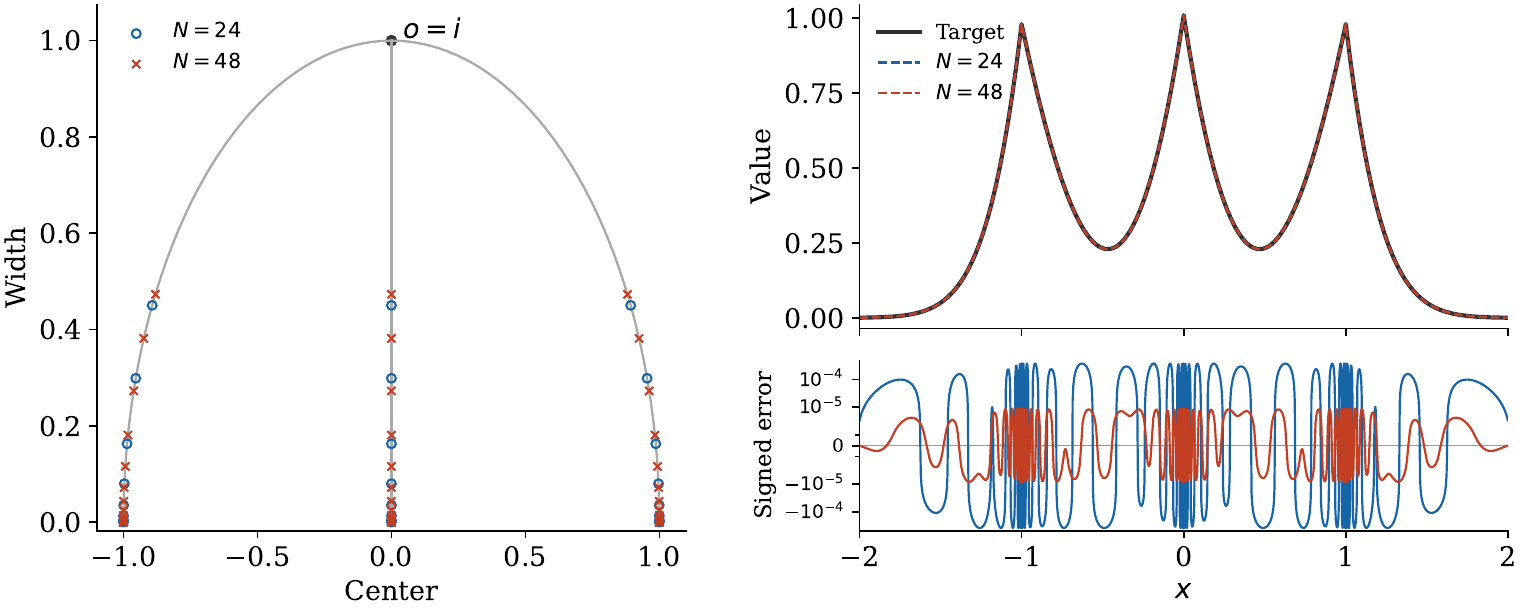}
\caption{Positive Gaussian fits on the three-ray fan. (a) Centers and
widths. (b) Target and $24$- and $48$-term fits above, their signed errors below, on a
symmetric logarithmic scale. Nodes and weights are optimized within the
shared-width family described in the text.}
\label{fig:fan-optimized}
\end{figure}

\cref{fig:fan-optimized} shows positive fits optimized within the
shared-width family, using $24$ and $48$ ordinary terms. Their observed
maximum absolute errors are $3.85\times10^{-4}$ and $9.09\times10^{-6}$,
respectively. 

%% file: sections/12_applications.tex
\section{Application: multivariate radial compression}\label{sec:applications}
Consider Gaussian approximation of a radial function on a ball in $\RR^d$; as before, we allow free centers, widths, and (signed) amplitudes. Our single-variable theory gives a lower bound on the approximation rate, by restricting the fit to a diameter. For the profiles below, a positive centered isotropic sum attains this bound on the whole ball, so allowing general precision matrices, centers, and signs does not improve the error. The Slater and Mat\'ern profiles furnish concrete examples \citep{Tronarp2018}.

Let $\cA_N$ consist of signed sums of at most $N$ atoms
$e^{-(x-z)^TQ(x-z)}$, where $z\in\RR^d$ and $Q=Q^T\succ0$.
Its subset $\cP_N$ consists of positive centered isotropic sums
$\sum_j c_j e^{-s_j\|x\|^2}$, $c_j,s_j>0$. For compact $K$, set
\[
 E_N^{\cD}(f;K)=\inf_{G\in\cD_N}\|f-G\|_K,
 \qquad N_\eps^{\cD}(f;K)=\min\{N\ge0:E_N^{\cD}(f;K)<\eps\}.
\]
Below $L=\log(1/\eps)$, and dimensions, domains, and target parameters are fixed as $\eps\to0$;
we use the same strict-error convention as in the introduction.

To compare the two classes of Gaussian sums, restrict the fit to a diameter. Suppose $H$ satisfies \cref{thm:weighted-positive-minimax} on $[0,R^2]$ with
$\omega=1$. The scalar minimizer gives the unique optimal function for $f(x)=H(\|x\|^2)$ on
$B_R^d$ in the full anisotropic class. In particular,
\[
 E_N^{\cA}(f;B_R^d)=E_N^{\cP}(f;B_R^d),\qquad N\ge1.
\]
\begin{proof}
Restrict a competitor to a diameter. Completing the square on $x=x_0+tu$, $u\ne0$,
shows that each term stays a single Gaussian:
\begin{equation}\label{eq:application-line}
 ce^{-(x_0+tu-z)^TQ(x_0+tu-z)}=ce^{-\rho}e^{-\lambda(t-b)^2},
 \qquad \lambda=u^TQu>0,
\end{equation}
where $r=x_0-z$, $b=-u^TQr/\lambda$, and
$\rho=r^TQr-(u^TQr)^2/\lambda\ge0$. Thus restriction preserves the
term count.

The positive centered isotropic sum restricts to the scalar minimizer on each
diameter. A competitor with no larger error must agree there by the free-center uniqueness in
\cref{sec:positive-tools}. Since the diameters cover the ball, this proves both optimality and
uniqueness as a function.
\end{proof}

The prototype is the Slater function $e^{-\kappa\|x\|}$.
It belongs to the following normalized family, defined by its positive integral
for $\nu,a>0$:
\begin{equation}\label{eq:application-matern}
 F_{\nu,a}(x)=\frac{a^\nu}{\Gamma(\nu)}
 \int_0^\infty s^{-\nu-1}e^{-a/s}e^{-s\|x\|^2}\,ds
 =\frac{2(\sqrt a\|x\|)^\nu}{\Gamma(\nu)}
 K_\nu(2\sqrt a\|x\|),
\end{equation}
with continuous value $F_{\nu,a}(0)=1$. Here $K_\nu$ is the modified
Bessel function; the integral identity is standard \citep[equation~10.32.10]{NIST2026}.
The Slater case is $\nu=1/2$, $a=\kappa^2/4$.

\begin{corollary}\label{cor:matern-compression}
Fix $d\ge1$ and $R,a,\nu>0$.
For $\cD=\cA$ and $\cD=\cP$,
\[
 N_\eps^{\cD}(F_{\nu,a};B_R^d)=\frac{L^2}{2\nu\pi^2}+o(L^2)
 \quad\text{or, equivalently,}\quad
 -\log E_N^{\cD}(F_{\nu,a};B_R^d)=\pi\sqrt{2\nu N}+o(\sqrt N).
\]
The positive Gaussian sums in the upper bound can also be chosen to have value exactly one at the origin. In particular, the Slater case has leading count $L^2/\pi^2$.
\end{corollary}
\begin{proof}
Put $u=\|x\|^2$. We split the source at $s=1$ so that only the unbounded part of
the rate interval contributes to the leading cost.
On $[0,1]$, positive Gaussian quadrature has interior nodes and preserves
mass. Uniform polynomial approximation of $e^{-su}$ for $0\le u\le R^2$
gives error below $e^{-L}/2$ with $O_{a,\nu,R}(L)$ nodes, as in the compact-prefix
argument of \cref{thm:source-graph-discretization}. On $[1,\infty)$ the density is bounded
by $Cs^{-\nu-1}$, so \cref{thm:positive-power-law-approximation} at accuracy $L+\log2$ gives
a positive mass-preserving rule with
$L^2/(2\nu\pi^2)+O_{a,\nu,R}(L\log(L+2))$ nodes.
All nodes are positive, and the combined weights sum to one.

For the lower bound, exact radial minimax reduces both dictionaries to
approximation of the scalar profile in \cref{eq:application-matern} on $[0,R^2]$.
Its positive density dominates $cs^{-\nu-1}$ on $s\ge1$.
\cref{thm:observed-scalar-obstruction}, with $r=-\nu$, $\sigma=0$, and $s_-=1$ as in the full scalar model, gives the matching count $L^2/(2\nu\pi^2)-O(L\log L)$.
\end{proof}
These sums are positive definite stationary covariance kernels $G(x-y)$
in every dimension, with uniform error on lags in $B_R^d$.

A line restriction also gives a sharp count for intersecting creases. For distinct hyperplanes $u_i^\perp$, $u_i\ne0$, nonzero $a_i$, and
$\kappa_i>0$, on a compact $K$ containing a ball about zero,
\[
 f(x)=\sum_{i=1}^m a_i e^{-\kappa_i|u_i\cdot x|}
 \quad\Longrightarrow\quad
 N_\eps^{\cA}(f;K)=\frac{mL^2}{\pi^2}+o(L^2).
\]
For the lower bound, choose a transverse line with a small generic offset. It
meets all $m$ hyperplanes at distinct points inside the ball, giving $m$ ordinary corners in
the one-dimensional restriction.
For the upper bound, apply the positive quadrature formulas for the Slater profiles to each profile.
Multiplying their sum by $e^{-\delta_L\|x\|^2}$, with $\delta_L>0$
sufficiently small, makes every rank-one precision strictly positive
definite within any prescribed positive error tolerance, without changing the count.


%% file: sections/13_cauchy.tex
\section{Application: rational approximation}\label{sec:rational-census}
We next consider the corresponding question for rational approximation, for which substantially more has already been discovered. For real rational functions of type $(n,n)$, the classical best uniform
error for $|x|$ on $[-1,1]$ is $8e^{-\pi\sqrt n}(1+o(1))$
\citep{Vyacheslavov1974,Stahl1993}. \citet{Stahl1994} determined precise pole
asymptotics for exact minimizers, and
\citet[Theorems~2.4--2.5]{Herremans2023} describe the largest minimax poles
for $\sqrt x$ and the $O(\sqrt n)$ population beyond unit modulus.
\citet{Xiang2026a} obtain sharp root-exponential rates for power
singularities using prescribed tapered poles. In a different setting,
\citet{Baratchart2024} and \citet[Theorem~1.1]{XueZhang2026} show
that optimal geometric rates determine pole distributions without exact
minimization.
\citet[Theorem~1]{Vyacheslavov1980} obtained the upper bound with this leading constant for piecewise analytic targets and showed that it is sharp for particular targets. 

Here, we prove the matching lower bound for piecewise analytic targets, and obtain the limiting radial pole distribution for any sequence attaining the rate.

\begin{theorem}[Rational approximation of piecewise analytic targets]\label{thm:rational-radial-census}
Let $f$ be continuous and piecewise analytic on a compact interval $I$, with
nonanalytic joins $b_i$ of orders $m_i$ as in
\cref{thm:piecewise-analytic-sharp-count}. Write $e_n(f;I)$ for the best
uniform error over real type-$(n,n)$ rational functions with no poles
in $I$. Then
\[
 -\log e_n(f;I)=\kappa\sqrt n+o(\sqrt n),\qquad
 \kappa=\pi\Bigl(\sum_i m_i^{-1}\Bigr)^{-1/2}.
\]
For any sequence $r_n$ attaining this leading exponent, assign each
pole of the reduced $r_n$ to the nearest join, breaking ties
arbitrarily. The pole measures at each join then converge:
\[
 \frac1n\sum_{p\ \text{assigned to }b_i}
       \delta_{-\log|p-b_i|/\sqrt n}
 \quad\Longrightarrow\quad
 \frac{2(\kappa-m_i u)}{\pi^2}\mathbf1_{[0,\kappa/m_i]}(u)\,du .
\]
Poles are counted with multiplicity, and the reduced denominator has
degree $n-o(n)$.
\end{theorem}

For $|x|$, for instance, there is one join of order $1$, so the sharp exponent is
$\pi\sqrt n$ and the limiting density is $2(\pi-u)/\pi^2$ on $[0,\pi]$.

The proof uses two lemmas: one isolates the poles in a radial window, and the
other gives the degree required to fit that window.

\begin{lemma}\label{lem:rational-isolation}
Fix $0<t<s$, $0<2\eta<s-t$, and $K>0$.  Suppose $F_n$ has type at most
$(n,n)$ and no poles on $[-1,1]$.  There are radii
\[
 r_o\in[e^{-t\sqrt n},2e^{-t\sqrt n}],\qquad
 r_i\in[e^{-s\sqrt n},2e^{-s\sqrt n}]
\]
and a rational function $T_n$ such that, on
\[
 e^{-(s-\eta)\sqrt n}\le |x|\le e^{-(t+\eta)\sqrt n},
\]
\[
 |F_n(x)-T_n(x)|\le e^{-K\sqrt n}\|F_n\|_{[-1,1]}.
\]
If $k_n$ counts the actual poles of $F_n$ in $r_i<|z|<r_o$, then $T_n$
has type at most $(k_n+o(n),k_n+o(n))$.  The $o(n)$ depends only on
$t,s,\eta,K$, not on the coefficients or pole configuration.
\end{lemma}

\begin{proof}
We first choose a circle on which the rational function is controlled by its
real interval norm. Write $F=P/Q$ in reduced form and let $[-R,R]\subset[-1,1]$.
For $r\in[R,2R]$ consider
\[
 S(r)=\sum_p\log\!\left(1+\frac{3R}{|r-|p||}\right),
\]
where the poles are counted with multiplicity. After scaling by $R$, each
summand has bounded average, uniformly in $p$, since the logarithmic
singularity is integrable. Thus a pole-free radius has $S(r)\le Cn$.
On $|z|=r$, interpolate $P$ at $n+1$ equally spaced nodes
$x_j\in[-R,R]$. For each denominator factor,
$|x_j-p|/|z-p|\le1+3R/|r-|p||$, so
$|Q(x_j)/Q(z)|\le e^{S(r)}$. The Lagrange basis satisfies
$\sum_j|\ell_j(z)|\le (3n)^n/n!\le(3e)^n$. Consequently
$|F(z)|\le e^{Cn}\|F\|_{[-1,1]}$ on the chosen circle.

Choose such a circle at each end of the window and set
$M=e^{Cn}\|F_n\|_{[-1,1]}$.
Keep the principal parts at the poles between the circles and call their sum $H$.
Write the rest as $A+J$, where $A$ contains the polynomial part and the outer principal parts,
and $J$ contains the inner principal parts.  Cauchy's formula gives
\[
 A(z)=\frac1{2\pi i}\int_{|w|=r_o}\frac{F_n(w)}{w-z}\,dw,
 \qquad
 J(z)=-\frac1{2\pi i}\int_{|w|=r_i}\frac{F_n(w)}{w-z}\,dw.
\]
The first identity holds inside the outer circle, the second outside the
inner circle. Their Taylor and Laurent coefficients are bounded by
$Mr_o^{-j}$ and $Mr_i^j$. In the buffered annulus, both geometric-series
ratios are at most $2e^{-\eta\sqrt n}$. Truncating after
$m=O_{\eta,K}(\sqrt n)$ terms therefore leaves error at most
$e^{-K\sqrt n}\|F_n\|_{[-1,1]}$.
Take $T_n=H+A_m+J_m$.  A common denominator for $H$ and $J_m$ has degree
at most $k_n+m$; including $A_m$ raises the numerator degree to at most
$k_n+2m$.  Both are $k_n+o(n)$.
\end{proof}

\begin{lemma}\label{lem:rational-charge}
Suppose $f$ has two analytic branches across a join at zero, with first
unmatched derivative of order $m$. If $v_n$ has type at most $(d_n,d_n)$ and
approximates $f$ on $e^{-b\sqrt n}\le |x|\le e^{-a\sqrt n}$ with error at
most $\varepsilon_n=e^{-\theta\sqrt n+o(\sqrt n)}$, where $0<a<b$ and
$\theta>0$, then
\[
 \liminf_{n\to\infty}\frac{d_n}{n}
 \ge \frac{2}{\pi^2}\int_a^b(\theta-mu)_+\,du .
\]
\end{lemma}

\begin{proof}
The bound is zero if $\theta\le ma$. Otherwise, take fixed Taylor
polynomials $A_+$ and $A_-$ of the two branches, of degree $k\ge m$ with
$(k+1)a>\theta$. The Taylor errors are $o(\varepsilon_n)$ throughout the
annulus. The gap between the two polynomials satisfies
$|A_+(x)-A_-(x)|\asymp |x|^m$ there.

Compare the relative errors on the two sides using
\[
 R(x)=\frac{v_n(x)-A_+(x)}{v_n(x)-A_-(x)},\qquad
 S(x)=\frac{R(x)}{R(-x)}.
\]
For positive $x$ with $x^m$ larger than a fixed multiple of $\varepsilon_n$,
the error bounds give $|R(x)|\le C\varepsilon_n/x^m$ and
$|R(-x)|\ge c x^m/\varepsilon_n$. Thus
$-\log|S(x)|\ge 2\log(x^m/\varepsilon_n)-C$.

Write $v_n=P/Q$. Factoring $P-A_+Q$ and $P-A_-Q$ writes $S$ as a product
of at most $2(d_n+k)$ factors $(x-z)/(x+z)$, up to a constant of modulus
one. Reciprocal factors use $-z$ in place of $z$. Neither polynomial
vanishes identically, since at depths strictly below $\theta/m$ both
branches must be resolved. Each factor contributes at most
$k_0(\log x-\log|z|)$ to $-\log|S(x)|$, where $k_0$ denotes the kernel
in \cref{eq:log-kernel} and has integral $\pi^2/2$; a root at zero
contributes nothing. Integrate in $d\log x$ over any closed depth interval
inside $(a,b)\cap(0,\theta/m)$, using $x=e^{-u\sqrt n}$. After dividing
by $n$, the upper bound is $\pi^2(d_n+k)/n$, and the lower bound tends
to the integral of $2(\theta-mu)$ over that interval. Exhausting the
depth interval proves the claim.
\end{proof}

\begin{proof}[Lower bound and pole census in \cref{thm:rational-radial-census}]
Suppose $\|r_n-f\|_I\le e^{-\theta\sqrt n+o(\sqrt n)}$, with $\theta>0$.
Translate the join $b_i$ to zero and restrict to a fixed symmetric subinterval of $I$ about it. Apply the pole-isolation estimate in \cref{lem:rational-isolation} on this interval. Rescaling that interval
adds only $O(n^{-1/2})$ to the depths. The norms of $r_n$ are bounded, so
taking $K>\theta$ preserves the error exponent on the smaller annulus.

For any fixed open depth interval $(a,b)$ with $0<a<b$, choose the
isolation radii at depths strictly inside $(a,b)$. For large $n$ the
resulting annulus contains only poles assigned to $b_i$, and the isolated
rational function has degree at most their count plus $o(n)$.
Apply \cref{lem:rational-charge} to the smaller test annulus, then
let its endpoints approach $a,b$. The lower limit of the pole mass in
$(a,b)$ at site $i$ is at least
$2\pi^{-2}\int_a^b(\theta-m_i u)_+\,du$.

The total pole mass over all sites is at most one. Taking the depth intervals to cover $(0,\infty)$ at each join gives
$\sum_i \theta^2/(m_i\pi^2)\le1$, or $\theta\le\kappa$.
At equality the interval lower bounds exhaust mass one. Applying them on
complementary intervals gives the matching upper bounds; no positive mass
can escape the limiting arms. This proves the stated weak convergence and
the reduced-denominator count.
\end{proof}

\begin{proof}[Upper bound in \cref{thm:rational-radial-census}]
Affinely rescale $I$ to $[0,1]$ and apply
\citet[Theorem~1, $p=\infty$]{Vyacheslavov1980}. His knot orders $\nu_i$
are our $m_i$, so his $H/k$ is $(\sum_i m_i^{-1})^{-1}$. The construction
in his proof uses real branch polynomials and real rational approximants to
truncated powers with no poles on the interval. Thus for our real $f$
it gives real approximants of type at most $(n,n)$ and
$e_n(f;I)\le C_f e^{-\kappa\sqrt n}$, as required.
\end{proof}

The sharp Cauchy rate follows from the classical best type-$(k,k)$
approximant $r_k$ to $\sqrt u$ on $[0,1]$. Its $k$ poles are simple and
negative \citep[Lemma~2.1(a,b)]{Saff1995}:
\[
 r_k(u)=C_k+\sum_{j=1}^k\frac{A_{k,j}}{u+c_{k,j}^2},
 \qquad c_{k,j}>0.
\]
The sharp rational rate \citep{Stahl1993} and the substitution $u=x^2$
give error $\exp\{-\pi\sqrt{2k}+o(\sqrt k)\}$ for $r_k(x^2)$.
Its constant term is a uniform limit on $[-1,1]$ of the one broad atom
$C_k/(1+\epsilon x^2)$. Taking $k=N-1$ and $\epsilon>0$ sufficiently
small gives $N$ centered Cauchy atoms at the sharp rate.
Rational degree at most $2N$ gives the matching lower rate.

\begin{corollary}\label{cor:cauchy-radial-census}
Let
\[
 g_N(x)=\sum_{j=1}^N\frac{a_{N,j}}{(x-b_{N,j})^2+c_{N,j}^2},
 \qquad a_{N,j},b_{N,j}\in\RR,\quad c_{N,j}>0,
\]
satisfy $\|g_N-|x|\|_{[-1,1]}\le e^{-\pi\sqrt{2N}+o(\sqrt N)}$.
Then the empirical measure of its original atom depths satisfies
\[
 \frac1N\sum_{j=1}^N
 \delta_{-\log\sqrt{b_{N,j}^2+c_{N,j}^2}/\sqrt N}
 \quad\Longrightarrow\quad
 \frac{\pi\sqrt2-u}{\pi^2}\mathbf1_{[0,\pi\sqrt2]}(u)\,du.
\]
\end{corollary}
\begin{proof}
The rational degree is at most $2N$. Apply
\cref{thm:rational-radial-census} to $|x|$ with $n=2N$.
Each atom has poles $b\pm ic$ of common modulus $\sqrt{b^2+c^2}$;
the change from
$\sqrt{2N}$ to $\sqrt N$ gives the displayed density.
The reduced denominator has degree $2N-o(N)$. Thus only $o(N)$ of the original
pole incidences are lost in reduction, and each atom contributes two incidences at its own
depth. Repetition or cancellation therefore does not change the limiting measure.
\end{proof}

Recent progress in rational approximation enables highly practical approximation algorithms, so we can see these results numerically. We compare barycentric Remez \citep{Filip2018RationalMinimax} and AAA
\citep{Nakatsukasa2018AAA} on $|x|$ on $[-1,1]$ and the three-join
example from the introduction,
\[
 f(x)=|x+1|+(x)_+^2+(x-1)_+^3,\qquad -2\le x\le2.
\]
For $|x|$ we fit $\sqrt u$ on $[0,1]$ and substitute $u=x^2$.
For the three-join target we fit directly, without prescribing how
many poles go to any join. We initialize the Remez exchange with
AAA--Lawson on the three-join target; the AAA curve itself uses no
Lawson iterations. For AAA we compare fixed sampling grids and
report the smallest observed error among fits with the prescribed
degree and no interval poles. We check for cancellations and
interval poles using exact polynomial arithmetic on the stored
coefficients. Errors are estimated on a separate, denser set of
points that resolves the neighborhoods of the joins; for Remez we
also check alternation.

\begin{figure}[tbp]
\centering
\includegraphics[width=\linewidth]{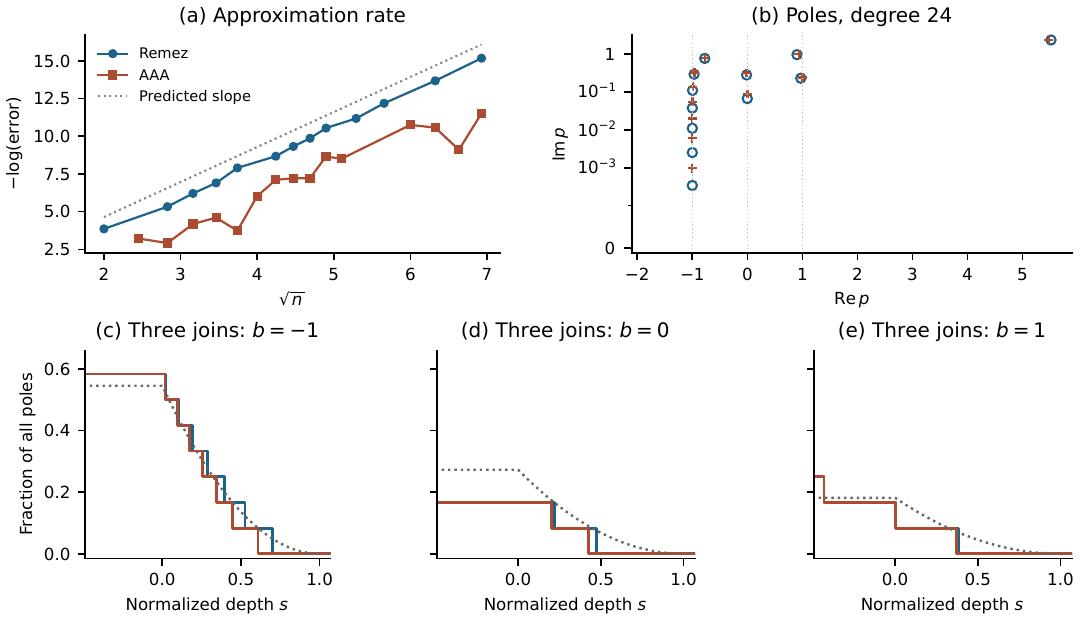}
\caption{Rational approximation of the three-join example.
(a) Observed uniform errors, with the predicted leading slope in gray.
(b) Upper-half-plane poles at degree $24$, with logarithmic vertical
spacing above $10^{-4}$; the dotted vertical lines mark the joins.
(c)--(e) Fractions of all poles at each join deeper than $s$, counting
both conjugates. The dotted curves are the predictions of
\cref{thm:rational-radial-census}. }
\label{fig:rational-remez-aaa}
\end{figure}

For $|x|$, at degree $24$ the observed errors are
$1.30\times10^{-6}$ for Remez and $7.41\times10^{-6}$ for AAA.
The predicted leading slopes for the single and three joins are
$\pi$ and $\pi\sqrt{6/11}$, respectively.
\Cref{fig:rational-remez-aaa} shows our fits to the three-join target. To compare the pole distributions, we assign each reduced pole to its nearest join and use normalized
depth $s=-m_i\log|p-b_i|/(\kappa\sqrt n)$. The prediction for the
pole fraction assigned to join $i$ and deeper than $s$
is $w_i(1-s)^2$ for $0\le s\le1$, where the three predicted masses
are $(w_1,w_2,w_3)=(6,3,2)/11$. At degree $24$, both three-join
fits place $14,4,6$ poles at the three joins, respectively, versus
the predicted counts of about $13.1,6.5,4.4$. 

%% file: sections/14_outlook.tex
\section{Application: Gaussian approximation of algebraic tails}\label{sec:outlook}
So far, our treatment of Gaussian approximation has focused on finite singularities, which require careful placement of increasingly narrow Gaussians. On an unbounded domain, we encounter the opposite problem as well: to resolve an algebraic tail, some widths must grow as the error tolerance decreases. Consider the following example:
\[
(1+x^2)^{-\beta/2}
=\frac1{\Gamma(\beta/2)}\int_0^\infty
s^{\beta/2-1}e^{-s}e^{-sx^2}\,ds,\qquad\beta>0.
\]
The half-line exponential law gives both the sharp count for this model
and a distribution of widths for any centered fit attaining it.

\begin{theorem}
\label{thm:centered-algebraic-tail}
For $F_\beta(x)=(1+x^2)^{-\beta/2}$ on $\RR$, $\beta>0$, the least number
of signed centered Gaussians needed at uniform error $e^{-L}$ is
\[
 \frac{L^2}{\beta\pi^2}+O_\beta(L\log(L+2)).
\]
The upper bound uses positive coefficients. For any sequence of centered
fits attaining the leading count, let $y_j$ be the widths and put
$r_j=L^{-1}\log y_j$. Then
\[
 \frac1{L^2}\sum_j\delta_{r_j}
 \ \Longrightarrow\ 
 \frac{2(1-\beta r)}{\pi^2}\mathbf 1_{[0,1/\beta]}(r)\,dr .
\]
\end{theorem}

\begin{proof}
The substitution $t=1+x^2$ turns the error on $\RR$ into the error for
$t^{-\beta/2}$ on $[1,\infty)$; a term $c_je^{-s_jx^2}$ becomes
$c_je^{s_j}e^{-s_jt}$. The count follows from
\cref{thm:halfline-exponential}.

For the width law, apply \cref{eq:dual-jensen} to the power source for
$t^{-\beta/2}$ with $\sigma=0$. At log-scale $v=-\log a\ge0$, its right
side is $(L-\beta v/2-O(\log L))_+$. On a fixed interval
$[r_0,r_1]\subset(0,1/\beta)$, integrate over
$2L(r_0+\eta)\le v\le 2L(r_1-\eta)$ for a fixed small $\eta>0$.
A fitted rate with $r_j\notin[r_0,r_1]$ is separated from this integration
range by at least $2L\eta$ in log-rate. Its contribution is exponentially
small by the decay of the kernel in \cref{eq:log-kernel}. Each rate in
the interval contributes at most $\pi^2$. Dividing by $L^2$ and letting
$\eta\to0$ gives the limiting density integral as a lower bound
for the count on $[r_0,r_1]$. These interval bounds exhaust the total
mass $1/(\beta\pi^2)$, which gives weak convergence.
\end{proof}

Notably, moving the centers does not improve the approximation:
\begin{corollary}
\label{cor:free-center-algebraic-tail}
For $F_\beta$ on $\RR$, the best uniform errors with at most $N$ centered
Gaussians and with at most $N$ free-center Gaussians are equal.
In either class the best error is
$\exp[-\pi\sqrt{\beta N}+O_\beta(\log(N+2))]$.
\end{corollary}

\begin{proof}
If a free-center fit has error $E$ on $\RR$, the free-center minimax
result of \cref{sec:positive-tools} gives a positive centered fit with
error at most $E$ on each $[-R,R]$. The coefficients sum to the value
at zero and are uniformly bounded by $1+E$. Pad to $N$ terms and
send $R$ to infinity along a subsequence on which all coefficients
and rates converge, allowing rates $0$ and $\infty$. Discard terms
whose rates tend to infinity. The limit then has error at most $E$
off zero, and at zero by continuity. A remaining zero rate can be
replaced by a small positive rate: this decreases the positive sum,
and $F_\beta$ itself is small at infinity, while the change is
arbitrarily small on any fixed compact interval. Thus the centered
infimum is at most $E$. The reverse inequality is immediate.
\end{proof}

For example, the leading error exponents for $(1+x^2)^{-1/2}$ and $(1+x^2)^{-1}$ are
$\pi\sqrt N$ and $\pi\sqrt{2N}$, respectively. For either example, the
nodes $v_j$ and phase $\Phi$ from the upper bound in
\cref{thm:halfline-exponential}, with exponent $\beta/2$, give the
positive Gaussian fit
\[
 \sum_j \frac{e^{-(\beta/2)v_j-e^{-v_j}}}
               {\Gamma(\beta/2)\Phi'(v_j)}
             \exp(-e^{-v_j}x^2).
\]
The node $v_j$ gives width $e^{v_j/2}$.

\begin{figure}[!t]
\centering\includegraphics[width=.83\textwidth]{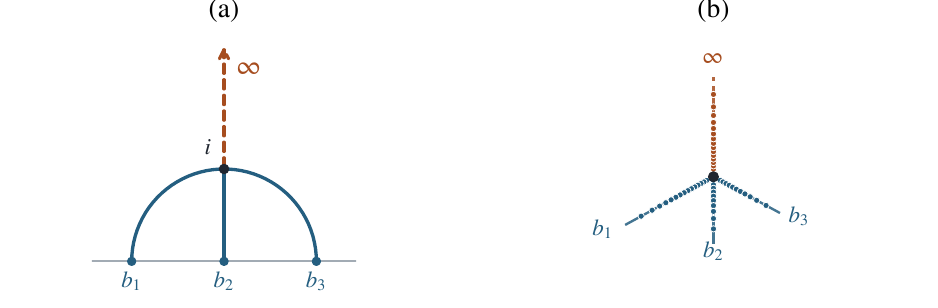}
\caption{Limiting geometry for three finite cusps and a common algebraic
tail. The upward arm represents increasing widths, with a triangular measure analogous to the finite arms.}
\label{fig:upward-outlook}
\end{figure}

We next allow the centers to move and include finitely many cusps. We find that narrow term counts near each cusp can be separated from broad term counts for an algebraic tail, but that the left and right tails share a single budget. This yields one additional arm of the measured star, now in the direction of increasing widths, as shown in \cref{fig:upward-outlook}.

\begin{theorem}[The measured star with an algebraic tail]
\label{thm:upward-star}
Let $f$ be real and continuous on $\RR$, analytic away from finitely many canonical cusps $b_i$ of active orders $\alpha_i>0$ as in \cref{def:canonical-target-class}. Suppose that for large $|x|$, $f(x)=|x|^{-\beta}a(1/|x|)$, with $\beta>0$ and the same analytic $a$ at both ends, where $a(0)\ne0$. Set $S_{\rm ext}=\sum_i\alpha_i^{-1}+\beta^{-1}$ and $\kappa_{\rm ext}=\pi/\sqrt{S_{\rm ext}}$. Then $-\log E_N(f;\RR)=\kappa_{\rm ext}\sqrt N+o(\sqrt N)$. For any sequence of fits attaining this rate, the shapes, after deleting $o(N)$ terms, converge to a measured star as in \cref{cor:star-certificate}. There is one arm for each finite site and one for infinity. An arm of order $q$ (respectively $\alpha_i$ or $\beta$) has length $\kappa_{\rm ext}/q$ and density $2(\kappa_{\rm ext}-qt)\,dt/\pi^2$. The infinity arm is represented by the upward ray, with increasing Gaussian width.
\end{theorem}

\begin{lemma}\label{lem:positive-tail-source}
Suppose $f(x)=|x|^{-\beta}a(1/|x|)$ for large $|x|$, with the same
analytic $a$ at both ends, $\beta>0$, and $a(0)>0$. There is a
positive Laplace integral
\[
 H(u)=\int_0^{s_0}e^{-su}s^{\beta/2-1}h(\sqrt s)\,ds
\]
with $h$ entire and positive on $[0,\sqrt{s_0}]$, such that
$f(x)-H(x^2)=O(e^{-c|x|^2})$ in fixed sectors about both real ends.
\end{lemma}
\begin{proof}
Write $a(z)=\sum_{k\ge0}a_k z^k$ and set
\[
 h(z)=\sum_{k\ge0}\frac{a_k z^k}{\Gamma((\beta+k)/2)}.
\]
Here $h$ is entire, and we take $s_0>0$ small enough that $h>0$ on $[0,\sqrt{s_0}]$. For $|x|$ sufficiently large, extending the integral for $H(x^2)$ to infinity gives $f(x)$ exactly. Indeed, integration term by term gives the series for the tail, and the same series with absolute coefficients converges there. In particular, for some $U_0>0$, $\int_0^\infty e^{-U_0s}s^{\beta/2-1}|h(\sqrt s)|\,ds<\infty$. Thus $f(x)-H(x^2)=O(e^{-c|x|^2})$ in fixed sectors about both real ends, since the omitted integral is bounded by a constant times $e^{-s_0(\op{Re}(x^2)-U_0)}$. The integral gives the continuation in these sectors.
\end{proof}

\begin{lemma}\label{lem:algebraic-tail-lower-count}
Suppose $f$ has the tail in \cref{lem:positive-tail-source}, and that
signed lists of at most $N$ Gaussians approximate $f$ on $\RR$ with
error at most $e^{-\theta\sqrt N+o(\sqrt N)}$, $\theta>0$.
For $0\le a<b\le\infty$, the lower limiting fraction of original terms
with width $y_j\ge (N+1)^6$, center $|c_j|\le 8(N+1)^4y_j$, and
\[
 a<\frac{\log\sqrt{c_j^2+y_j^2}}{\sqrt N}\le b
\]
is at least $\cC_\beta(\theta;a,b)$.
\end{lemma}
\begin{proof}
Let $H$ be the positive source from \cref{lem:positive-tail-source} and put $\gamma=\beta/2$. For this comparison only, extend the density of $H$ past $s_0$ by $h(0)s^{\gamma-1}$ and call the transform $\widehat H$. This changes the values on $|x|\ge e^{t \sqrt N}$ by $o(e^{-K \sqrt N})$ for any fixed $t,K>0$. Consider the annulus $e^{t \sqrt N}\le |x|\le e^{s \sqrt N}$, $0<t<s$, and fix $\beta t<\vartheta<\theta$. On $[A,B]=[e^{2t\sqrt N},e^{2s\sqrt N}]$, use the positive minimax reference with rates in $(0,\infty)$, as allowed by \cref{thm:weighted-positive-minimax}. To bound the error of this reference from below, apply \cref{thm:observed-scalar-obstruction} with
\begin{align*}
 r=\gamma,\quad \sigma=s_-=0,\quad \ell=A,\quad b=B/8,\qquad
 L=(\vartheta-\beta t)\sqrt N,\quad U=2(s-t)\sqrt N-\log 8 .
\end{align*}
Consequently $A_\gamma(L,U)=N\cC_\beta(\vartheta;t,s)+O(\sqrt N)$. The lower-bound remainder is $O(\sqrt N\log N)=o(N)$. For the endpoint estimates use $\widehat H(u)\asymp u^{-\gamma}$, with the same relative ellipses at every $N$. Thus for $0<\rho<\cC_\beta(\vartheta;t,s)$ the positive minimax reference of size $m=\lfloor\rho N\rfloor$ has error $E>e^{-\vartheta\sqrt N}$ eventually. The endpoint and derivative estimates from the proof of \cref{lem:physical-reference} give $2m-O(\sqrt N)$ alternating intervals of height at least $E/2$ and physical length at least $c|x|/N$.

To apply \cref{prop:canonical-localization}, we rescale the interval on which we test the fit. Put $n=N+1$, write $c_j,y_j$ for the original centers and widths, and count terms with
\begin{align*}
 y_j\ge n^6,\qquad |c_j|/y_j\le8n^4,\qquad
 d_j=\frac{\log\sqrt{c_j^2+y_j^2}}{\sqrt N}\in(a,b],
 \qquad 0<a<t<s<b.
\end{align*}
Choose $a<a_0<t<s<b_0<b<D$. In the coordinate $z=e^{-D\sqrt N}x$ the projection depth divided by $\sqrt N$ is $D-d_j$, and the transverse distance is unchanged. Apply the proposition to the dilated fit on $[-1,1]$ at the single site zero, with bin $(D-b_0,D-a_0]$, test depths $D-s,D-t$, a cap larger than $D$, and $K>\theta$. On undoing the dilation the bin becomes $[a_0,b_0)$, strictly inside $(a,b]$. In particular each selected term belongs to the displayed group, since $y_j\ge e^{a_0\sqrt N}/\sqrt{1+64n^8}$. The relative lengths of the reference intervals are unchanged, and the dilated fits are uniformly bounded. Returning to $x$, we have a fit at the paired samples using these selected terms and $o(N)$ auxiliary terms. Its even part $W^e$ differs from $\widehat H(x^2)$ by $o(e^{-\vartheta\sqrt N})$ there. Thus $Q(x^2)-W^e$ has the opposite sign to the reference error $\widehat H(x^2)-Q(x^2)$ at the paired samples. Whichever sign begins the alternation, it gives at least $m-O(\sqrt N)$ negative blocks. By \cref{prop:gaussian-comparisons} the selected original terms number at least $\rho N-o(N)$. For $\theta>\beta a$, choose $t$ close enough to $a$ that $\beta t<\theta$. Let $\rho$ increase to the reference bound, then let $\vartheta\uparrow\theta$, $t\to a$, and $s\uparrow b$. This gives the lower fraction $\cC_\beta(\theta;a,b)$. If $\theta\le\beta a$ this bound is automatic. The same bound for $a=0$ or $b=\infty$ follows by exhaustion, since the eligible original terms are fixed independently of the test annulus.
\end{proof}

\begin{lemma}\label{lem:algebraic-tail-upper-count}
Under the hypotheses of \cref{thm:upward-star}, the number of
Gaussians needed for error $\eps$ on $\RR$ is at most
\[
 \left(\frac{S_{\rm ext}}{\pi^2}+o(1)\right)\log^2(1/\eps)
 \quad\text{as }\eps\to0.
\]
\end{lemma}
\begin{proof}
Change the sign of $f$ if needed so that $a(0)>0$, and take $H$ from \cref{lem:positive-tail-source}. Put $L=\log(1/\eps)$ and $\gamma=\beta/2$. Substituting $q=1/s$ gives
\begin{align*}
 H(x^2)=\int_{1/s_0}^\infty
         e^{-x^2/q} h(q^{-1/2}) q^{-\gamma-1}\,dq.
\end{align*}
Use the proof of \cref{thm:source-graph-discretization} with this kernel. On $\op{Re}q>0$ we have $|e^{-x^2/q}|\le1$ for all real $x$, so the same bounds on the strip and on the fixed initial interval give error $e^{-L}$ on $\RR$ with $L^2/(\beta\pi^2)+O_f(L^{3/2})$ centered Gaussians.

Now match the finite sites through a fixed order $M$ as in \cref{lem:finite-singular-jet-matching}. The quadrature estimates for these graphs are also uniform on $\RR$. Indeed, the strip bound \cref{eq:direct-log-strip} is uniform in real $x$, and the same completion of the square applies on a sufficiently small complex neighborhood of the compact prefix. The graphs themselves decay as $O_{f,M}(e^{-c_M|x|^2})$ in narrower sectors at infinity, since their rates are bounded below and the shifts in units of width are bounded. After subtracting the graphs and $H(x^2)$, the remainder $g$ thus is a locally analytic function plus a remainder of order $M$ at each finite site and decays exponentially in $|x|^2$ in those sectors.

For completeness, we explain how to use the compact remainder construction on the whole line. Choose a fixed $R$ so large that all the site neighborhoods lie in $(-R/4,R/4)$ and the exterior sector estimates apply beyond $R/8$. Use the proof of \cref{lem:windows-and-high-order-remainders} on $[-4R,4R]$. Before replacing the windowed polynomials by Gaussian sums, this construction gives a polynomial $Q_L$ of degree $O_{f,M}(L)$ and the corrections at the sites in \cref{app:upper-details}. The latter sum is $o(e^{-L})$ on $|x|\ge R/2$, including outside the interval, by the same outer window estimate, taking the site radii small enough that $|x-b_i|/h_i\ge4$ there.

At the origin use the windows $T_h,W_h$ of \cref{eq:gamma-window} with a separate order $p'=\lceil A_{f,M}L\rceil$. Replace $Q_L$ by $T_R Q_L$. On $|x|\le R/2$, $T_R=1+O(e^{-3L})$, and on $R/2\le |x|\le4R$ the polynomial already agrees with $g$ to $o(e^{-L})$. On $|x|\ge4R$,
\begin{align*}
 |Q_L(x)|\le \exp\{C_{f,M}L(1+\log(|x|/R))\},
\end{align*}
by polynomial growth from $[-4R,4R]$, where $Q_L$ is bounded. Since $I(t)\ge t/4$ for $t\ge4$, choosing $A_{f,M}$ sufficiently large gives $|T_R Q_L|+|T_R g|=O(e^{-3L})$ there. Writing $C_L$ for the site corrections, on $[-4R,4R]$ the error is $T_R(Q_L+C_L-g)+(1-T_R)C_L$. The first term is small by the compact construction. The second is small because $C_L$ is uniformly bounded there, $1-T_R$ is exponentially small on $|x|\le R/2$, and $C_L=o(e^{-L})$ elsewhere. The exterior estimates control the same approximation outside this interval. Thus tapering $Q_L$ costs only $O_{f,M}(L)$ terms by \cref{lem:polynomial-gaussian-realization}.

Finally, using the same order $p'$ at every exterior scale, telescope $1-T_R$ into the windows $W_{2^jR}$, $0\le j<J$, and $1-T_{2^JR}$, choosing $2^JR$ between $B_{f,M}\sqrt L$ and $2B_{f,M}\sqrt L$. Each window times $g$ costs $O_{f,M}(L)$ terms at error $e^{-2L}$ by part (1) of \cref{lem:windows-and-high-order-remainders}. The rescaled ellipses lie in the exterior sectors, and the proof outside the annulus uses only boundedness on the real line and the window tails. For the last term use $1-T_{2^JR}=O(e^{-3L})$ inside half its radius and the decay of $g$ outside, choosing $c_MB_{f,M}^2/4>3$ for the decay constant of $g$. The exterior cost is therefore $O_{f,M}(L\log L)$. Only the original site windows contribute to the coefficient of $L^2/M$, which is independent of $M$.

Using a slightly tighter tolerance in each construction, the total count is at most $(S_{\rm ext}/\pi^2+C/M)L^2+o_{f,M}(L^2)$. Let $L$ tend to infinity and then let $M$ tend to infinity.
\end{proof}

\begin{proof}[Proof of \cref{thm:upward-star}]
Change the sign of $f$ if necessary so that $a(0)>0$.
The upper error bound follows from \cref{lem:algebraic-tail-upper-count}.
For any attained coefficient $\theta>0$, \cref{lem:algebraic-tail-lower-count}
gives the broad-term count. If there are any finite sites, at each we already have \cref{eq:original-bin-demand} by restriction to a fixed compact interval containing the sites in its interior. Those terms have widths at most $(N+1)^{-6}$, so the two counts are disjoint. Exhausting the positive depths and adding gives $\theta^2 S_{\rm ext}/\pi^2\le1$, which is the matching error bound. At equality the complementary bin argument in \cref{prop:original-census} applies also to the upward arm. Thus $o(N)$ deletions suffice to discard unassigned terms and terms beyond the tips, and the remaining depth laws follow by taking differences of the limiting counts. The proof of \cref{cor:star-certificate} now applies, since for $p,q\ge0$
\begin{align*}
 \cosh d_{\HH}(b_i+ie^{-p},ie^q)
   =\cosh(p+q)+\tfrac12 b_i^2 e^{p-q},
\end{align*}
so the distance is $p+q+O(1)$. The projected height on the upward ray is $\sqrt{c_j^2+y_j^2}$ and the transverse distance is $O(\log N)$.
\end{proof}

%% file: sections/13_discussion.tex
\section*{Discussion and perspectives}
We have shown that a near-optimal sequence of Gaussian approximants to a piecewise analytic function must converge to a measured star in a rescaled hyperbolic plane. However, this result leaves open where unscaled centers must lie. The moving-center source in \cref{sec:transport} gives one such profile, but it is conceivable that other center profiles may
achieve the same cost. At infinity, the analogous question concerns the
centers of the broad terms on the upward arm of \cref{thm:upward-star}; it
is also open how many terms the two tails can share when their expansions
differ. We conjecture that two algebraic tails of orders $\beta_+$ and $\beta_-$ contribute a single term $1/\min(\beta_+,\beta_-)$ to the reciprocal-order sum governing the sharp rate. In other words, the slower tail sets the leading cost at infinity, and the two ends share that budget.

On a practical note, our limiting depth distributions give a starting point for numerical fits. One can
allocate terms using the singularity orders and choose widths from the
corresponding laws, using the source graph for the initial centers at an
asymmetric join (c.f.~\cref{fig:fan-optimized}). A natural question here is whether the
local sign and separation estimates can certify the accuracy of a computed
fit.

Finally, we remark that positivity is useful beyond simply recovering an approximation rate. In the Mat\'ern
example of \cref{cor:matern-compression}, for instance, the Gaussian sum preserves
the covariance diagonal and positive semidefiniteness. In a memory
equation, the positive exponential sum of
\cref{thm:positive-power-law-approximation} replaces the history integral
by one scalar differential equation per term. We leave further investigation of these two compression applications to future work.

%% file: sections/15_upper_details.tex
\section{Profile matching and remainder bounds}\label{app:upper-details}

For the upper bound we first fix the cutoff in the local expansion and then let $L$ tend to infinity. The estimates below separate the constants that may depend on that cutoff from the leading coefficient in the number of terms needed for the remainder. The profiles and their source endpoint may depend on the cutoff; the coefficient of $L^2\sum_i\gamma_i^{-1}$ depends only on the sector openings and the number of sites. This is what enables us to increase the cutoff at the end of the proof.

\begin{lemma}\label{lem:profile-tail}
Suppose $R(y,\cdot)$ is holomorphic on two fixed sectors and on
$|x|\le2y$, with $|R(y,x)|\le Cy^D$ on their union for $0<y\le y_0$.
If $m$ is a positive integer with $m<\gamma=\alpha+D$, then
$\int_0^{y_0}y^{\alpha-1}R(y,x)\,dy$ is a common Taylor polynomial of
degree at most $m-1$ plus $O(|x|^m)$ in those sectors.
\end{lemma}
\begin{proof}
Cauchy's estimate gives $|[x^j]R(y,x)|\le C2^{-j}y^{D-j}$, so the first
$m$ coefficients can be integrated. After subtracting their polynomial,
split the integral at $r=|x|$. Below $r$, the integrand and the subtracted
monomials each contribute $O(r^\gamma)$. Above $r$, the Taylor remainder
is bounded by $C_my^D(r/y)^m$, so its integral is bounded by
$C_mr^m\int_r^{y_0}y^{\gamma-m-1}\,dy=O(r^m)$.
\end{proof}

\begin{proof}[Proof of \cref{lem:finite-singular-jet-matching}]
We first choose the profile coefficients in increasing order of the singular terms.
Write $V_\eta=(E_\eta,O_\eta)$ and choose $T_0V_\nu(k_0)$ by the
argument matching the leading even and odd coefficients in \cref{sec:targets-upper}. Choose an integer $m_0>M$ and
$D>\max\{0,m_0-\nu\}$.
The finitely many positive target increments generate a locally finite
additive semigroup $\cW$: each generator is positive, so only
finitely many combinations lie below any cutoff. If there are none,
take $T=T_0$, $k=k_0$. Otherwise, with $y=s^{-1/2}$, construct
\[
 T(y)=T_0+\sum_{\substack{w\in\cW\\0<w<D}}t_wy^w,
 \qquad k(y)=k_0+\sum_{\substack{w\in\cW\\0<w<D}}\kappa_wy^w.
\]
Each $y^w$ is a monomial in the generator variables $y^{d_j}$.
At weight $w$, the new coefficients contribute the canonical pair
\[
 t_wV_{\nu+w}(k_0)+T_0\kappa_wV'_{\nu+w}(k_0),\qquad
 \det[V_{\nu+w},T_0V'_{\nu+w}]=T_0e^{-k_0^2}\ne0.
\]
The coefficients at smaller weights already determine the other contributions. Solve these two real
equations in increasing $w$, prescribing the target pair where present
and zero otherwise. Combine coincident weights before solving; no
independence of generator monomials is assumed.

We next justify the expansion in the source integral. Write $Z_j=y^{d_j}$
and regard $T,k$ as polynomials in $Z$. Fix $\vartheta<\pi/4$ inside
the target sectors, independently of $M$. The function
$T(Z)e^{-(X-k(Z))^2}$ is uniformly bounded on a fixed profile polydisk
$|Z_j|\le\rho_j$, for $X$ in the two $\vartheta$-sectors or $|X|\le2$:
$k$ is bounded on the polydisk, while
$\op{Re}X^2\ge\cos(2\vartheta)|X|^2$ in the sectors.
Its Taylor coefficients $a_m(X)$ in $Z$ satisfy
$|a_m(X)|\le C\prod_j\rho_j^{-m_j}$ by Cauchy's formula.

Choose $y_0$ so that $y_0^{d_j}<\rho_j$ for all $j$. Grouping the Taylor
series by weight $w=m\cdot d$, the tail for $0<y\le y_0$ is bounded by
\[
 \sum_{m\cdot d\ge D}|a_m(X)|y^{m\cdot d}
 \le C(y/y_0)^D\prod_j(1-y_0^{d_j}/\rho_j)^{-1}.
\]
Thus with $X=x/y$,
\[
 T(y)e^{-(x/y-k(y))^2}=\sum_{w<D}y^wA_w(x/y)+\cR_D(y,x),
 \qquad |\cR_D(y,x)|\le C_Dy^D
\]
on the fixed sectors and on $|x|\le2y$. Each $A_w$ is a finite real
combination of tilt derivatives because $k(Z)-k_0$ has zero constant term.
Its integral is the corresponding combination of derivatives of
$J_{\nu+w,k_0}$, modulo an entire finite source prefix.
\cref{eq:moving-center-parity-decomposition} identifies the matched
canonical pair and the entire remainder, including at the integer orders with logarithms.

Take the source endpoint to be $y_0^{-2}$. By \cref{lem:profile-tail}
with $\alpha=\nu$ and $m=m_0$, the integrated tail is $O(|x|^{m_0})$
modulo a common Taylor polynomial. The density is $2y^{\nu-1}T$;
the factor $2$ is already included in the coefficient matching.
The sector opening is independent of the cutoff; only $y_0$ and
prefactors depend on it. Outside $|x|<y_0$, increase the constant on
the remaining compact sector. Changing any fixed source endpoint adds
an entire integral. Away from zero Gaussian decay makes the graph
holomorphic. \cref{thm:source-graph-discretization} gives the upper count.
The same coefficient estimate at every cutoff puts the graph in class
$(\mathrm C)$ with active order $\nu$, so the lower bound from
\cref{prop:original-census} gives the matching count.
\end{proof}

\begin{proof}[Proof of \cref{lem:windows-and-high-order-remainders}]
For part (1), approximate the two branches by taking their even and odd
combinations on the rescaled annulus. Choose fixed $a<1/4$, $c>4$ inside the branch
neighborhoods.
Write $F_h(y)=F(b+hy)$.  On a fixed complex neighborhood of
$[a^2,c^2]$, choose the positive square-root branch and set
\[
 E_h(t)=\frac{F_h(\sqrt t)+F_h(-\sqrt t)}2,\qquad
 O_h(t)=\frac{F_h(\sqrt t)-F_h(-\sqrt t)}{2\sqrt t}.
\]
The two original branch neighborhoods give a fixed common neighborhood
for these functions, with norms at most $C K_L$; the denominator stays
away from zero.  Chebyshev approximation on an ellipse in that neighborhood
\citep[Chapter 8]{Trefethen2019} supplies real polynomials $e_h,o_h$, each of degree
$CL+O((\log K_L)_++1)$, with error at most $e^{-4L}/(1+c)$.
Then $P_h(y)=e_h(y^2)+y o_h(y^2)$ approximates both branches at once:
$F_h(y)=E_h(y^2)+yO_h(y^2)$ for positive and negative $y$.
The resulting polynomial
has the asserted degree, error $e^{-3L}$ on $[-c,-a]\cup[a,c]$, and
\[
 |P_h(y)|\leq e^{CL+O((\log K_L)_++1)}
            (1+|y|)^{CL+O((\log K_L)_++1)}.
\]
Outside the active annulus the two bounds for $W_h$
suppress bounded $F$ and this polynomial growth: the ratios of
$I(r^2)$ on $0<r\leq1/4$ and $I(r^2/4)$ on $r\geq4$ to
$1+\log(1+r)$ have positive infima.  Fixed large $A$ makes the
weighted error below $e^{-3L}$ there, absorbing $(\log K_L)_+=o(L)$.

It remains to count the Gaussian terms needed to approximate the windowed polynomial.
If $d=\deg P_h$, the windowed polynomial is the difference of two
products of a polynomial and a Gaussian, each of degree at most $d+2(p-1)$
and with positive precision. \cref{lem:polynomial-gaussian-realization} realizes them with
at most $2(d+2p-1)$ Gaussian terms to any positive error tolerance.

For part (2), subdivide each neighborhood into annuli until the vanishing
remainder is below the tolerance. Let $H_i$ be the real Taylor polynomial of the symmetrized
germ through degree $\lceil\gamma_i\rceil$. Then $F_i=f-H_i$ obeys
the same fixed-sector vanishing estimate. Choose small $h_i$ inside
the sector radii with disjoint intervals $|x-b_i|<2h_i$.
Choose $A\ge1$ using only the normalized sector ellipses, large enough
for (1) and $AI(4)>5$, and set $p=\lceil AL\rceil$ in every cutoff.
Write $h_{i,j}=2^{-j}h_i$, $C_{i,j}=T_{h_{i,j}}$, and
$J_i=\lceil2L/(\gamma_i\log2)\rceil$. Then
\[
 C_{i,0}F_i=\sum_{j<J_i}W_{h_{i,j+1}}F_i+C_{i,J_i}F_i.
\]
The rescaled branch norms are bounded uniformly over these scales,
since $h^{\gamma_i}(1+|\log h|)^{q_i}$ is bounded. Part (1) approximates
each annular term to $e^{-2L}$ by $W_{h_{i,j+1}}P_{ij}$ with
$\deg P_{ij}\le B_{\rm end}L+O_{f,\gamma,q}(1)$; $B_{\rm end}$ depends
only on the sector openings. The terminal term is $o(e^{-L})$:
inside $|x-b_i|\le2h_{i,J_i}$ use the vanishing estimate, obtaining
$O(e^{-2L}(1+L)^{q_i})$, and outside use $C_{i,J_i}\le e^{-pI(4)}$.

Outside the site neighborhoods, a single polynomial will approximate the common
background. We first smooth the transitions using the complements of the windows.
Put $C_i=C_{i,0}$ and $D_p=\prod_i(1-C_i)$.
There is a real polynomial $Q_L$ of degree $O_{f,\gamma,q}(L)$ with
$\|D_pf-Q_L\|\le e^{-4L}$. Normalize $I=[-1,1]$; the substitution
$x=\cos t$ turns polynomial approximation into Fourier approximation
of an even periodic function. Use
\[
 |S_p(w)|\le e^{2|w|},\qquad
 |1-S_p(w)|\le e^{2|w|}|w|^p/p!,\qquad p^p/p!\le e^p.
\]
At a preimage $t_i$ of an interior site $b_i$, the cosine map is
locally conformal. Cauchy disks of radius $\eta|t-t_i|$ stay in the
fixed branch sectors after this change of variables. For
$G_p(t)=D_p(\cos t)f(\cos t)$ they give, for $0\le k\le p$,
\[
 |G_p^{(k)}(t)|\le k!K^p\eta^{-k}|t-t_i|^{2p-k}.
\]
Indeed, $f$ is bounded in those sectors, its own complement factor
has a zero of order $2p$, and the other factors are bounded by
$e^{O_{f,\gamma,q}(p)}$ on the disks. The derivatives extend to zero
at each $t_i$. On the remaining compact set fixed analytic
neighborhoods, including the endpoints, give the same Cauchy bound.
Thus $G_p$ is even, periodic, and $C^p$, with
$\|G_p^{(p)}\|\le K_1^p p!$. Integrating its Fourier coefficients
by parts $p$ times and truncating at $N=\lceil Bp\rceil$ gives a
Chebyshev polynomial with error at most
\[
 2K_1^p p!N^{1-p}/(p-1)\le e^{-4p}\le e^{-4L}
\]
for fixed sufficiently large $B$ and large $L$. All constants in
this paragraph may depend on the fixed target, sectors, and radii.

Since the core intervals are disjoint, every pair $C_iC_j$, $i\ne j$,
is at most $e^{-pI(4)}$. The elementary union bound gives
\[
 0\le D_p+\sum_iC_i-1\le\sum_{i<j}C_iC_j=O(e^{-5L}).
\]
Consequently an approximant to $f$, with error $o(e^{-L})$, is
\[
 Q_L+\sum_i\left(C_iH_i+\sum_{j<J_i}W_{h_{i,j+1}}P_{ij}\right).
\]
Each annular summand has two products of a polynomial and a Gaussian, costing
$2\deg P_{ij}+4p-2=C_{\rm end}L+O_{f,\gamma,q}(1)$ labels by the window count in part (1).
The polynomial $Q_L$ and the fixed number of $C_iH_i$ cost
$O_{f,\gamma,q}(L)$ by \cref{lem:polynomial-gaussian-realization}. Thus the total is
\[
 C_{\rm end}L\sum_iJ_i+O_{f,\gamma,q}(L)
 \leq CL^2\sum_i\gamma_i^{-1}+O_{f,\gamma,q}(L).
\]
Only sector openings enter $C$. Realize the finite formal list inside
the remaining error tolerance using \cref{lem:polynomial-gaussian-realization}.
\end{proof}